\documentclass[12pt]{article}
\usepackage[utf8]{inputenc}
\usepackage[margin=1in]{geometry}
\usepackage{amsmath,amssymb,mathtools,amsthm,bm,mathrsfs}
\usepackage{graphicx,xcolor,array,microtype,float,caption,placeins,flafter}
\usepackage{indentfirst}
\usepackage[comma,numbers]{natbib}
\usepackage{titlesec}
\usepackage[colorlinks=true,linkcolor=blue!35!black,citecolor=blue!45!black,urlcolor=blue!45!black]{hyperref}
\usepackage{lineno}
\usepackage[normalem]{ulem}
\newif\ifStarkRed
\StarkRedtrue
\newcommand{\StarkEditColor}{%
  \ifStarkRed\color{red}\ifmmode\else\hypersetup{linkcolor=red,citecolor=red}\fi\fi}

\numberwithin{equation}{section}
\newtheorem{theorem}{Theorem}[section]
\newtheorem{proposition}[theorem]{Proposition}
\newtheorem{lemma}[theorem]{Lemma}

\newcommand{\dd}{\mathop{}\!\mathrm d}


\title{Bifurcations of the resonant equilibria in the periodically forced Stark problem}

\author{\small{Kaicheng Sheng$^{1}$\footnote{Corresponding author. E-mail addresses:  {\it k.sheng@sdu.edu.cn} (K.~Sheng)} , Xiaolu Sun$^{2}$, Yifan Wang$^{1}$}\\
\small{$^1$ School of Mathematics and Statistics, Shandong University, Weihai, China.} \\ \small{$^2$ School of Mechanical Electrical and Information Engineering, } \\ \small{Shandong University, Weihai, China.
}}
\date{}

\begin{document}


\maketitle

\begin{abstract}
We study the planar Stark problem with constant and periodic forcing along the same axis. With the resonant action and phase $\varphi$ held fixed, we average the Hamiltonian in Delaunay variables and reduce the
equilibrium conditions to a single equation for the eccentricity $e$. The first two resonances each admit at most four interior equilibria. For every resonance order $k\geq 3$, we use properties of Bessel functions to prove that the equation has at most four roots in
$0<e<1$, counted with multiplicity. Each simple root gives a pair of centres or saddles. As the field ratio and phase vary, every even number of non-degenerate equilibria from zero to eight occurs at
each order $k\geq 3$. For a given phase $\varphi\in[0,\pi]$, six non-degenerate equilibria occur for some positive field ratio if and only if $\varphi<\arcsin((k-2)/k)$. 

\end{abstract}


\section{Introduction}

The classical Stark problem describes Kepler motion under an additional
constant acceleration. Biscani and Izzo~\cite{BiscaniIzzo2014} expressed
the solution in terms of Weierstrass elliptic functions. Hsu and
Kuang~\cite{HsuKuang2025} gave criteria for bounded motion and studied
periodic orbits, including brake orbits. After Levi-Civita regularisation,
the bounded component of a planar energy surface below the critical
energy is the boundary of a concave toric domain~\cite{Frauenfelder2023}.

In celestial mechanics, the Stark problem arises in the study of
spacecraft trajectories under constant acceleration~\cite{LantoineRussell2011},
the excitation of planetary eccentricities by stellar
acceleration~\cite{Namouni2005,NamouniGuzzo2007} and the motion of dust
grains in the outer Solar System~\cite{BelyaevRafikov2010}.

When the perturbation is periodic in time, a natural question is which
Kepler orbits persist as periodic solutions. For the planar problem,
Boscaggin and Ortega~\cite{BoscagginOrtega2016} obtained criteria for
continuation and instability by averaging. Under suitable symmetry
assumptions, periodic solutions bifurcate from circular and elliptic
Kepler orbits~\cite{AlbertiVidal2016,AlbertiVidal2024}.
Regularisation~\cite{BoscagginOrtegaZhao2019} and variational
methods~\cite{BoscagginDambrosioPapini2020} also yield generalised
periodic solutions that may include collisions. In the circular and
elliptic restricted three-body problems~\cite{OrtegaZhao2021},
Zhao~\cite{Zhao2023} proved that infinitely many such solutions
accumulate at each primary.

Averaging also allows one to study the stability and bifurcations of equilibria in Hamiltonian systems. Neishtadt and
Sheng~\cite{NeishtadtSheng2017} classified the phase portraits of a pendulum with a vibrating suspension point and analysed the centre-saddle bifurcations and cusp points of the averaged system. In the double-averaged spatial elliptic restricted three-body problem, \cite{NeishtadtShengSidorenko2021} studies the linear stability of a two-parameter family of coplanar equilibria. Luo and Sheng~\cite{LuoSheng2025} subsequently studied the stability of planar periodic orbits under spatial perturbations in the same averaged model.

A periodic force in a fixed direction occurs in the classical model of
a hydrogen atom in a linearly polarised microwave field. Following the
experiments of Bayfield and Koch~\cite{BayfieldKoch1974}, Leopold and
Percival~\cite{LeopoldPercival1978} developed a classical theory of
microwave ionisation. The widths and overlap of resonances between the
microwave and Kepler frequencies have been used to estimate the
ionisation threshold~\cite{FarrellyUzer1988,Blumel1994}.
Neishtadt and Vasiliev~\cite{NeishtadtVasiliev2005} showed that when
the driving frequency varies slowly, capture into the $2{:}1$
resonance can increase the eccentricity of the electron's orbit.
Stable resonant orbits can support nondispersive wave
packets~\cite{BuchleitnerDelandeZakrzewski2002} for both
linear~\cite{BuchleitnerDelande1995,KalinskiEberly1995} and elliptic
polarisation~\cite{SachaZakrzewski1998,SachaZakrzewski1999}.

When a parallel static field is added, the ionisation probability
depends on both field strengths~\cite{KochGalvezZelazny1999,RobicheauxEtAl2002}.
Richards~\cite{Richards2005} used averaging to describe the motion
of the separatrix as the fields are switched on.

Near resonance, one usually averages over a fast angle and retains
the resonant angle as a dynamical variable~\cite{Neishtadt2014}.
At the $1{:}1$ Kepler resonance, Delande, Sacha and
Zakrzewski~\cite{DelandeSachaZakrzewski2002} used the difference
between the mean anomaly and the microwave phase as the slow angle.
In Delaunay coordinates, the mean anomaly $l$ is conjugate to the
principal action $L$~\cite{ChangMarsden2003}. Here we take the driving
frequency $\Omega$ to be constant and prescribe both $L=L_k$ and
$kl-\Omega t=\varphi$. We then average over $l$ at fixed $\varphi$.
The Fourier expansion of the solution of Kepler's equation involves
Bessel functions~\cite{Borghi2024,DLMF}. For Tur\'an inequalities and
the zeros of derivatives of Bessel functions,
see~\cite{BariczPonnusamySingh2016,BariczKokologiannakiPogany2018}.

In this paper, we determine the number and stability of the interior equilibria of the averaged planar Stark problem at a fixed resonant phase. For positive bias, the first two resonances admit at most four equilibria. For each \(k\ge3\), we prove that the eccentricity equation has at most four roots in \((0,1)\), counted with multiplicity. As the field ratio and phase vary, every even number of non-degenerate equilibria from zero to eight occurs. Exactly six occur for some positive field ratio if and only if \(0\le\varphi<\arcsin((k-2)/k)\). At zero phase, a critical field ratio gives a circle of unstable equilibria.

\section{Statement of the problem}\label{sec:model}
\subsection{The Hamiltonian system and resonances}\label{sec:exact}\label{sec:biased-exact}

\begin{figure}[H]
\centering
\includegraphics[width=0.5\linewidth]{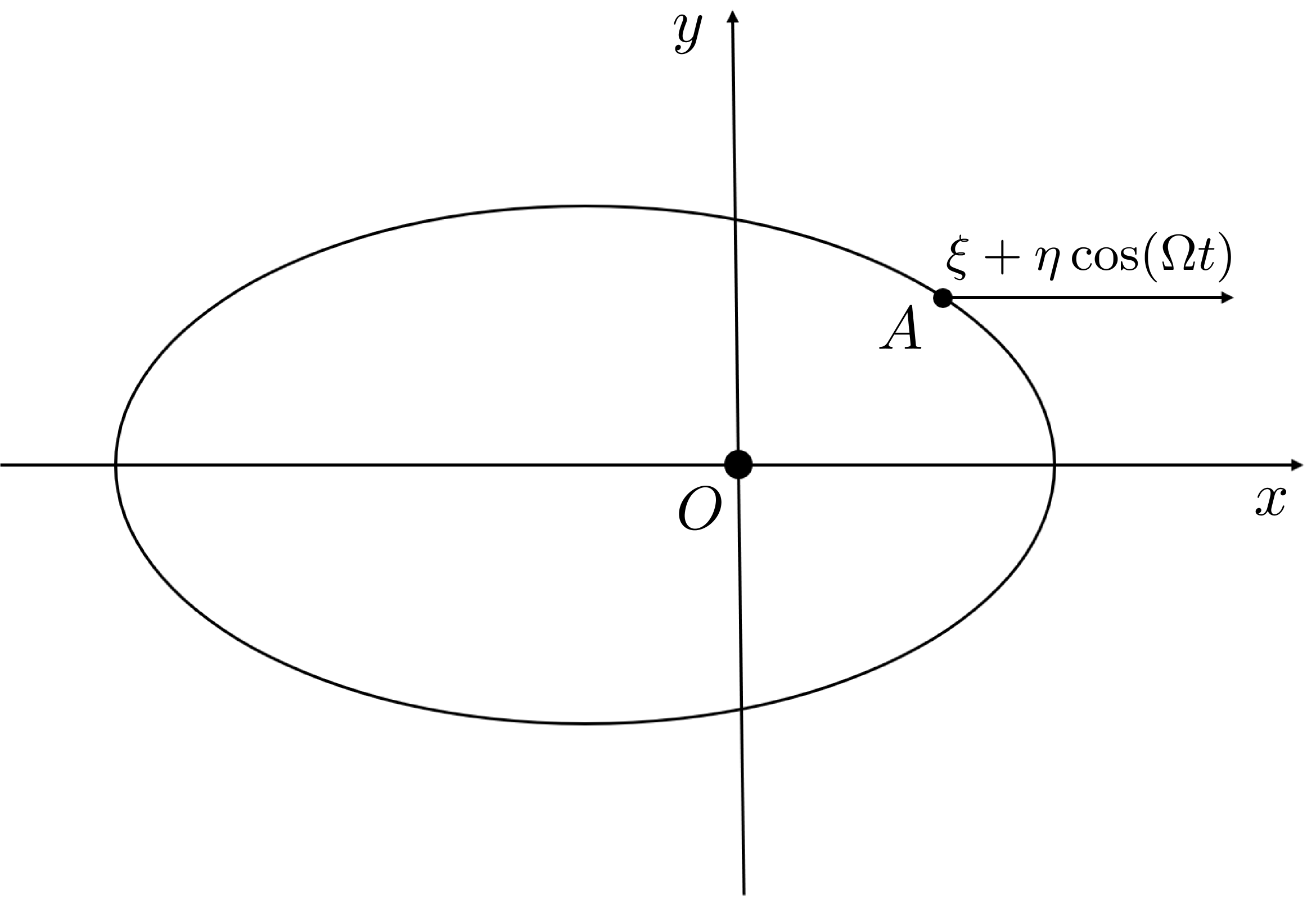}
\caption{Coordinate frame $Oxy.$}
\label{fig:frame}
\end{figure}

Let the star $O$ be the origin and $\bm r=(x,y)$ be the position of the asteroid $A$. The external field acts along the $x$-axis with $\bm e_x=(1,0)$.  Its acceleration has a constant part $\xi\ge0$ and a time-periodic part $\eta\cos(\Omega t)$ with $\eta>0$ and $\Omega>0$. See Fig. \ref{fig:frame}.  Let $\mu>0$ be the gravitational parameter, and let $a$ and $e$ be the semi-major axis and the eccentricity of the asteroid. The field strengths $\xi$ and $\eta$ are small compared with the gravitational acceleration $\mu/a^2$. Taking the momentum $(p_x,p_y)=\dot{\bm r}$, the equation of motion is
\begin{equation}
\label{formula.new-newton}
    \frac{\dd^2\bm r}{\dd t^2}=-\frac{\mu\bm r}{|\bm r|^3}+[\xi+\eta\cos(\Omega t)]\bm e_x,
\end{equation}
and the corresponding Hamiltonian is 
\begin{equation}
\label{eq:new-cartesian}
    F=\frac{p_x^2+p_y^2}{2}-\frac{\mu}{|\bm r|}-[\xi+\eta\cos(\Omega t)]x.
\end{equation}

We consider the Delaunay angles $l$ and $g$, which are the mean anomaly and the argument of periapsis. The conjugate actions to $l$ and $g$ are
\[
 L=\sqrt{\mu a},\qquad G=L\sqrt{1-e^2}.
\]
With $\mathbb T=\mathbb R/(2\pi\mathbb Z)$, the regular elliptic domain
\[
\mathcal P=\bigl\{(l,g,L,G)\in\mathbb T^2\times\mathbb R^2:
                         L>0,\;0<G<L\bigr\}
\]
carries the symplectic form $\dd l\wedge\dd L+\dd g\wedge\dd G$.

The horizontal coordinate of the asteroid is
\[
 x=a\bigl[(\cos E-e)\cos g-\sqrt{1-e^2}\sin E\sin g\bigr], 
\]
where $E$ is the eccentric anomaly. Kepler's equation gives 
\begin{equation}
\label{Kepequ}
l=E-e\sin E. 
\end{equation}
The Hamiltonian is
\begin{equation}
 F=-\frac{\mu^2}{2L^2}-\frac{L^2}{\mu}[\xi+\eta\cos(\Omega t)]
 \bigl[(\cos E-e)\cos g-\sqrt{1-e^2}\sin E\sin g\bigr].
 \label{eq:new-exact-delaunay}
\end{equation}

Let $n(L)=\mu^2/L^3$ denote the unperturbed mean motion of the asteroid. At a resonance of order $k\in\mathbb{N}^{+}$ with the external field of frequency $\Omega$, we impose the constraint
\begin{equation}
\label{rescon}
kl-\Omega t=\varphi,
\end{equation}
where $\varphi$ is the fixed phase difference. The resonant action $L_k$ is determined by the unperturbed resonance condition
\begin{equation}
\hypertarget{formula.res2}{}
 k\,n(L_k)=\frac{k\mu^2}{L_k^3}=\Omega,\qquad L_k=\left(\frac{k\mu^2}{\Omega}\right)^{\frac{1}{3}}.
\end{equation}

\subsection{Averaged Hamiltonian at resonances}\label{sec:single}\label{sec:initial-phase-average}

Averaging over the motions of the celestial body plays an important role in analysing the long-term behaviour of the asteroid. By Kepler's equation \eqref{Kepequ}, for any function $f$, we have
\begin{equation}
\label{averageway}
   \frac{1}{2\pi} \int_{0}^{2\pi }{f}\text{d}l=\frac{1}{2\pi} \int_{0}^{2\pi }{f}        
   \frac{\text{d}{{l}}}{\text{d}{{E}}}
   {\text{d}E} =\frac{1}{2\pi} \int_{0}^{2\pi }{f}\left( 1-e\cos  E  \right)\text{d}E. 
\end{equation}  
Substituting $L=L_k$ and the constraint~\eqref{rescon} into~\eqref{eq:new-exact-delaunay} and averaging over the mean anomaly $l$, we obtain
\begin{equation}
\label{averageHam}
 \overline F_{k,\varphi}(g,G)=-\frac{\mu^2}{2L_k^2}+\frac{L_k^2}{2\mu}
 \left[(3\xi e-\eta A_k(e)\cos\varphi)\cos g+\eta B_k(e)\sin\varphi\sin g \right],
\end{equation}
where the Bessel coefficients $A_k$ and $B_k$ are defined by
\begin{equation}
    \begin{aligned}
 A_k(e)&=\frac{1}{\pi}\int_0^{2\pi}(\cos E-e)\cos(kl)\,\dd l \\
 &=\frac{1}{k\pi}\int_0^{2\pi}\sin E\,\sin\left[k(E-e\sin E)\right]\,\dd E,\\
 B_k(e)&=\frac{\sqrt{1-e^2}}{\pi}\int_0^{2\pi}\sin E\sin(kl)\,\dd l
 \\
 &=\frac{\sqrt{1-e^2}}{k\pi}\int_0^{2\pi}\cos E\,\cos\left[k(E-e\sin E)\right]\,\dd E.
\end{aligned}
\end{equation}

In particular, when $\varphi=0$, the sine term drops out and the Hamiltonian becomes
\begin{equation*}
\hypertarget{formula.biased-fixed-H}{}
 \overline F_{k,0}(g,G)=-\frac{\mu^2}{2L_k^2}+\frac{L_k^2}{2\mu}[3\xi e-\eta A_k(e)]\cos g.
\end{equation*}

To simplify the further calculation, we apply the reflection identity
$$
\overline F_{k,-\varphi}(-g,G)=\overline F_{k,\varphi}(g,G)
$$
to restrict the analysis to $0\le\varphi\le\pi$.

We prescribe $L=L_k$ and $kl-\Omega t=\varphi$ throughout the motion. Averaging over $l$ at fixed $\varphi$ gives the one-degree-of-freedom Hamiltonian~\eqref{averageHam} in $(g,G)$.

When the frequencies corresponding to the asteroid's motion and the external periodic field are rationally independent, averaging the Hamiltonian \eqref{eq:new-exact-delaunay} over time and the mean anomaly, we obtain
\begin{equation*}
 \overline F(g,G)=-\frac{\mu^2}{2L^2}+\frac{3\xi L^2}{2\mu}e\cos g.
\end{equation*}

If $\xi>0$, the equilibrium conditions require both $\sin g=0$ and $\cos g=0$. Hence there is no interior equilibrium. This agrees with the classical Stark case considered in~\cite{HsuKuang2025}. If $\xi=0$, every point with $0<G<L$ is an equilibrium of the first-order averaged system.

\subsection{Equilibria and stabilities}\label{sec:equilibrium-analysis}\label{sec:initial-phase-criterion}

The equilibria of the averaged Hamiltonian system correspond to the zeros of the first-order derivatives of the function \eqref{averageHam}. Taking
\[
 C(e)=3\xi e-\eta A_k(e)\cos\varphi,\quad
 D(e)=\eta B_k(e)\sin\varphi, 
\]
the averaged Hamiltonian reduces to
\begin{equation}
\label{averageHam2}
 \overline F_{k,\varphi}(g,G)=-\frac{\mu^2}{2L_k^2}+\frac{L_k^2}{2\mu}
 \left[C(e)\cos g+D(e)\sin g \right].
\end{equation}
The interior equilibria $(g_*,G_*)\in [0,2\pi)\times (0,L_k)$ of the system are based on 
\begin{equation}
\label{eq:phase-averaged-equations}
\begin{aligned}
 &\dot{g}
 =\frac{\partial\overline F_{k,\varphi}}{\partial G}(g,G)
 =-\frac{G}{2\mu e}\bigl[C'(e)\cos g+D'(e)\sin g\bigr]=0,\\
 &\dot{G}
 =-\frac{\partial\overline F_{k,\varphi}}{\partial g}(g,G)
 =\frac{L_k^2}{2\mu}\bigl[C(e)\sin g-D(e)\cos g\bigr]=0.
\end{aligned}
\end{equation}
where
\[
 C'(e)=3\xi -\eta A_k'(e)\cos\varphi,\quad
 D'(e)=\eta B_k'(e)\sin\varphi. 
\]
At an interior eccentricity $e_*$, system~\eqref{eq:phase-averaged-equations}
is equivalent to
\[
 \begin{pmatrix}
 D(e_*) & -C(e_*)\\
 C'(e_*) & D'(e_*)
 \end{pmatrix}
 \begin{pmatrix}\cos g_*\\ \sin g_*\end{pmatrix}=0.
\]
The determinant vanishes precisely when
 \begin{equation}
 \label{eq:initial-phase-raw-root}
C(e_*)C'(e_*)+D(e_*)D'(e_*)=0. 
 \end{equation}
At such a root, a matrix of rank one gives two opposite directions
of periapsis, whereas a zero matrix admits every $g_*$.
If $C(e_*)=D(e_*)=0$, the positivity of $A_k$ and $B_k$ on $(0,1)$
implies $\varphi=0$ and hence $D\equiv0$.
Set $S(e)=\sqrt{C^2(e)+D^2(e)}$. There are three cases:
\begin{enumerate}
 \item[a)] If $S(e_*)>0$, the two solutions are
 \begin{equation}
 \label{eq:initial-phase-angle}
  (\cos g_*,\sin g_*)=\pm\frac{\bigl(C(e_*),D(e_*)\bigr)}{S(e_*)}.
 \end{equation}

 In particular, at $\varphi=0$ with $C(e_*)\neq0$, this gives the horizontal equilibria $g_*=0,\pi$ at roots of $\eta A_k'(e_*)=3\xi$. 
 \item[b)] If $C(e_*)=D(e_*)=0$ and $C'(e_*)\neq0$, we have $\cos g_*=0$, which gives the vertical equilibria $g_*=\pi/2,\,3\pi/2$.
 \item[c)] If $C(e_*)=D(e_*)=0$ and $C'(e_*)=D'(e_*)=0$, both equations vanish identically at $e=e_*$ for any $g\in [0,2\pi)$.
\end{enumerate}

\subsubsection{Non-degenerate case}

The stabilities of the equilibria above correspond to the Hessian determinant of the function \eqref{averageHam2}, which is
\begin{equation}
\label{eq:initial-phase-determinant}
 \det D^2_{(g,G)}=
 \begin{vmatrix}
 \dfrac{\partial^2\overline F_{k,\varphi}}{\partial g^2}
 &
 \dfrac{\partial^2\overline F_{k,\varphi}}{\partial g\,\partial G}
 \\[8pt]
 \dfrac{\partial^2\overline F_{k,\varphi}}{\partial G\,\partial g}
 &
 \dfrac{\partial^2\overline F_{k,\varphi}}{\partial G^2}
 \end{vmatrix}_{(g,G)=(g_*,G_*)}. 
\end{equation}

In all three cases, the Hessian determinant is 
\begin{equation}
 \det D^2_{(g,G)}=-\frac{G_*^2}{4\mu^2e_*^2}\left.\frac{\dd}{\dd e}
\bigl[C(e)C'(e)+D(e)D'(e)\bigr]\right|_{e=e_*}.
\end{equation}
Indeed, in cases~b) and~c) the derivative in this formula reduces
to $[C'(e_*)]^2$, since $C(e_*)=0$ and $D\equiv0$. A positive Hessian determinant gives a stable centre, and a negative one gives a hyperbolic saddle.

In case b), the Hessian determinant at $g_*=\pi/2,\,3\pi/2$ is
\[
 \det D^2_{(g,G)}=-\left(\frac{G_*C'(e_*)}{2\mu e_*}\right)^2<0,
\]
so both equilibria are hyperbolic saddles.

\subsubsection{Degenerate case}\label{sec:phase-degenerate}

In the degenerate cases, we consider
\begin{equation}\label{eq:stark-escape}
 \bigl[C(e)\cos g+D(e)\sin g\bigr]^2+\left(\frac{2\mu e}{G}\dot e\right)^2=S^2(e).
\end{equation}

In case a), suppose that $S(e)$ has a strict local maximum at $e_*$.
At the equilibrium with conserved value $\pm S(e_*)$, define
\[
  V_\pm(e,g)=S(e_*)\mp\bigl(C(e)\cos g+D(e)\sin g\bigr).
\]
Then $V_\pm$ is locally positive definite and $\dot V_\pm=0$,
so both equilibria are Lyapunov stable.
Otherwise, analyticity gives a one-sided interval with endpoint $e_*$ on which $S(e)\ge S(e_*)$.
Fix $\varphi$ and choose $g(0)=g_*+\delta$ so that the orbit enters this interval.
For each such $\delta\ne0$, \eqref{eq:stark-escape} bounds $|\dot e|$ away from zero there.
Hence the orbit leaves in finite time.

In case c), take
\[
  V_0(g,e)=-(e-e_*)\sin g.
\]
Since $C(e_*)=C'(e_*)=0$ and $C''(e_*)>0$, we have
\[
  \dot V_0=\frac{G}{2\mu e}
  \bigl[C(e)\sin^2g+(e-e_*)C'(e)\cos^2g\bigr]>0
\]
for $e\ne e_*$ sufficiently close to $e_*$.
For arbitrarily close initial data with $C(e_0)\cos g_0\ne0$,
conservation keeps $e$ away from $e_*$, so $\dot V_0$ is bounded
away from zero in a fixed small strip around $e=e_*$.
Since $V_0$ is bounded there, the orbit must leave the strip in finite time.
Thus every equilibrium on $e=e_*$ is unstable.

\section{Bifurcations of the equilibria}
\label{sec:initial-phase-equilibria}
\label{sec:positive-bias-setup}

For each integer $k\ge1$ and $0\le\varphi\le\pi$, we determine the number and stability of the equilibria of~\eqref{eq:phase-averaged-equations} in $0<e<1$. To compare the constant and periodic accelerations, we put
\[
 r=\frac{3\xi}{\eta}\geq 0.
\]
By Kepler's equation~\eqref{Kepequ} and the integral representation of the Bessel function $J_k$ of the first kind, we obtain
\begin{equation}
\label{eq:fourier-coefficients}
\begin{aligned}
 A_k(e)&=\frac{J_{k-1}(ke)-J_{k+1}(ke)}{k}=\frac{2}{k}J_k'(ke),\\
 B_k(e)&=\frac{2\sqrt{1-e^2}}{ke}J_k(ke).
\end{aligned}
\end{equation}
Values at $e=0$ and $e=1$ denote one-sided limits. The next two lemmas are proved in Appendix~\ref{app:bessel-general}.

\begin{lemma}\label{lem:Ak-all}\label{lem:Ak-log}\label{lem:Ak-global}%
\label{lem:bessel-w}\label{lem:Ak-higher}\label{lem:Ak-thresholds}
For $J_k(x)\ne0$, put
\[
 w_k(x)=\frac{xJ_k'(x)}{J_k(x)}.
\]
\begin{enumerate}
 \item[a)] For \(0<x\leq k\), we have \(J_k(x)>0\) and
 \begin{equation}\label{eq:bessel-w}
   \lim_{x\to0^+}w_k(x)=k,\qquad
   w_k'(x)<0,\qquad \sqrt{k^2-x^2}<w_k(x)<k.
 \end{equation}

 \item[b)] For $0<e\le1$, we have $A_k(e)>0$, with $A_k'(1)=-A_k(1)$. The ratio $eA_k'(e)/A_k(e)$ decreases strictly from $k-1$ to $-1$ as $e$ increases from $0$ to $1$. For $0<e<1$,
 \begin{equation}\label{eq:Ak-log-derivative}
   \frac{\dd}{\dd e}\!\left(\frac{eA_k'(e)}{A_k(e)}\right)<0,
   \qquad
   k^2(1-e^2)=w_k(ke)\!\left[1+\frac{eA_k'(e)}{A_k(e)}\right].
 \end{equation}

 \item[c)] For $k=1,2$, we have $A_k''(e)<0$, and both $A_k'(e)$ and $A_k(e)/e$ decrease strictly on $(0,1)$. The function $A_1(e)$ decreases strictly, whereas $A_2(e)$ has a unique non-degenerate maximum at $e_2\in(0,1)$.

 \smallskip
 \noindent For $k\ge3$, $A_k'(e)$, $A_k(e)/e$ and $A_k(e)$ attain their unique non-degenerate maxima at $\rho_k$, $\chi_k$ and $e_k$, respectively. We have $A_k''(e)>0$ on $(0,\rho_k)$ and $A_k''(e)<0$ on $(\rho_k,1)$. Moreover,
 \begin{equation}\label{eq:higher-integer-thresholds}
   0<\rho_k<\chi_k<e_k<1,\qquad
   0<A_k(1)<\frac{A_k(\chi_k)}{\chi_k}
   =A_k'(\chi_k)<A_k'(\rho_k).
 \end{equation}
\end{enumerate}
\end{lemma}

\begin{lemma}\label{lem:Bk-all}\label{lem:Bk-global}\label{lem:Bk-shape}
Let $k\ge1$ be an integer.
\begin{enumerate}
 \item[a)] For \(0<e<1\), we have \(0<B_k(e)<A_k(e)\) and
 \begin{equation}\label{eq:Bk-log-derivative}
   \frac{eB_k'(e)}{B_k(e)}
   =w_k(ke)-\frac{1}{1-e^2}.
 \end{equation}
 As $e$ increases from $0$ to $1$, this ratio decreases from $k-1$ to $-\infty$ with strictly negative derivative.

 \item[b)] For $k=1$, $B_1(e)$ decreases strictly from $1$ to $0$. For $k\ge2$, $B_k(0)=B_k(1)=0$ and $B_k(e)$ has a unique non-degenerate maximum at $\widetilde e_k\in(0,e_k)$.
\end{enumerate}
\end{lemma}

To find the equilibrium eccentricities, we substitute
\[
 C(e)=\eta[re-A_k(e)\cos\varphi],\qquad
 D(e)=\eta B_k(e)\sin\varphi
\]
into~\eqref{eq:initial-phase-raw-root} and divide by $\eta^2e>0$. This preserves the multiplicity of each root and gives $\mathcal E_k(e;r,\varphi)=0$, where
\begin{equation}\label{eq:initial-phase-root}
 \mathcal E_k(e;r,\varphi)
 =\frac{C(e)C'(e)+D(e)D'(e)}{\eta^2e}
 =r^2-r h_k(e)\cos\varphi+p_{k,\varphi}(e).
\end{equation}
By~\eqref{eq:fourier-coefficients} and~\eqref{eq:Ak-log-derivative}, the coefficients are
\[
\begin{aligned}
 h_k(e)&=A_k'(e)+\frac{A_k(e)}{e}
        =\frac{2(1-e^2)J_k(ke)}{e^2},\\
 p_{k,\varphi}(e)
 &=\frac{A_k(e)A_k'(e)\cos^2\varphi+B_k(e)B_k'(e)\sin^2\varphi}{e}.
\end{aligned}
\]
Differentiating~\eqref{eq:initial-phase-root} at a root $e_*$ and using the Hessian formula in Section~\ref{sec:equilibrium-analysis}, we obtain
\begin{equation*}
 \det D^2_{(g,G)}\overline F_{k,\varphi}(g_*,G_*)
 =-\frac{\eta^2G_*^2}{4\mu^2e_*}
   \frac{\partial\mathcal E_k}{\partial e}(e_*;r,\varphi).
 \tag{\ref*{eq:initial-phase-root}a}\label{eq:initial-phase-hessian}
\end{equation*}
A simple root gives two stable centres if $\partial_e\mathcal E_k<0$ and two hyperbolic saddles if $\partial_e\mathcal E_k>0$.
At a multiple root with $S(e_*)>0$, we have $S(e)S'(e)=\eta^2e\,\mathcal E_k(e;r,\varphi)$ near $e_*$. Thus, by case~a) of Section~\ref{sec:phase-degenerate}, both equilibria are stable if $\mathcal E_k$ changes sign from positive to negative at $e_*$ and unstable otherwise.

To find the limit as $e\to1^-$, we use~\eqref{eq:fourier-coefficients} to obtain
\[
 \lim_{e\to1^-}\frac{B_k(e)B_k'(e)}{e}
 =\lim_{e\to1^-}\frac{1}{2e}\frac{\dd}{\dd e}B_k^2(e)
 =-\frac{4J_k^2(k)}{k^2}.
\]
Together with \(h_k(1^-)=0\) and \(A_k'(1)=-A_k(1)\), this gives
\begin{equation*}
 \hypertarget{formula.initial-phase-endpoint}{}
 \mathcal E_k(1^-;r,\varphi)=r^2-r_b^2(\varphi),\qquad
 r_b(\varphi)=\sqrt{A_k^2(1)\cos^2\varphi
 +\frac{4J_k^2(k)}{k^2}\sin^2\varphi}.
\end{equation*}

For $0<\varphi<\pi$, we have $D(e)>0$, so each root gives two opposite directions of periapsis by~\eqref{eq:initial-phase-angle}. For $\varphi=0$ or $\pi$, we have $D\equiv0$, and the equation factors as
\[
 \mathcal E_k(e;r,\varphi)=\left(r-\frac{A_k(e)}{e}\cos\varphi\right)\bigl[r-A_k'(e)\cos\varphi\bigr].
\]
\begin{enumerate}
 \item[a)] Let $\varphi=0$. If $A_k(e_*)/e_*=r\ne A_k'(e_*)$, case~b) of Section~\ref{sec:equilibrium-analysis} gives two vertical saddles. If $A_k'(e_*)=r\ne A_k(e_*)/e_*$, the two equilibria are horizontal and
\[
 \frac{\partial\mathcal E_k}{\partial e}(e_*;r,0)
 =-\left[r-\frac{A_k(e_*)}{e_*}\right]A_k''(e_*)
 =-e_*A_k''(e_*)\left.\frac{\dd}{\dd e}\frac{A_k(e)}{e}\right|_{e=e_*}.
\]
 Both factors vanish precisely when $r=A_k'(e_*)=A_k(e_*)/e_*$. By Lemma~\ref{lem:Ak-all}~b) and~c), this occurs only for $k\ge3$ at $e_*=\chi_k$. In this case, every $g_*$ gives an equilibrium.

 \item[b)] Let $\varphi=\pi$. Since $r+A_k(e)/e>0$, the equation reduces to $A_k'(e)=-r$. By Lemma~\ref{lem:Ak-all}~c), there is exactly one root for $0<r<A_k(1)$ and also for $r=0$ when $k\ge2$. Otherwise there is none. At the root, $A_k''(e_*)<0$, so both equilibria are horizontal centres by~\eqref{eq:initial-phase-hessian}. Moreover, $e_*\to1^-$ as $r\to A_k(1)^-$.
\end{enumerate}

\subsection{Case \texorpdfstring{$k=1$}{k=1}}
\label{sec:initial-phase-k1}\label{sec:k1}

For $k=1$, the Bessel series gives
\[
 h_1(e)=\frac1e+O(e),\qquad
 p_{1,\varphi}(e)=-\frac{5-2\cos^2\varphi}{4}+O(e^2).
\]
For $r=0$, $\mathcal E_1(0^+;0,\varphi)=-(5-2\cos^2\varphi)/4<0$. For $r>0$, the limit is $-\infty$ if $\cos\varphi>0$, $r^2-5/4$ if $\cos\varphi=0$ and $+\infty$ if $\cos\varphi<0$.

\begin{proposition}\label{prop:positive-bias-first}
Let $k=1$, $r\ge0$ and $0\le\varphi\le\pi$. For $r=0$, there is no interior equilibrium.
\begin{enumerate}
 \item[a)] Let $0\le\varphi\le\pi/2$. There are two hyperbolic saddles if and only if one of the following conditions holds.
 \[\begin{array}{ll}
  0\le\varphi<\pi/2, & r>r_b(\varphi),\\[2pt]
  \varphi=\pi/2, & 4J_1^2(1)<r^2<5/4.
 \end{array}\]
Otherwise, there is no interior equilibrium.

\item[b)] Let $\pi/2<\varphi\le\pi$. For $0<r<r_b(\varphi)$, there are two stable centres. For $r=r_b(\varphi)$, there are two stable centres if $\partial_e\mathcal E_1(1^-;r,\varphi)>0$ and no interior equilibrium otherwise. For $r>r_b(\varphi)$, there are either no equilibria, two degenerate unstable equilibria, or two stable centres and two hyperbolic saddles. 
\end{enumerate}
\end{proposition}

\begin{proof}
For $r=0$, both $A_1(e)$ and $B_1(e)$ are positive with negative derivatives by Lemmas~\ref{lem:Ak-all} and~\ref{lem:Bk-all}. Thus $\mathcal E_1(e;0,\varphi)=p_{1,\varphi}(e)<0$ for all $0<e<1$. Let $r>0$.

For a), Appendix \ref{sec:phase-shape-signs} gives $h_1'(e)<0$ and $p_{1,\varphi}'(e)>0$. Hence
\[
 \frac{\partial\mathcal E_1}{\partial e}(e;r,\varphi)=-rh_1'(e)\cos\varphi+p_{1,\varphi}'(e)>0.
\]
There is one root if and only if
\[
 \mathcal E_1(0^+;r,\varphi)<0<\mathcal E_1(1^-;r,\varphi)=r^2-r_b^2(\varphi).
\]
Substituting the above limits and $r_b(\pi/2)=2J_1(1)$ gives the two cases in~a). Both equilibria are saddles by \eqref{eq:initial-phase-hessian}.

For b), $\partial_e\mathcal E_1(e;r,\varphi)\to-\infty$ as $e\to0^+$. Since $h_1''(e)>0$ and $p_{1,\varphi}''(e)>0$ by Appendix~\ref{sec:phase-shape-signs}, we have
\[
 \frac{\partial^2\mathcal E_1}{\partial e^2}(e;r,\varphi)=-rh_1''(e)\cos\varphi+p_{1,\varphi}''(e)>0.
\]
If $\partial_e\mathcal E_1(1^-;r,\varphi)\le0$, then $\mathcal E_1$ decreases strictly from $+\infty$ to $r^2-r_b^2(\varphi)$. Thus there is one simple root for $r<r_b(\varphi)$ and none for $r\ge r_b(\varphi)$. Otherwise, $\mathcal E_1$ has a unique minimum at some $e_\circ\in(0,1)$. For $r\le r_b(\varphi)$, the minimum is strictly less than $\mathcal E_1(1^-;r,\varphi)\le0$, so there is just one root, in $(0,e_\circ)$. For $r>r_b(\varphi)$, both limits are positive. A positive minimum gives no root, a zero minimum gives a double root, and a negative minimum gives two simple roots. At a simple root the derivative is negative to the left of $e_\circ$ and positive to its right. Hence~\eqref{eq:initial-phase-hessian} gives the stated types. At a double root, $\mathcal E_1$ does not change sign, so both equilibria are unstable by case~a) of Section~\ref{sec:phase-degenerate}.
\end{proof}


In the phase portraits we take $\mu=a=1$ and $\Omega=k$ and identify $g=0$ with $g=2\pi$. Dots and crosses denote centres and saddles, respectively. The dashed curves are the level curves $\overline F_{k,\varphi}(g,G)=-\mu^2/(2L_k^2)$.

In the parameter diagrams, each $r$ gives a ray $\xi=r\eta/3$ in the $(\eta,\xi)$ plane. In both panels, dashed curves correspond to $r=r_b(\varphi)$ and solid curves to folds. Dots mark the endpoints and crossings of the fold curves.

\begin{figure}[H]
\centering
\small
\begin{tabular*}{.97\linewidth}{@{\extracolsep{\fill}}cc@{}}
  \includegraphics[viewport=0 144 226 285,clip,width=.464\linewidth]{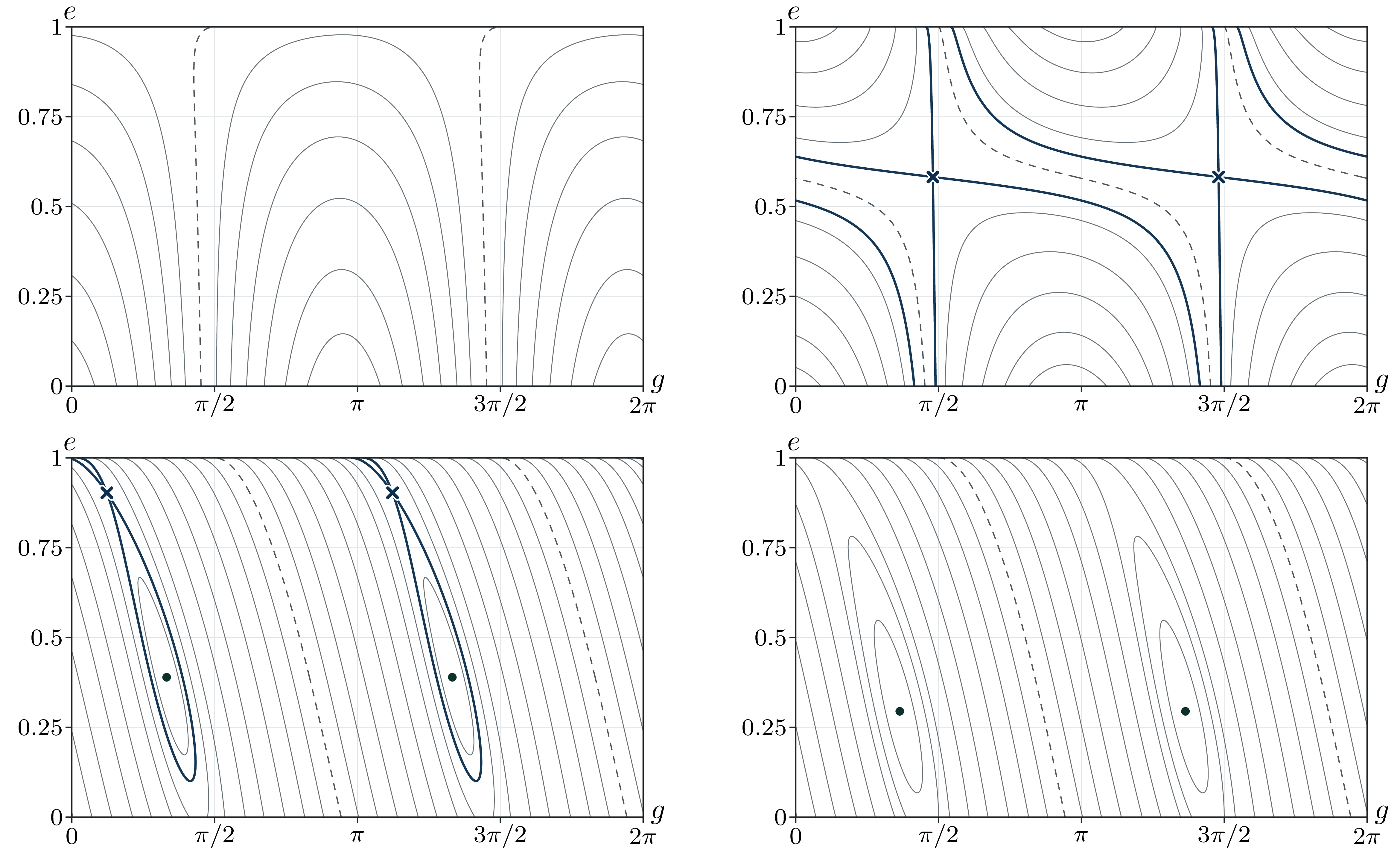} &
  \includegraphics[viewport=242 144 468 285,clip,width=.464\linewidth]{figures/fig02-k1-phases.png} \\
  (a)\enspace No equilibrium &
  (b)\enspace 2 saddles \\[5pt]
  \includegraphics[viewport=0 0 226 141,clip,width=.464\linewidth]{figures/fig02-k1-phases.png} &
  \includegraphics[viewport=242 0 468 141,clip,width=.464\linewidth]{figures/fig02-k1-phases.png} \\
  (c)\enspace 2 centres, 2 saddles &
  (d)\enspace 2 centres
\end{tabular*}
\caption{Phase portraits for $k=1$ at $\varphi=0.15$ ($r=0.5,\,1.5$) and $\varphi=1.75$ ($r=0.9,\,0.85$).}
\label{fig:initial-phase-k1}
\end{figure}

The two rows of Figure~\ref{fig:initial-phase-k1} illustrate cases~a) and~b) of Proposition~\ref{prop:positive-bias-first}, respectively.

\begin{figure}[H]
\centering
\includegraphics[viewport=234 0 468 136,clip,width=.5\linewidth]{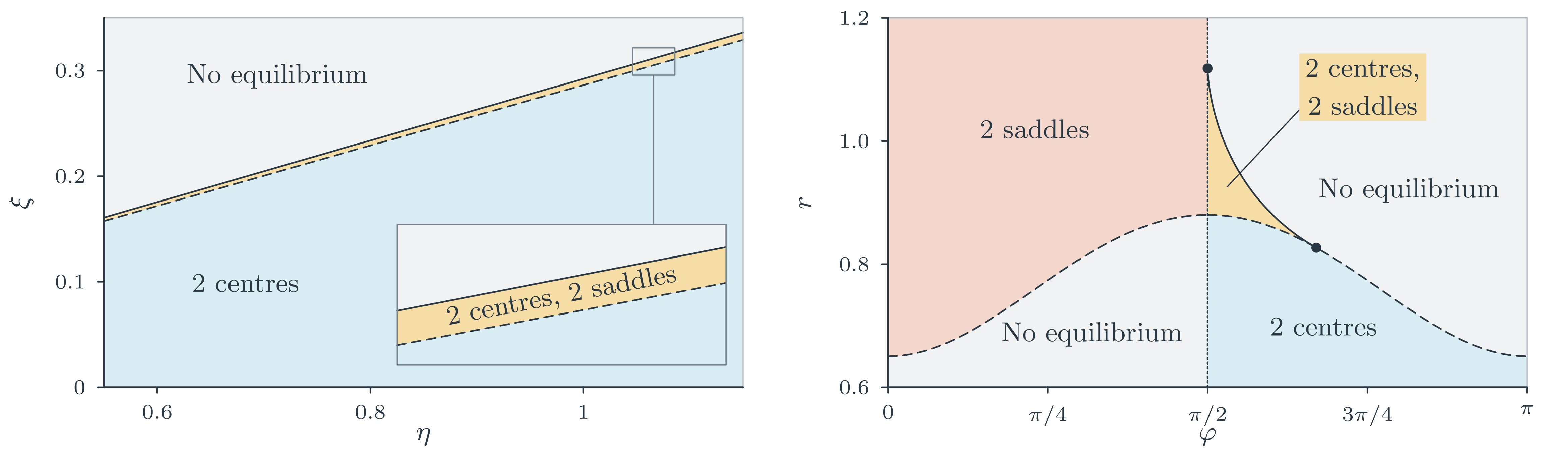}%
\includegraphics[width=.5\linewidth]{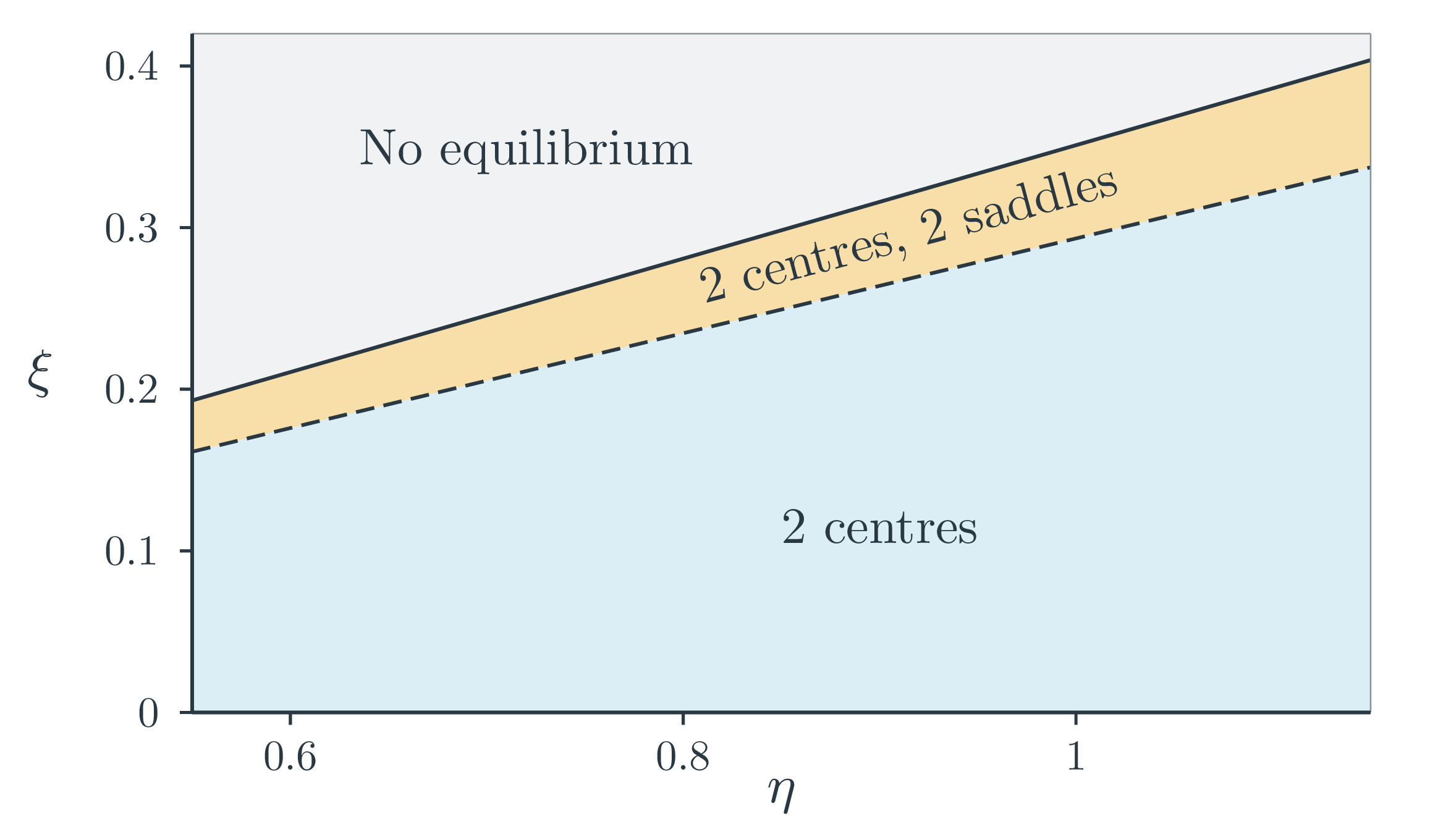}
\caption{Regions for $k=1$ in the $(\varphi,r)$ plane (left) and the $(\eta,\xi)$ plane at $\varphi=1.6$ (right).}
\label{fig:general-phase-regions-k1}
\end{figure}

In the left panel of Figure~\ref{fig:general-phase-regions-k1}, the dotted line marks $\varphi=\pi/2$. In the right panel, where $\varphi=1.6$, the dashed ray gives two centres and the solid ray gives two degenerate unstable equilibria. On the $\xi=0$ axis there is no interior equilibrium.

\subsection{Case \texorpdfstring{$k=2$}{k=2}}\label{sec:initial-phase-k2}\label{sec:k2}

For $k=2$, the Bessel series gives
\[
 \mathcal E_2(0^+;r,\varphi)=r^2-r\cos\varphi+\frac14
 =\left(r-\frac{\cos\varphi}{2}\right)^2+\frac{\sin^2\varphi}{4}\ge0.
\]
Equality holds only for $\varphi=0$ and $r=1/2$. For fixed $\varphi$, we write
\begin{equation*}
\hypertarget{formula.initial-phase-ratios}{}
 \frac{\partial\mathcal E_2}{\partial e}(e;r,\varphi)
 =h_2'(e)\bigl[q(e)-r\cos\varphi\bigr],\qquad q(e)=\frac{p_{2,\varphi}'(e)}{h_2'(e)}.
\end{equation*}
By Appendix \ref{sec:phase-shape-signs}, $h_2'(e)<0$, $q'(e)<0$ and $q(1^-)>0$. To find $q(0^+)$, we use the expansions
\[
 h_2'(e)=-\frac83e+O(e^3),\qquad
 p_{2,\varphi}'(e)=-\frac{5-\cos^2\varphi}{3}e+O(e^3),
\]
as $e\to0^+$. Thus $q(0^+)=(5-\cos^2\varphi)/8$.

\begin{proposition}\label{prop:positive-bias-second}
Let $k=2$, $r\ge0$ and $0\le\varphi\le\pi$. Then $r_b^2(\varphi)=A_2^2(1)\cos^2\varphi+J_2^2(2)\sin^2\varphi$.
\begin{enumerate}
 \item[a)] For $0\le r<r_b(\varphi)$, there are exactly two stable centres.
 \item[b)] For $r=r_b(\varphi)$, there are two stable centres if $r\cos\varphi>q(1^-)$ and no interior equilibrium otherwise.
 \item[c)] For $r>r_b(\varphi)$, an interior equilibrium can occur only if
 \[
  q(1^-)<r\cos\varphi<q(0^+).
 \]
\end{enumerate}
\end{proposition}
\begin{proof}
Since $h_2'(e)<0$ and $q(e)$ decreases strictly, the sign of $\partial_e\mathcal E_2$ can change only from negative to positive.

If $r\cos\varphi\le q(1^-)$, then $\mathcal E_2$ decreases strictly from a positive limit to $r^2-r_b^2(\varphi)$. Hence there is one simple root for $r<r_b(\varphi)$ and none for $r\ge r_b(\varphi)$. If $r\cos\varphi\ge q(0^+)$, then $\mathcal E_2$ increases strictly from a nonnegative limit. This includes $\varphi=0$ and $r=1/2$. In particular, $r>r_b(\varphi)$ and there is no interior root.

Otherwise, the equation $q(e)=r\cos\varphi$ has a unique solution $e_\circ\in(0,1)$. At this minimum of $\mathcal E_2$,
\[
 \frac{\partial^2\mathcal E_2}{\partial e^2}(e_\circ;r,\varphi)
 =h_2'(e_\circ)q'(e_\circ)>0.
\]
For $r\le r_b(\varphi)$, the minimum is less than $\mathcal E_2(1^-;r,\varphi)\le0$ and the only root lies in $(0,e_\circ)$. For $r>r_b(\varphi)$, both limits are positive. As in \hyperref[prop:positive-bias-first]{the proof of Proposition \ref*{prop:positive-bias-first}~b)}, the sign of the minimum gives no root, one double root or two simple roots. The stability follows from \eqref{eq:initial-phase-hessian} and case~a) of Section~\ref{sec:phase-degenerate}.
\end{proof}

\begin{figure}[H]
\centering
\small
\begin{tabular*}{\linewidth}{@{\extracolsep{\fill}}ccc@{}}
  \includegraphics[viewport=0 0 150 106,clip,width=.315\linewidth]{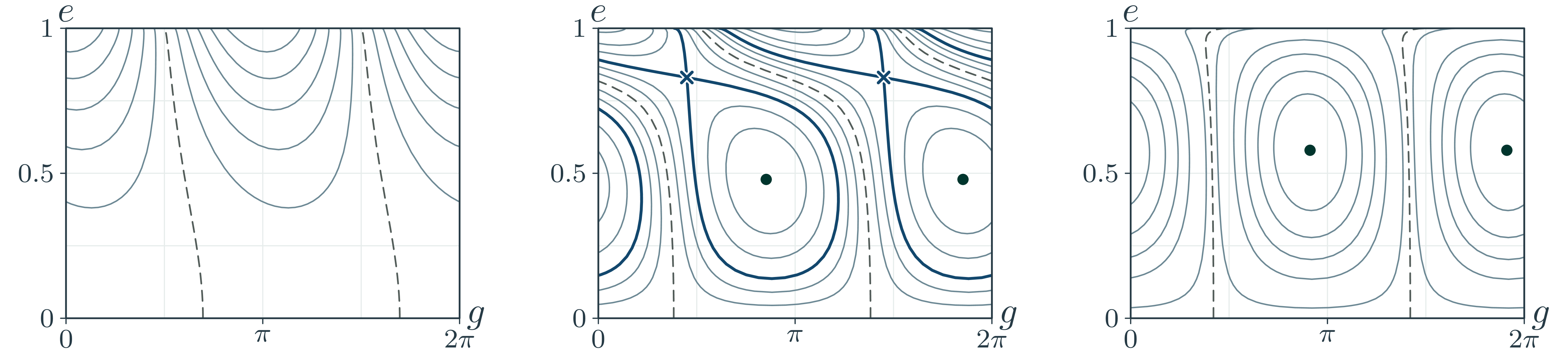} &
  \includegraphics[viewport=159 0 309 106,clip,width=.315\linewidth]{figures/fig04-k2-portraits.png} &
  \includegraphics[viewport=318 0 468 106,clip,width=.315\linewidth]{figures/fig04-k2-portraits.png} \\
  (a)\enspace No equilibrium &
  (b)\enspace 2 centres, 2 saddles &
  (c)\enspace 2 centres
\end{tabular*}
\caption{Phase portraits for $k=2$, $\varphi=0.15$ and $r=0.6,\,0.3,\,0.2$.}
\label{fig:initial-phase-k2}
\end{figure}

\begin{figure}[H]
\centering
\includegraphics[viewport=234 0 468 136,clip,width=.5\linewidth]{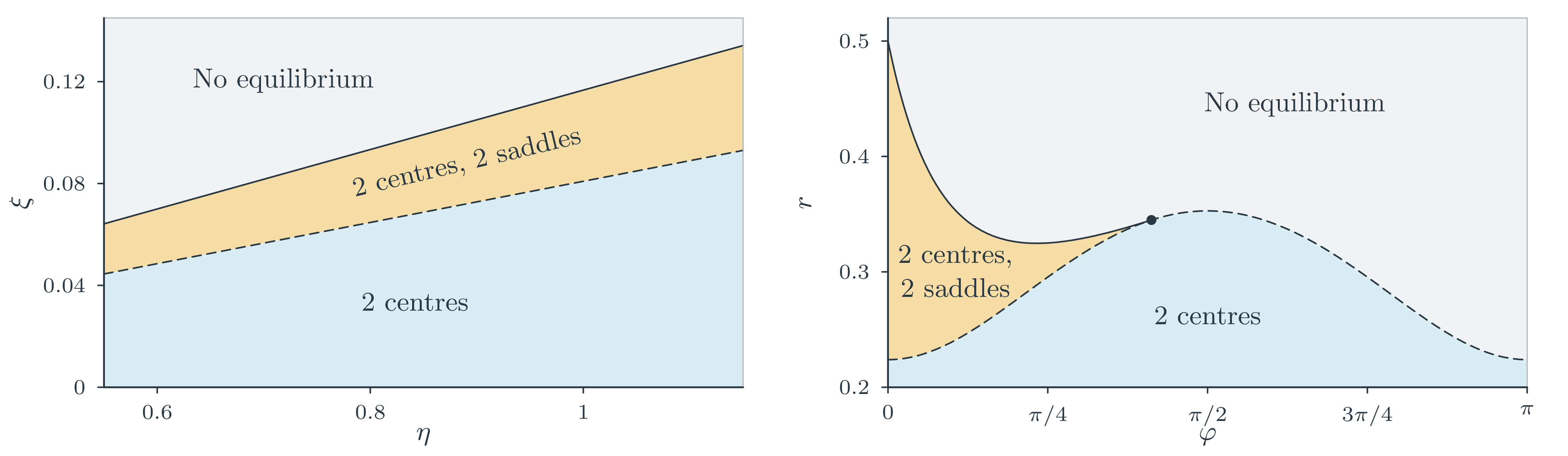}%
\includegraphics[viewport=0 0 234 136,clip,width=.5\linewidth]{figures/fig05-k2-parameters.png}
\caption{Regions for $k=2$ in the $(\varphi,r)$ plane (left) and the $(\eta,\xi)$ plane at $\varphi=0.35$ (right).}
\label{fig:general-phase-regions-k2}
\end{figure}

Figure~\ref{fig:initial-phase-k2} illustrates the three regions in Figure~\ref{fig:general-phase-regions-k2}. In the left panel of Figure~\ref{fig:general-phase-regions-k2}, the solid curve is given by $\mathcal E_2=\partial_e\mathcal E_2=0$ for $0<e<1$. In the right panel, where $\varphi=0.35$, the dashed ray gives two centres and the solid ray gives two degenerate unstable equilibria. The two centres on the $\xi=0$ axis are included in Proposition~\ref{prop:positive-bias-second}~a).

\subsection{Case \texorpdfstring{$k\ge3$}{k >= 3}}
\label{sec:higher-revised}
Let $k\ge3$, $r\ge0$ and $0\le\varphi\le\pi$. We count the roots of~\eqref{eq:initial-phase-root} in $(0,1)$ with multiplicity as follows. Since $h_k(e)=O(e^{k-2})$ and $p_{k,\varphi}(e)=O(e^{2k-4})$ as $e\to0^+$, we have
\[
\mathcal E_k(0^+;r,\varphi)=r^2,\qquad
\mathcal E_k(1^-;r,\varphi)=r^2-r_b^2(\varphi).
\]
For $r>0$, $\mathcal E_k$ is therefore positive near $e=0$. For $r=0$, Lemma~\ref{lem:Ak-all}~c) and~\ref{lem:Bk-all}~b) give $\mathcal E_k(e;0,\varphi)=p_{k,\varphi}(e)>0$ for $0<e<\widetilde e_k$.

\begin{lemma}\label{thm:higher-revised}
The number of roots is $1$ or $3$ when $0\le r<r_b(\varphi)$, at most $3$ when $r=r_b(\varphi)$, and $0$, $2$, or $4$ when $r>r_b(\varphi)$. All five values occur when $\varphi=0$.
\end{lemma}
\begin{proof}
When $r\cos\varphi\le0$, Appendix~\ref{app:normalised-derivatives} establishes that
\[
 \frac{\partial\mathcal E_k}{\partial e}(e_*;r,\varphi)<0
\]
at every root $e_*$. Consequently, all roots are distinct.

When $r\cos\varphi>0$, consider the function
\begin{equation}\label{root count function}
 \left[\frac{k^2e^2}{2J_k(ke)}\right]^2\mathcal E_k(e;r,\varphi).
\end{equation}
Equations \eqref{eq:initial-phase-root} and \eqref{root count function} have the same roots. Appendix~\ref{app:normalised-derivatives} shows that the third derivative of~\eqref{root count function} with respect to $e^2$ has at most one zero. Rolle's theorem then implies that its first derivative has at most three zeros and that \eqref{root count function} has at most four.

Suppose that, when $r=r_b(\varphi)$, there are four roots, the largest of which is $e_*$. Rolle's theorem applied to \eqref{root count function} then yields at least three zeros of its first derivative in $(0,e_*]$. Because \eqref{root count function} vanishes at $e_*$ and tends to zero as $e\to1^-$, it cannot be strictly monotone on $(e_*,1)$. Thus, its first derivative must have another zero in $(e_*,1)$, contradicting the supposition.

The function $\mathcal E_k$ is analytic on $e\in (0,1)$ and changes sign precisely at roots of odd multiplicity. It is positive near $e=0$. For $r<r_b(\varphi)$, $\mathcal E_k$ is negative near $e=1$, so the total number of roots is $1$ or $3$. For $r>r_b(\varphi)$, $\mathcal E_k$ is positive near $e=1$, so the total number of roots is $0$, $2$ or $4$.

All five root counts occur when $\varphi=0$. In this case, $r_b(0)=A_k(1)$, and
\[
\mathcal E_k(e;r,0)=\left(r-\frac{A_k(e)}e\right)\bigl(r-A_k'(e)\bigr).
\]
When $r=0$, the only root is $e_k$. By Lemma~\ref{lem:Ak-all}~b) and~c), $A_k(e)/e$ increases strictly from $0$ to $A_k'(\chi_k)$, then decreases strictly to $A_k(1)$. Meanwhile, $A_k'(e)$ increases strictly from $0$ to $A_k'(\rho_k)$, then decreases strictly to $-A_k(1)$. 

Thus, by~\eqref{eq:higher-integer-thresholds}, there are three roots for $0<r<A_k(1)$, four for $A_k(1)<r<A_k'(\chi_k)$, two for $A_k'(\chi_k)<r<A_k'(\rho_k)$ and none for $r>A_k'(\rho_k)$.
\end{proof}

\begin{theorem}\label{thm:phase-bound-revised}
Fix $k\ge3$ and $0\le \varphi \le \pi$. For all sufficiently small $r>0$, there are exactly six non-degenerate equilibria if and only if $0\le\varphi<\varphi_k^*$, where
\[
 \varphi_k^*=\arccos\frac{2\sqrt{k-1}}{k}=\arcsin\frac{k-2}{k}.
\]
\end{theorem}
\begin{proof}
For $r=0$, equation~\eqref{eq:initial-phase-root} yields $\mathcal E_k(e;0,\varphi)=p_{k,\varphi}(e)$. Since $p_{k,\varphi}(e)>0$ for $0<e<\widetilde e_k$ and $p_{k,\varphi}(1^-)=-r_b^2(\varphi)<0$, the function $p_{k,\varphi}$ has at least one zero in $(0,1)$. The proof of Lemma~\ref{thm:higher-revised} shows that every zero $e_*$ of $p_{k,\varphi}$ satisfies
\[
 p_{k,\varphi}'(e_*)=\frac{\partial\mathcal E_k}{\partial e}(e_*;0,\varphi)<0.
\]
Thus, $p_{k,\varphi}$ can change sign only from positive to negative and therefore has a unique zero, denoted by $e_*(0,\varphi)$.

Fix $e_0$ with $0<e_0<\widetilde e_k$. Equation~\eqref{eq:initial-phase-root} and the boundedness of $h_k$ imply that
$$
\mathcal E_k(e;r,\varphi)\to p_{k,\varphi}(e)
$$
uniformly on $[e_0,1)$ as $r\to0^+$. 

On $[e_0,1)$, $|p_{k,\varphi}|$ is bounded away from zero outside a neighbourhood of $e_*(0,\varphi)$. The implicit function theorem therefore implies that, for all sufficiently small $r>0$, equation~\eqref{eq:initial-phase-root} has exactly one simple root in $[e_0,1)$.

For $\pi/2\le\varphi\le\pi$, $\mathcal E_k(e;r,\varphi)\ge p_{k,\varphi}(e)>0$ on $(0,e_0]$. Now suppose that $0\le\varphi<\pi/2$. Equation~\eqref{eq:fourier-coefficients} and the Bessel series yield the following expansion as $e\to0^+$:
\[
 \frac{4p_{k,\varphi}(e)}{h_k^2(e)}
 =\frac{4(k-1)}{k^2}+\frac{2(k^2-2k-4+2k\cos^2\varphi)}{k^2(k+1)}e^2+O(e^4).
\]
TThe inequality $4(k-1)/k^2<\cos^2\varphi$ holds if and only if $\varphi<\varphi_k^*$, or equivalently, if $k>2/(1-\sin\varphi)$. At $\varphi=\varphi_k^*$, the coefficient of $e^2$ in the expansion of $4p_{k,\varphi}(e)/h_k^2(e)$ is\[
\frac{2(k-2)(k^2+4)}{k^3(k+1)}>0.
\]
Thus, for $\varphi_k^*\le\varphi<\pi/2$, the discriminant
$$
h_k^2(e)\cos^2\varphi-4p_{k,\varphi}(e)
$$
of~\eqref{eq:initial-phase-root}, viewed as a quadratic in $r$, is negative on $(0,e_0]$ for sufficiently small $e_0$. Hence, for $\varphi_k^*\le\varphi\le\pi$ and all sufficiently small $r>0$, equation~\eqref{eq:initial-phase-root} has a unique simple root in $(0,1)$. By~\eqref{eq:initial-phase-hessian}, this root gives two non-degenerate equilibria.

For $0\le\varphi<\varphi_k^*$, choose $e_0$ so small that the discriminant is positive on $(0,e_0]$. Take $0<r<r_b(\varphi)$ so small that $\mathcal E_k(e_0;r,\varphi)>0$ and $2r<h_k(e_0)\cos\varphi$. Since $h_k(0^+)=0$, at some $e\in(0,e_0)$ we have
\[
 h_k(e)\cos\varphi=2r,\quad
 \mathcal E_k(e;r,\varphi)=p_{k,\varphi}(e)-\tfrac14 h_k^2(e)\cos^2\varphi<0.
\]
Since $\mathcal E_k(0^+;r,\varphi)=r^2>0$, equation~\eqref{eq:initial-phase-root} has at least two distinct roots in $(0,e_0)$. Because $r<r_b(\varphi)$, Lemma~\ref{thm:higher-revised} implies that there are exactly three distinct roots in $(0,1)$. Equation~\eqref{eq:initial-phase-hessian} then shows that these roots yield six non-degenerate equilibria.
\end{proof}

Put
\[
 \psi_k(e)=p_{k,\pi/2}(e),\qquad z_k(e)=p_{k,0}(e)-p_{k,\pi/2}(e).
\]
Then~\eqref{eq:initial-phase-root} takes the form
\begin{equation}
 \mathcal E_k(e;r,\varphi)=r^2-rh_k(e)\cos\varphi+\psi_k(e)+z_k(e)\cos^2\varphi.
 \label{eq:Ek-pz-form}
\end{equation}

\begin{proposition}\label{prop:eccentricity-revised}
Let $k\ge3$. The function $\varphi\mapsto r_b(\varphi)$ is strictly
increasing on $[0,\pi/2]$ and strictly decreasing on $[\pi/2,\pi]$.

\begin{enumerate}
\item[\textup{a)}] Suppose $r=0$ and $0\le\varphi\le\pi$. Then
\ifdefined\foldStatementPreview
  the equation $\mathcal E_k(e;0,\varphi)=0$
\else
  equation~\eqref{eq:initial-phase-root}
\fi
has a unique simple root $e_*(0,\varphi)$. This root is a strictly increasing
function of $|\cos\varphi|$ and satisfies
\[
 e_*(0,\pi/2)=\widetilde e_k,\qquad
 e_*(0,0)=e_*(0,\pi)=e_k.
\]

\item[\textup{b)}] Suppose $r>0$ and $\pi/2\le\varphi\le\pi$. Then
\ifdefined\foldStatementPreview
  the equation $\mathcal E_k(e;r,\varphi)=0$
\else
  equation~\eqref{eq:initial-phase-root}
\fi
has a root if and only if $r<r_b(\varphi)$. In this case the root
$e_*(r,\varphi)$ is unique and simple. It is strictly increasing in
each variable separately, and for each fixed $\varphi$,
\[
 \lim_{r\to r_b(\varphi)^-}e_*(r,\varphi)=1.
\]
\end{enumerate}
\end{proposition}

\begin{proof}
\ifdefined\foldStatementPreview
The Fourier coefficient and logarithmic derivative identities give
\else
Combining~\eqref{eq:fourier-coefficients},
\eqref{eq:Ak-log-derivative} and~\eqref{eq:Bk-log-derivative} gives
\fi
\[
 z_k(e)=\frac{4J_k^2(ke)}{k^4e^4}\bigl[k^2-w_k^2(ke)\bigr].
\]
\ifdefined\foldStatementPreview
The bounds on $w_k$ imply
\else
By~\eqref{eq:bessel-w},
\fi
\[
 z_k(e)>0\quad(0<e<1),\qquad \lim_{e\to1^-}z_k(e)>0.
\]
Hence $p_{k,\varphi}(e)$ is strictly increasing in $|\cos\varphi|$,
including at the limit $e\to1^-$. It follows that
$r_b^2(\varphi)=-p_{k,\varphi}(1^-)$ is strictly decreasing in
$|\cos\varphi|$, which gives the asserted monotonicity of $r_b$.

\smallskip
\noindent\textup{a)} For $r=0$ the equation reduces to $p_{k,\varphi}(e)=0$.
\ifdefined\foldStatementPreview
The function $p_{k,\varphi}$
\else
By the proof of Theorem~\ref{thm:phase-bound-revised}, $p_{k,\varphi}$
\fi
changes sign from positive to negative at its unique zero $e_*(0,\varphi)$.
If $|\cos\varphi_1|<|\cos\varphi_2|$, then
\[
 p_{k,\varphi_2}\bigl(e_*(0,\varphi_1)\bigr)
 >p_{k,\varphi_1}\bigl(e_*(0,\varphi_1)\bigr)=0,
\]
so $e_*(0,\varphi_1)<e_*(0,\varphi_2)$.
For $\varphi=\pi/2$ the equation reduces to $B_k'(e)=0$, and for
$\varphi=0,\pi$ it reduces to $A_k'(e)=0$. This gives the stated
values $\widetilde e_k$ and $e_k$, respectively.

\smallskip
\noindent\textup{b)} By
\ifdefined\foldStatementPreview
the derivative criterion for this range of $\varphi$,
\else
the proof of Lemma~\ref{thm:higher-revised},
\fi
\[
 \mathcal E_k(e_*;r,\varphi)=0
 \quad\Longrightarrow\quad
 \frac{\partial\mathcal E_k}{\partial e}(e_*;r,\varphi)<0.
\]
Thus every root is simple and every crossing is from positive to
negative. In particular, there is at most one root. Since
\[
 \lim_{e\to0^+}\mathcal E_k(e;r,\varphi)=r^2>0,\qquad
 \lim_{e\to1^-}\mathcal E_k(e;r,\varphi)=r^2-r_b^2(\varphi),
\]
there is exactly one root for $r<r_b(\varphi)$ and none for
$r>r_b(\varphi)$. A root at $r=r_b(\varphi)$ would persist for
slightly larger $r$ by the implicit function theorem, a contradiction.

For fixed $e\in(0,1)$ and $\pi/2\le\varphi\le\pi$,
\[
 \mathcal E_k(e;r,\varphi)
 =r^2+r h_k(e)|\cos\varphi|+p_{k,\varphi}(e).
\]
Since $h_k(e)>0$, this expression is strictly increasing in each
of $r$ and $\varphi$. The comparison in \textup{a)} therefore gives
the same strict monotonicity for $e_*(r,\varphi)$.

For fixed $\varphi$, monotonicity gives
\[
 \ell=\lim_{r\to r_b(\varphi)^-}e_*(r,\varphi)\in(0,1].
\]
If $\ell<1$, continuity would imply
$\mathcal E_k(\ell;r_b(\varphi),\varphi)=0$, contradicting the
nonexistence of a root at $r=r_b(\varphi)$. Hence $\ell=1$.
\end{proof}

For $0\le\varphi<\pi/2$, we regard~\eqref{eq:initial-phase-root} as a quadratic equation in $r$. When the discriminant is nonnegative, $e\in(0,1)$ is a root of~\eqref{eq:initial-phase-root} if and only if $r=r_u(e)$ or $r=r_l(e)$, where
\[
 \begin{aligned} r_u(e)&=\tfrac12\left[h_k(e)\cos\varphi+\sqrt{h_k^2(e)\cos^2\varphi-4p_{k,\varphi}(e)}\right],\\ r_l(e)&=\tfrac12\left[h_k(e)\cos\varphi-\sqrt{h_k^2(e)\cos^2\varphi-4p_{k,\varphi}(e)}\right]. \end{aligned}
\]

By Appendix~\ref{app:phase-thresholds}~b), $r_u'(1^-)$ vanishes at a unique phase $\varphi_{\rm t}\in(0,\pi/2)$.

\begin{proposition}\label{prop:fold-revised}
Let $r>0$ and $0\le\varphi<\pi/2$. Consider the roots $e\in(0,1)$ of
\ifdefined\foldStatementPreview
  $\mathcal E_k(e;r,\varphi)=0$.
\else
  equation~\eqref{eq:initial-phase-root}.
\fi

\begin{enumerate}
\item[\textup{a)}] Suppose $\varphi=0$. The thresholds
\ifdefined\foldStatementPreview
  $A_k(1)$, $A_k'(\chi_k)$ and $A_k'(\rho_k)$
\else
  in~\eqref{eq:higher-integer-thresholds}
\fi
determine four open intervals in $(0,\infty)$. In order of increasing
$r$, the numbers of distinct roots on these intervals are $3,4,2,0$,
respectively.

At $r=A_k(1)$ there are three distinct roots.
At $r=A_k'(\chi_k)$ the equation has one simple root and a triple root
at $e=\chi_k$. At $r=A_k'(\rho_k)$ the unique root $e=\rho_k$ is double.

\item[\textup{b)}] Suppose $0<\varphi<\varphi_k^*$. Let
\[
  r_1(\varphi)\le\cdots\le r_s(\varphi)
\]
be the positive stationary values of $r_l(e)$ and $r_u(e)$ on the
intervals where the discriminant with respect to $r$ is positive.
Each value is counted with the multiplicity of the corresponding
zero of $r_l'$ or $r_u'$. Then
\[
  1\le s\le4,\qquad
  s\ge3\ \Longrightarrow\ r_1(\varphi)<r_2(\varphi).
\]
Set
\[
 I(\varphi)=
 \begin{cases}
   (0,r_1(\varphi)], & s=1,2,\\
   (0,r_1(\varphi)]\cup[r_2(\varphi),r_3(\varphi)], & s=3,4.
 \end{cases}
\]
In \textup{(i)} and \textup{(ii)}, roots are counted with multiplicity.
\begin{enumerate}
\item[\textup{(i)}] Suppose $s$ is odd.
For $0<r<r_b(\varphi)$ there are three roots if $r\in I(\varphi)$
and one otherwise. For $r\ge r_b(\varphi)$ there are two roots
if $r\in I(\varphi)$ and none otherwise.

\item[\textup{(ii)}] Suppose $s$ is even. Then $r_s(\varphi)>r_b(\varphi)$.
For $0<r\le r_b(\varphi)$ there are three roots if $r\in I(\varphi)$
and one otherwise. For $r_b(\varphi)<r\le r_s(\varphi)$ there are
four roots if $r\in I(\varphi)$ and two otherwise.
There are no roots for $r>r_s(\varphi)$.
\end{enumerate}

The number of distinct roots is obtained by subtracting one for each
index $i$ such that $r_i(\varphi)=r$, and one more if $r$ is the
common value of the two branches at a double zero of the discriminant.

\item[\textup{c)}] Suppose $\varphi_k^*\le\varphi<\pi/2$.
If $\varphi\ge\varphi_{\rm t}$, there is exactly one root for
$0<r<r_b(\varphi)$ and none for $r\ge r_b(\varphi)$.

If $\varphi<\varphi_{\rm t}$, let $r_{\max}(\varphi)$ denote the
maximum of $r_u(e)$. There is exactly one root for
$0<r\le r_b(\varphi)$ and there are two distinct roots for
\[
  r_b(\varphi)<r<r_{\max}(\varphi).
\]
At $r=r_{\max}(\varphi)$ the two roots coalesce into a double root,
giving the unique fold. There are no roots for $r>r_{\max}(\varphi)$.
\end{enumerate}
\end{proposition}

\begin{proof}
\textup{a)} The root counts on the four open intervals follow from
the proof of Lemma~\ref{thm:higher-revised}. At $r=A_k(1)$, the equation
\[
 \frac{A_k(e)}{e}=A_k(1)
\]
has exactly one solution, on the increasing branch, while
$A_k'(e)=A_k(1)$ has one solution on each of its two monotone branches.
Thus there are three distinct roots.

By Lemma~\ref{lem:Ak-all}~b) and~c), the maxima of $A_k(e)/e$ at
$\chi_k$ and of $A_k'(e)$ at $\rho_k$ are non-degenerate.
Hence the corresponding factors have double zeros at their respective
maxima. Moreover,
\[
 e\,\frac{\mathrm d}{\mathrm d e}\left(\frac{A_k(e)}{e}\right)
 = A_k'(e)-\frac{A_k(e)}{e}.
\]
Thus the two factors vanish simultaneously only at $e=\chi_k$.
Since $A_k''(\chi_k)<0$, their orders of vanishing at
$r=A_k'(\chi_k)$ are two and one, respectively. Hence $\chi_k$ is
a triple root. The other solution of $A_k'(e)=A_k'(\chi_k)$ is simple
and lies in $(0,\rho_k)$. At $r=A_k'(\rho_k)$, the only root is the
double root $\rho_k$.

Fix $r$ in any of the four open intervals. At $\varphi=0$ all roots
are simple, and
\[
 \lim_{e\to0^+}\mathcal E_k(e;r,0)=r^2>0,\qquad
 \lim_{e\to1^-}\mathcal E_k(e;r,0)=r^2-A_k^2(1)\ne0.
\]
By the implicit function theorem and these endpoint limits, the number
of simple roots is unchanged for all sufficiently small $\varphi>0$.

\smallskip
\noindent\textup{b)} Count the intersections of the two branches with
a horizontal line as its height $r$ decreases from above both branches.
On each interval where the discriminant is positive,
\[
 \mathcal E_k(e;r,\varphi)
 =\bigl(r-r_l(e)\bigr)\bigl(r-r_u(e)\bigr).
\]
A zero of order $j$ of $r_l'$ or $r_u'$ therefore gives a root of
multiplicity $j+1$ in~\eqref{eq:initial-phase-root}. In particular,
an ordinary tangency counts twice. A pair of roots appears at a
maximum and disappears only when $r$ falls strictly below a minimum.

At a zero of the discriminant, the branches approach their common
value from opposite sides. On each adjacent interval of positive
discriminant, one intersection passes from the upper to the lower
branch. By Lemma~\ref{lem:positive-stationary-values}~b), the common
root is counted once for each such interval.

By Lemma~\ref{lem:positive-stationary-values}, $1\le s\le4$.
If $s\le2$, all the stationary values are maxima. If $s\ge3$, then
\[
 \max r_l(e)=r_1(\varphi)<r_2(\varphi).
\]
At $r=r_1(\varphi)$, this maximum adds two to the count, with multiplicity.
We treat the change at $r=r_b(\varphi)$ separately.

Suppose $s\ge3$. If all zeros of $r_u'$ are simple, the upper branch
initially increases, attains a maximum, then a minimum and, for $s=4$,
a second maximum. The minimum lies below each adjacent maximum and
therefore has value $r_2(\varphi)$. The pair of roots appearing at
$r_3(\varphi)$ persists down to and including $r_2(\varphi)$.

If $r_u'$ has a multiple zero, the only possible additional stationary
point is a higher maximum. Hence
\[
 r_2(\varphi)=r_3(\varphi).
\]
At this level a stationary inflexion gives a triple root in place
of a simple root, and a degenerate maximum gives a quadruple root
in place of a double root.

In both cases the additional pair occurs precisely for
$r\in[r_2(\varphi),r_3(\varphi)]$, even when this interval is a
singleton. Thus, for $s\ge3$, the two intervals give
\[
 I(\varphi)=(0,r_1(\varphi)]\cup[r_2(\varphi),r_3(\varphi)].
\]

Of the four endpoint limits at $e=0$ and $e=1$, only
$r_u(1^-)=r_b(\varphi)$ is positive. On the interval ending at
$e=1$, the upper branch initially increases and $r_u'$ has $s-1$
zeros counted with multiplicity.

If $s$ is odd, $r_u(e)$ approaches $r_b(\varphi)$ from below.
This contributes one additional root precisely for $0<r<r_b(\varphi)$.

If $s$ is even, $r_u(e)$ approaches $r_b(\varphi)$ from above.
Hence $r_s(\varphi)>r_b(\varphi)$. The remaining maximum contributes
two roots at $r=r_s(\varphi)$, and one root is lost at
$r=r_b(\varphi)$ since $e=1$ is excluded.

Finally, eliminating $r$ between~\eqref{eq:initial-phase-root} and
\[
 p_{k,\varphi}'(e)=r h_k'(e)\cos\varphi
\]
yields
\[
 [p_{k,\varphi}'(e)]^2-h_k'(e)\cos^2\varphi
 \bigl[h_k(e)p_{k,\varphi}'(e)-h_k'(e)p_{k,\varphi}(e)\bigr]=0.
\]
At any solution with positive discriminant,
$h_k'(e)=0$ implies $p_{k,\varphi}'(e)=0$, so both branches are stationary.

\smallskip
\noindent\textup{c)} By Appendix~\ref{app:phase-thresholds}~a), the
branches meet at a unique positive level, and the common point gives
a simple root. Beyond this point,
\[
 r_l'(e)<0\quad\text{whenever }r_l(e)>0,\qquad
 r_l(1^-)=-r_b(\varphi).
\]
Hence the lower branch attains each positive value up to and including
the common level exactly once.

If $\varphi\ge\varphi_{\rm t}$, then $r_u'(1^-)\ge0$ and $r_u(e)$
increases from the common level to the unattained limit $r_b(\varphi)$.
Thus there is exactly one root for $0<r<r_b(\varphi)$ and none for
$r\ge r_b(\varphi)$.

If $\varphi<\varphi_{\rm t}$, then $r_u'(1^-)<0$ and $r_u(e)$
increases to its unique non-degenerate maximum before decreasing
to $r_b(\varphi)$. Consequently, precisely the levels
\[
 r_b(\varphi)<r<r_{\max}(\varphi)
\]
are attained twice. At $r=r_{\max}(\varphi)=r_u(e_*)$, the factor
$r-r_u(e)$ has a double zero at $e=e_*$, and
\[
 \frac{\partial\mathcal E_k}{\partial r}(e_*;r,\varphi)
 =r_u(e_*)-r_l(e_*)>0.
\]
These conditions characterise an ordinary fold.
\end{proof}

Propositions~\ref{prop:eccentricity-revised} and~\ref{prop:fold-revised}~c) imply that roots of multiplicity at least three occur only when $r>0$ and $0\le\varphi<\varphi_k^*$.

\begin{proposition}\label{prop:stability-revised}
Let $k\ge3$, $r\ge0$ and $0\le\varphi\le\pi$. Consider the roots of
\ifdefined\foldStatementPreview
  $\mathcal E_k(e;r,\varphi)=0$.
\else
  equation~\eqref{eq:initial-phase-root}.
\fi

If $\varphi=0$ and $r=A_k'(\chi_k)$, the simple root corresponds to
two stable centres and the triple root $\chi_k$ corresponds to the
circle $e=\chi_k$ of unstable equilibria.

In all other cases, each distinct root corresponds to two equilibria
whose stability is determined as follows.
\begin{enumerate}
\item[\textup{a)}] Let $e_1<\cdots<e_m$ be the distinct roots of odd
multiplicity.
The two equilibria corresponding to $e_j$ are stable for odd $j$ and
unstable for even $j$. For a simple root, the two possibilities are
stable centres and hyperbolic saddles, respectively.

\item[\textup{b)}] Each root of even multiplicity corresponds to two
degenerate unstable equilibria.
\end{enumerate}
\end{proposition}

\begin{proof}
Let $e_*$ be a root. By
\ifdefined\foldStatementPreview
  the equilibrium conditions,
\else
  Section~\ref{sec:equilibrium-analysis},
\fi
\[
 S(e_*)=0
 \quad\Longrightarrow\quad
 \varphi=0,\qquad r=\frac{A_k(e_*)}{e_*}.
\]
In this case,
\ifdefined\foldStatementPreview
  differentiation with respect to $e$ gives
\else
  the proof of Lemma~\ref{thm:higher-revised} gives
\fi
\[
 \frac{\partial\mathcal E_k}{\partial e}(e_*;r,0)
 =\frac{\bigl[r-A_k'(e_*)\bigr]^2}{e_*}.
\]
Thus a multiple root with $S(e_*)=0$ necessarily satisfies
\[
 r=A_k'(e_*)=\frac{A_k(e_*)}{e_*}.
\]
By
\ifdefined\foldStatementPreview
  part~\textup{a)} of the preceding proposition,
\else
  Proposition~\ref{prop:fold-revised}~\textup{a)},
\fi
the unique such root is $e_*=\chi_k$. Since
\[
 C(\chi_k)=C'(\chi_k)=0,\qquad
 C''(\chi_k)=-\eta A_k''(\chi_k)>0,
\]
\ifdefined\foldStatementPreview
  the criterion for degenerate equilibria
\else
  case~\textup{c)} of Section~\ref{sec:phase-degenerate}
\fi
implies that every point of the circle $e=\chi_k$ is an unstable
equilibrium.

Each remaining root $e_*$ gives exactly two equilibria.
\ifdefined\foldStatementPreview
  This follows from the phase equation for $S(e_*)>0$ and from the
  equilibrium conditions for $S(e_*)=0$.
\else
  This follows from~\eqref{eq:initial-phase-angle} if $S(e_*)>0$ and
  from case~\textup{b)} of Section~\ref{sec:equilibrium-analysis}
  if $S(e_*)=0$.
\fi

\smallskip
\noindent\textup{a)} By the stability criterion%
\ifdefined\foldStatementPreview\else\ following~\eqref{eq:initial-phase-hessian}\fi,
the pair is stable if and only if $\mathcal E_k$ changes sign from
positive to negative at $e_*$.
The function $\mathcal E_k$ is positive near $e=0$ and changes sign
precisely at the roots of odd multiplicity. Hence, for sufficiently
small $\varepsilon>0$,
\[
 \operatorname{sgn}\mathcal E_k(e_j-\varepsilon;r,\varphi)
 =-\operatorname{sgn}\mathcal E_k(e_j+\varepsilon;r,\varphi)
 =(-1)^{j-1}.
\]
Thus the pair corresponding to $e_j$ is stable exactly when $j$ is odd.
For a simple root, the stable equilibria are centres and the unstable
ones are hyperbolic saddles. In particular, the simple root below
$\chi_k$ in the exceptional case gives two stable centres.

\smallskip
\noindent\textup{b)} If $e_*$ has even multiplicity, then
$\mathcal E_k$ does not change sign at $e_*$ and
its derivative with respect to $e$ vanishes there.
\ifdefined\foldStatementPreview
  The Hessian determinant therefore vanishes.
\else
  By~\eqref{eq:initial-phase-hessian}, the Hessian determinant
  therefore vanishes.
\fi
Thus both equilibria are degenerate and unstable.
\end{proof}

By Proposition~\ref{prop:stability-revised}~a), four of the six equilibria in Theorem~\ref{thm:phase-bound-revised} are stable centres, while the other two are hyperbolic saddles.

Propositions~\ref{prop:eccentricity-revised}--\ref{prop:stability-revised} also imply that, for each $k\ge3$, the number of non-degenerate equilibria can take each of the five values $0,2,4,6$ and $8$ when $r>0$ and $0<\varphi<\pi$.

\begin{figure}[htbp]
\centering
\includegraphics[viewport=234 0 468 136,clip,width=.5\linewidth]{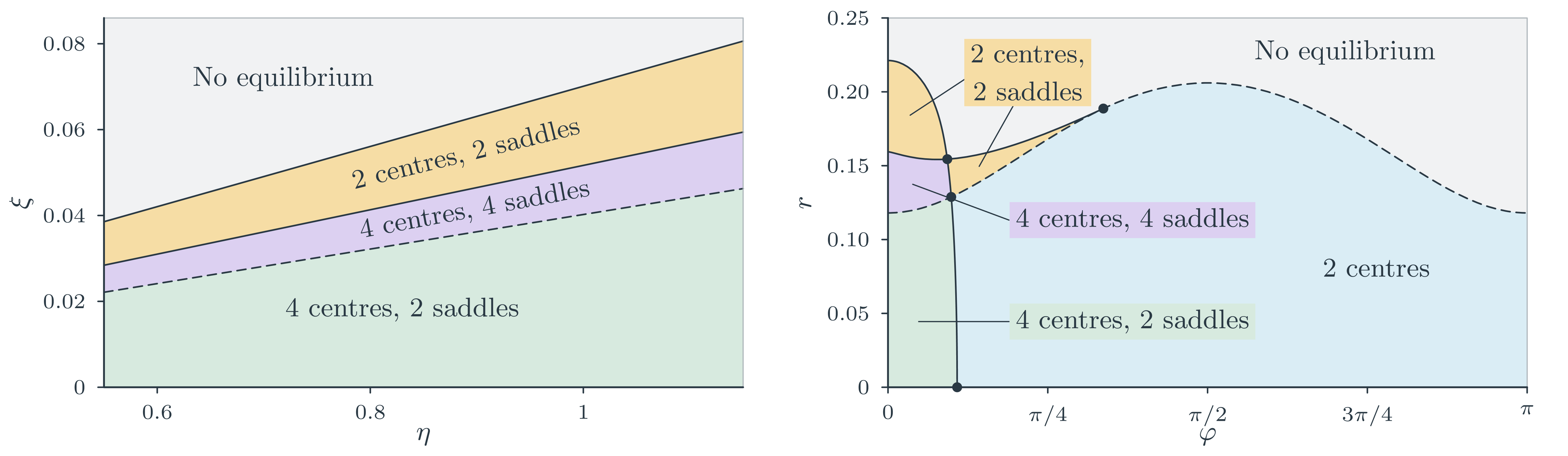}%
\includegraphics[viewport=0 0 234 136,clip,width=.5\linewidth]{figures/fig07-k3-parameters.png}
\caption{Regions for $k=3$ in the $(\varphi,r)$ plane (left) and the $(\eta,\xi)$ plane at $\varphi=0.15$ (right).}
\label{fig:general-phase-regions-k3}
\end{figure}

For $k=3$ and $\varphi=0.15$, the two solid rays in the right panel of Figure~\ref{fig:general-phase-regions-k3} represent the folds at $r_-$ and $r_+$. Appendix~\ref{app:fixed-phase-folds} establishes that
\[
 0.12<r_b(\varphi)<0.15<r_-<0.18<r_+<1/3.
\]
At $r=0$, there are two stable centres. As $r$ increases through the four open intervals in $(0,\infty)$ determined by $r_b(\varphi),r_-,r_+$, the numbers of non-degenerate equilibria are, respectively, $6,8,4,0$. At $r=r_b(\varphi)$, all three pairs are non-degenerate. At $r=r_-$, two pairs are non-degenerate, while the third is degenerate and unstable. At $r=r_+$, only one degenerate, unstable pair remains.

\begin{figure}[htbp]
\centering
\small
\includegraphics[viewport=0 288 226 429,clip,width=.464\linewidth]{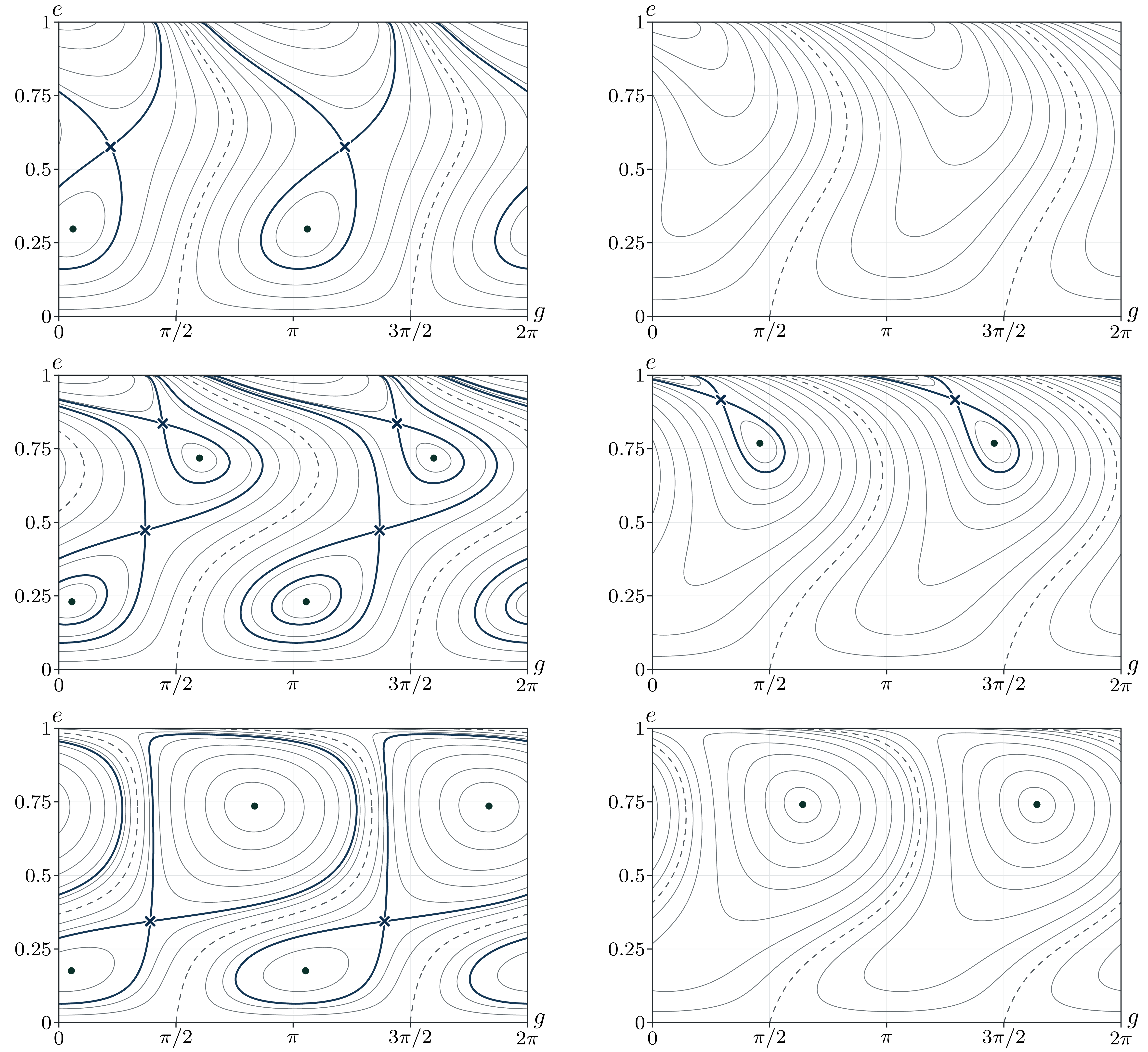}\hspace{.042\linewidth}%
\includegraphics[viewport=242 288 468 429,clip,width=.464\linewidth]{figures/fig06-k3-grid.png}\\[-2pt]
\makebox[.464\linewidth]{(a)\enspace 2 centres, 2 saddles}\hspace{.042\linewidth}%
\makebox[.464\linewidth]{(b)\enspace No equilibrium}\\
\includegraphics[viewport=0 144 226 285,clip,width=.464\linewidth]{figures/fig06-k3-grid.png}\hspace{.042\linewidth}%
\includegraphics[viewport=242 144 468 285,clip,width=.464\linewidth]{figures/fig06-k3-grid.png}\\[-2pt]
\makebox[.464\linewidth]{(c)\enspace 4 centres, 4 saddles}\hspace{.042\linewidth}%
\makebox[.464\linewidth]{(d)\enspace 2 centres, 2 saddles}\\
\includegraphics[viewport=0 0 226 141,clip,width=.464\linewidth]{figures/fig06-k3-grid.png}\hspace{.042\linewidth}%
\includegraphics[viewport=242 0 468 141,clip,width=.464\linewidth]{figures/fig06-k3-grid.png}\\[-2pt]
\makebox[.464\linewidth]{(e)\enspace 4 centres, 2 saddles}\hspace{.042\linewidth}%
\makebox[.464\linewidth]{(f)\enspace 2 centres}
\caption{Phase portraits for $k=3$ with $r=0.18,\,0.15,\,0.12$ (rows) and $\varphi=0.15,\,0.4$ (columns).}
\label{fig:initial-phase-k3}
\end{figure}

Figure~\ref{fig:initial-phase-k3} presents a phase portrait for each of the six regions shown in the left panel of Figure~\ref{fig:general-phase-regions-k3}. The two yellow regions correspond to panels~(a) and~(d).

\FloatBarrier

\section{Time-dependent motion at prescribed resonance}
\label{sec:relation}
At an equilibrium of the averaged equations, the eccentricity and the direction of periapsis remain fixed. The numerical examples compare $F$ from~\eqref{eq:new-exact-delaunay} along the time-dependent solution with the conserved value of $\overline F_{k,\varphi}$ along the corresponding averaged solution. Both models use the same resonance constraints,
\[
 L=L_k,\qquad kl-\Omega t=\varphi.
\]

\subsection{The return map}\label{sec:constrained-return}

Fix the resonance order $k$, the phase $\varphi$ and the ratio
$r=3\xi/\eta$. Set $z=(g,G)$, $a=L_k^2/\mu$ and
$\varepsilon=\eta a^2/\mu$. Under the prescribed resonance constraints,
Hamilton's equations for $z$ take the form
\[
  \dot z=\varepsilon f(t,z),\qquad
  f(t+T_k,z)=f(t,z),\qquad T_k=\frac{2\pi k}{\Omega},
\]
where $f$ is independent of $\varepsilon$. Since the mean anomaly
advances uniformly by $2\pi$ in time $T_k$, averaging over one period
at fixed $z$ gives
\[
  \bar f(z)=\frac{1}{T_k}\int_0^{T_k} f(t,z)\,dt
  =\frac{1}{\varepsilon}
  \bigl(\partial_G\bar F_{k,\varphi},-\partial_g\bar F_{k,\varphi}\bigr)(z).
\]

Let $P_\varepsilon$ be the Poincar\'e map from $t=0$ to $t=T_k$.
Since $P_0$ is the identity, we consider the displacement divided by
$\varepsilon T_k$. In local coordinates, the solution with $z(0)=z_0$
satisfies
\[
  \Phi(z_0,\varepsilon)
  =\frac{P_\varepsilon(z_0)-z_0}{\varepsilon T_k}
  =\frac{1}{T_k}\int_0^{T_k} f(t,z(t))\,dt.
\]
The integral extends smoothly to $\varepsilon=0$, where $z(t)=z_0$
and $\Phi(z_0,0)=\bar f(z_0)$.

Let $z_*=(g_*,G_*)$ be an interior equilibrium of (2.11) with
eccentricity $e_*$. By (3.6a),
\[
  \det D\bar f(z_*)
  =\frac{1}{\varepsilon^2}\det D^2\bar F_{k,\varphi}(z_*)
  =-\frac{G_*^2}{4a^4e_*}\,
    \partial_e\mathcal E_k(e_*;r,\varphi).
\]
If $e_*$ is a simple root of (3.6), then
$D_{z_0}\Phi(z_*,0)=D\bar f(z_*)$ is invertible.
The implicit function theorem applied to $\Phi(z_0,\varepsilon)=0$
then gives a unique fixed point $z_\varepsilon=z_*+O(\varepsilon)$
near $z_*$ for all sufficiently small $\varepsilon>0$. It corresponds
to a $T_k$-periodic solution of the constrained equations.

The derivative of the return map at this fixed point is
$M_\varepsilon=DP_\varepsilon(z_\varepsilon)
=I+\varepsilon T_kD\bar f(z_*)+O(\varepsilon^2)$.
Since $P_\varepsilon$ preserves area, $\det M_\varepsilon=1$ and
\[
  2-\operatorname{tr}M_\varepsilon
  =\det(M_\varepsilon-I)
  =(\varepsilon T_k)^2\det D\bar f(z_*)+O(\varepsilon^3).
\]
It follows that each non-degenerate centre gives an elliptic fixed point
and each hyperbolic saddle gives a hyperbolic fixed point.
For every $k\geq 3$, Section~3.3 gives values of $r$ and $\varphi$
for which (3.6) has four simple roots. By Proposition~3.9, these roots
yield four elliptic and four hyperbolic fixed points.

For the comparison in Section~4.2, let $\bar z(t)$ solve
$\dot{\bar z}=\varepsilon\bar f(\bar z)$ with $\bar z(0)=z(0)$.
On compact subsets of $0<G<L_k$, both time-$T_k$ maps have the
expansion $z+\varepsilon T_k\bar f(z)+O(\varepsilon^2)$ in $C^1$.
The error over one period is therefore $O(\varepsilon^2)$, and the
error carried over from the preceding period grows by a factor of at
most $1+C\varepsilon$.
Iterating in either time direction and using the $O(\varepsilon)$
displacement between returns gives
\[
  z(t)-\bar z(t)=O(\varepsilon),\qquad |t|\leq c/\varepsilon,
\]
for fixed $c>0$, provided the averaged trajectory stays in a fixed
compact subset of the interior throughout this interval.

\subsection{Numerical comparisons at prescribed resonance}
\label{sec:numerical}
We compare the time-dependent and averaged solutions at the first three
resonances. In both systems we prescribe $L=L_k$ and $kl-\Omega t=\varphi$.
Taking $\mu=a=1$, $\xi=0.0003$ and $\Omega=k$, we obtain $L_k=1$,
$T_k=2\pi$ and $\varepsilon=\eta=3\xi/r$. For the time-dependent
equations we choose the branch $l(t)=(\Omega t+\varphi)/k$
of~\eqref{rescon}.\footnote{For $k\geq 2$, choosing
$l(0)=(\varphi+2\pi j)/k$ with $j=1,\ldots,k-1$ shifts the Hamiltonian
in time by $2\pi j/\Omega$ and leaves its average over $T_k$ unchanged.}

\begin{figure}[htbp]
\centering
\small
\begin{minipage}[t]{.49\linewidth}
  \centering
  \includegraphics[width=\linewidth]{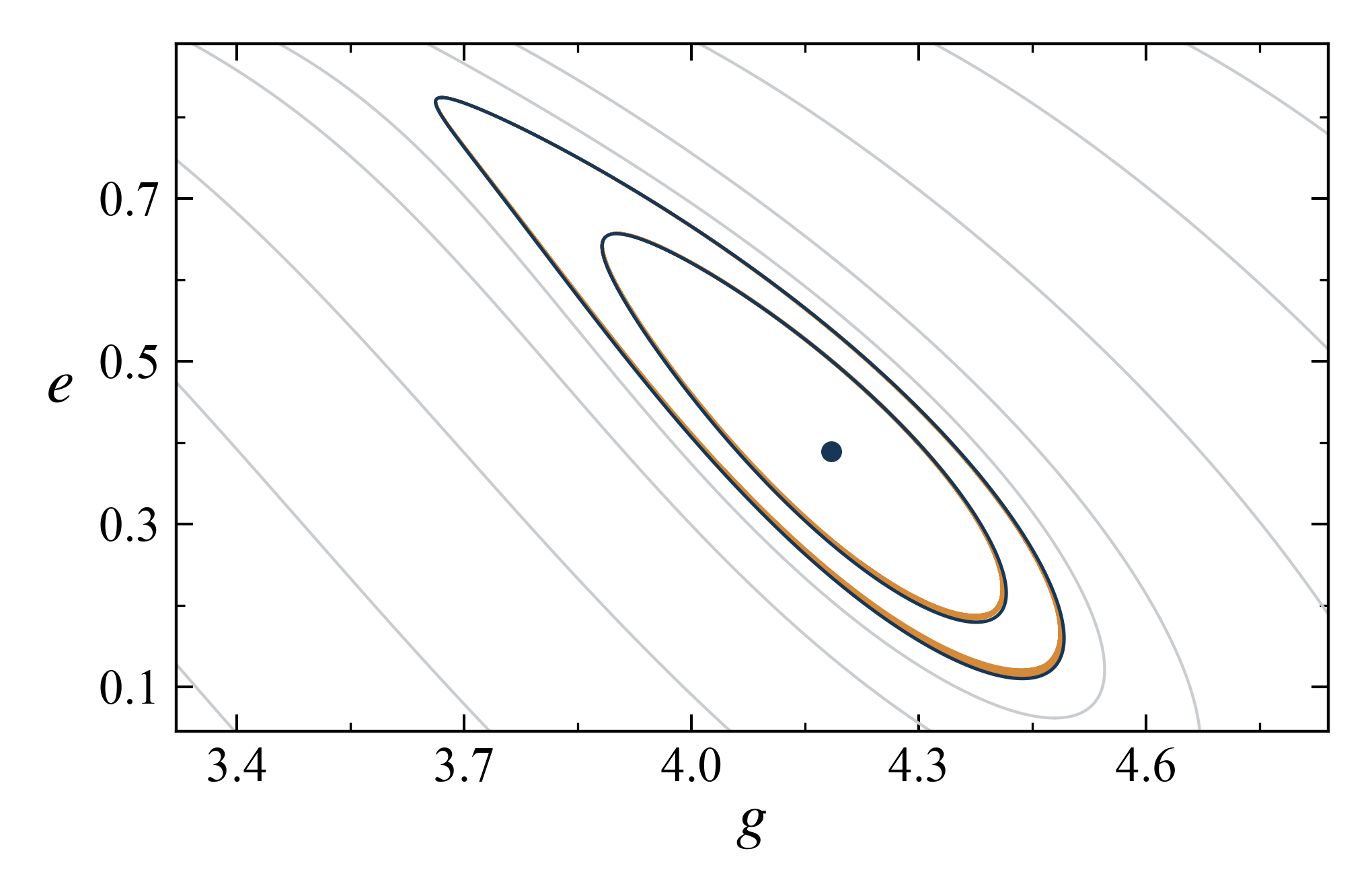}\par
  (a)\enspace $k=1,\quad r=0.9,\quad \varphi=1.75$\par
  $\overline F_{k,\varphi}=-0.50051075,\ -0.50050745$
\end{minipage}\hfill
\begin{minipage}[t]{.49\linewidth}
  \centering
  \includegraphics[width=\linewidth]{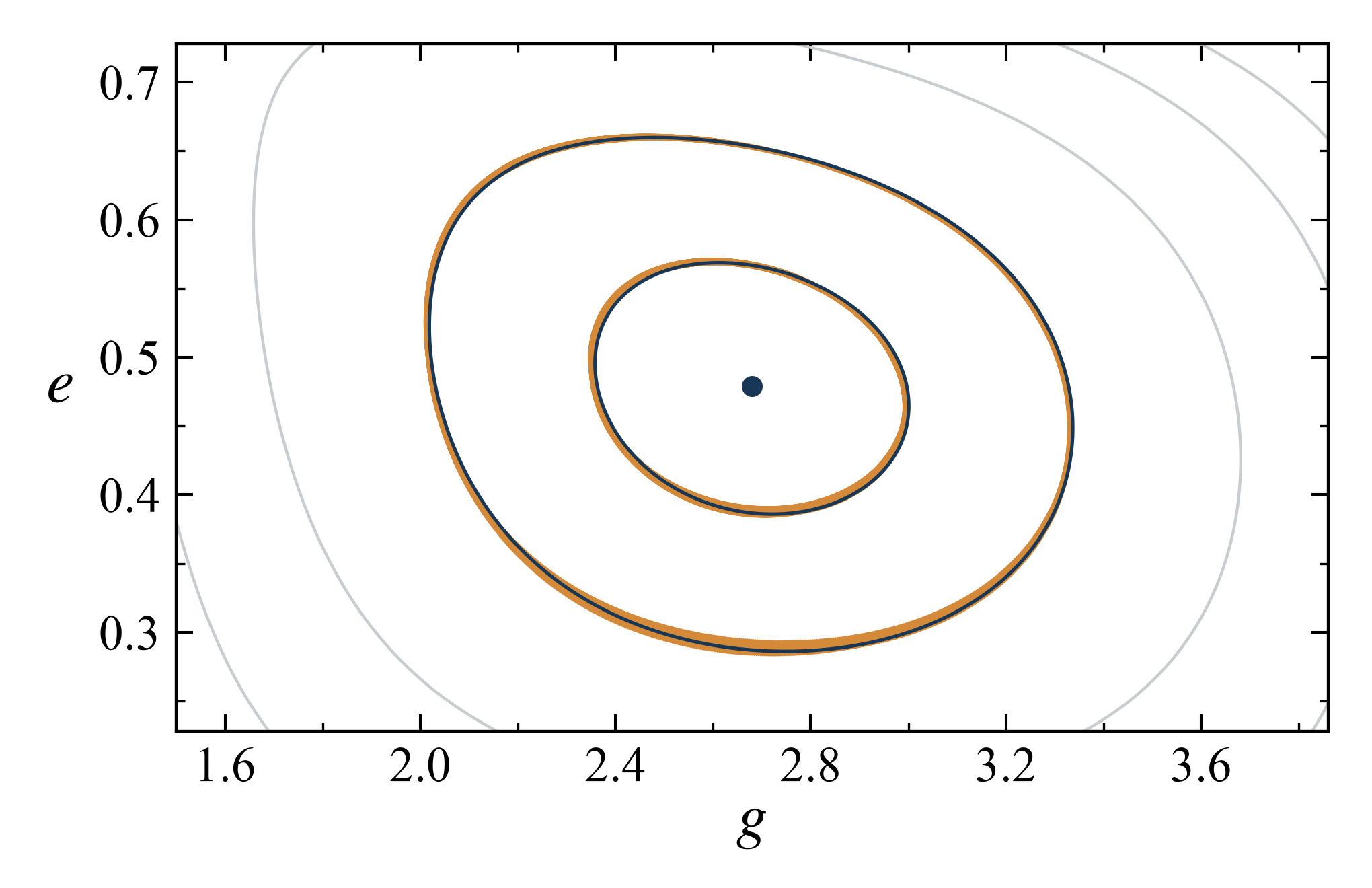}\par
  (b)\enspace $k=2,\quad r=0.3,\quad \varphi=0.15$\par
  $\overline F_{k,\varphi}=-0.49990700,\ -0.49992200$
\end{minipage}\par\medskip
\begin{minipage}[t]{.49\linewidth}
  \centering
  \includegraphics[width=\linewidth]{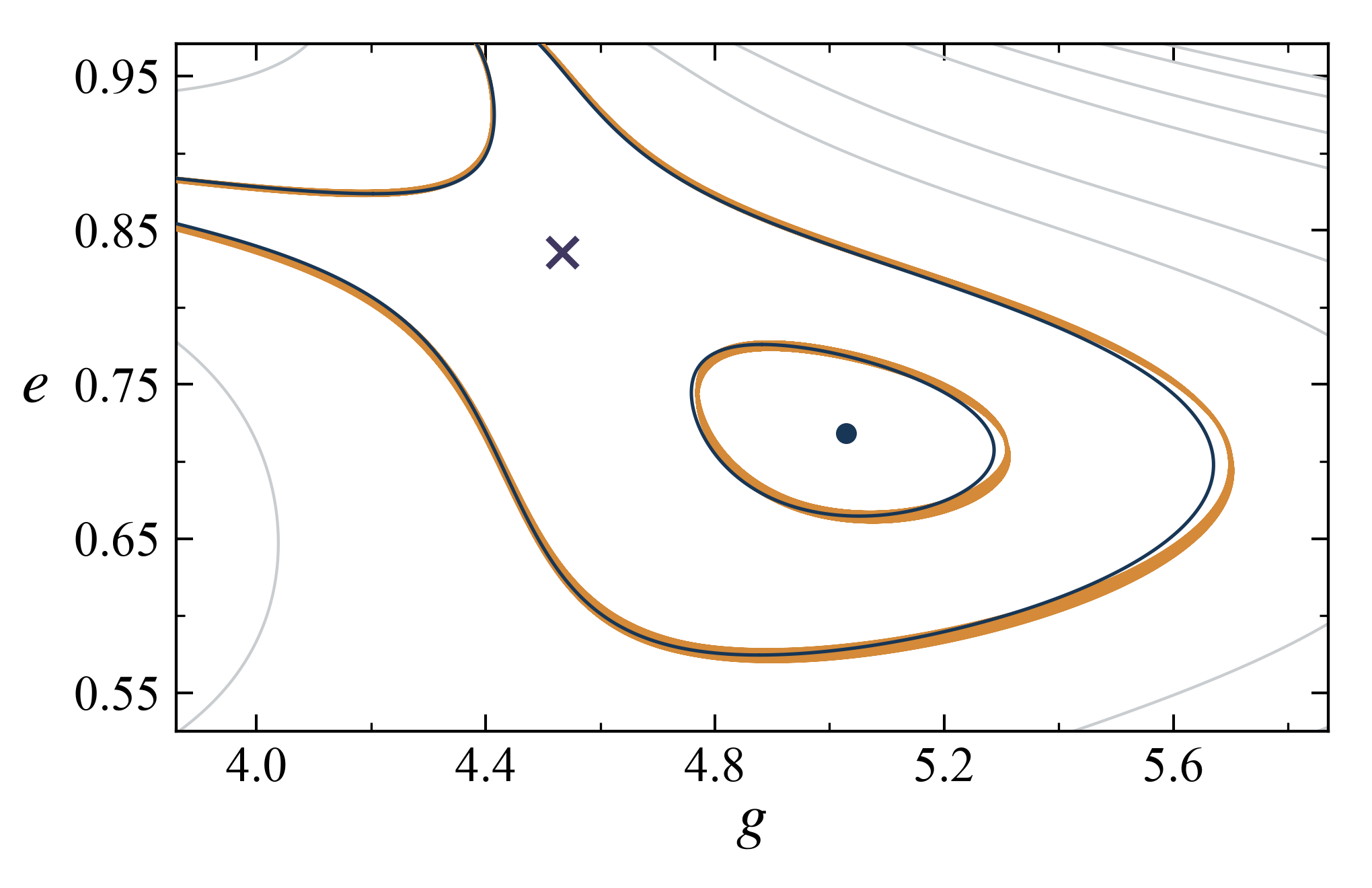}\par
  (c)\enspace $k=3,\quad r=0.15,\quad \varphi=0.15$\par
  $\overline F_{k,\varphi}=-0.50004560,\ -0.50003810$
\end{minipage}\hfill
\begin{minipage}[t]{.49\linewidth}
  \centering
  \includegraphics[width=\linewidth]{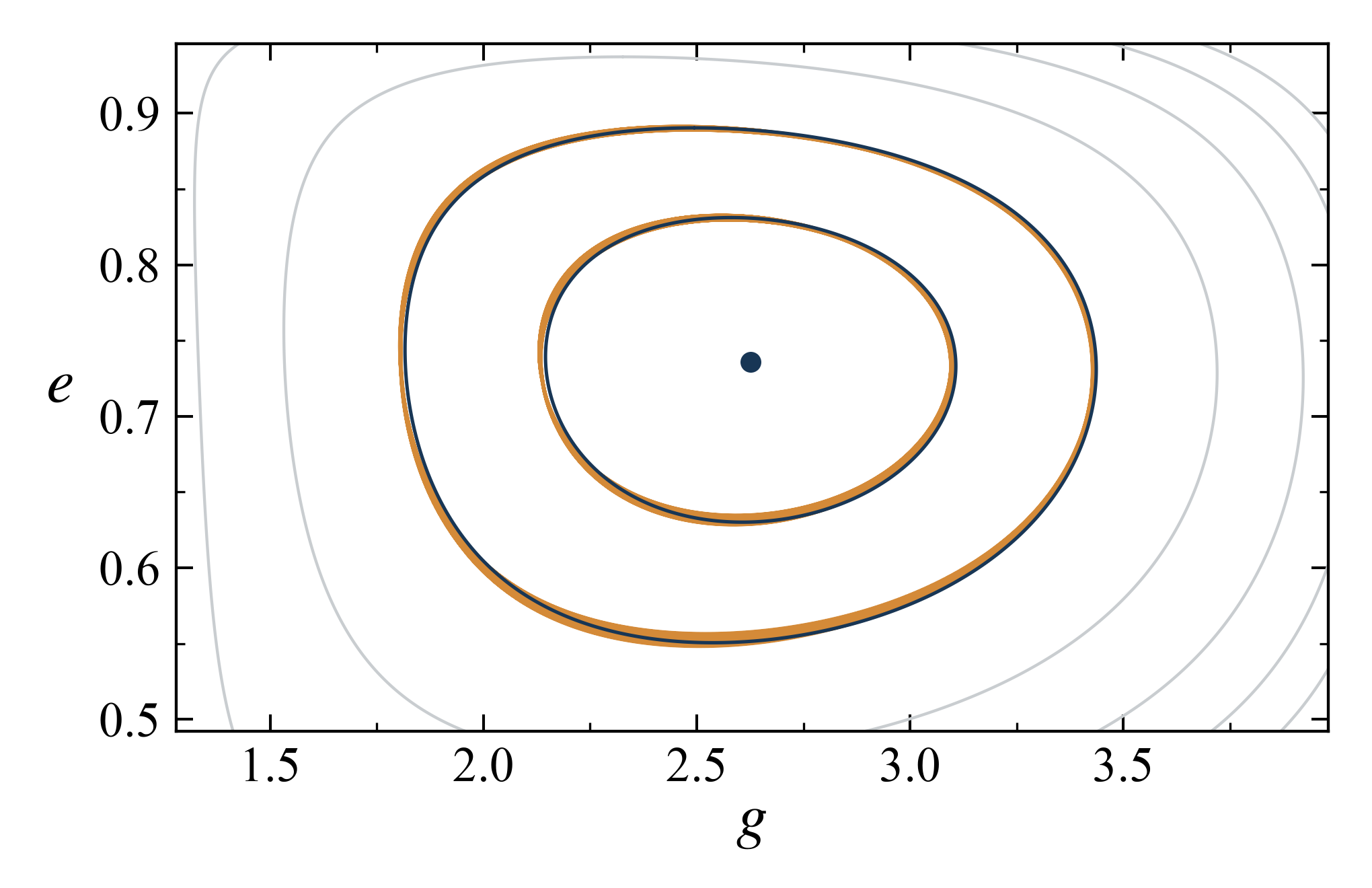}\par
  (d)\enspace $k=3,\quad r=0.12,\quad \varphi=0.15$\par
  $\overline F_{k,\varphi}=-0.49989875,\ -0.49992125$
\end{minipage}
\caption{Averaged and time-dependent trajectories near four centres.}
\label{fig:local-trajectories}
\end{figure}

The panels of Figure~\ref{fig:local-trajectories} show enlarged views
of Figures~\ref{fig:initial-phase-k1}(c), \ref{fig:initial-phase-k2}(b),
\ref{fig:initial-phase-k3}(c) and~\ref{fig:initial-phase-k3}(e),
respectively. The selected averaged orbits are shown in dark blue and
the other level curves in light grey. The orange curves are the
corresponding time-dependent trajectories. Dots mark centres and the
cross marks a saddle.

Each pair of solutions starts at the same point on the selected averaged
orbit. We choose the point of maximum eccentricity in panel~(a) and
of minimum eccentricity in panels~(b)--(d). For each closed averaged
orbit of period $\overline T$, we integrate the time-dependent equations
from $t=0$ for $55\%$ of $\overline T$ in each time direction.

\FloatBarrier

In panels~(a), (b) and~(d) of Figure~\ref{fig:local-trajectories},
the two values of $\overline F_{k,\varphi}$ below each panel refer
to the inner and outer orbits, respectively. The time-dependent
trajectories closely follow both the narrow, inclined loops in
panel~(a) and the broader loops in panels~(b) and~(d). Even on the
outer orbits, the two solutions reach nearly the same minimum and
maximum eccentricities.

At $k=3$ and $\varphi=0.15$, the field ratios in panels~(c) and~(d)
lie on opposite sides of $r_b(0.15)\simeq 0.12069$. The full averaged
phase portraits in Figure~\ref{fig:initial-phase-k3}(c) and~(e)
have eight and six equilibria, respectively.
Figure~\ref{fig:local-trajectories}(c) also shows a saddle near
the selected centre. The value of $\overline F_{k,\varphi}$ at the
saddle is approximately $-0.50004349$. On the lower level,
$-0.50004560$, the closed orbit around the centre and the open branch
above the saddle are distinct components. The open orbit just outside
the closed one lies on the higher level, $-0.50003810$. The
time-dependent trajectories follow all three curves over the intervals
shown. A small displacement is visible near the right-hand turning
points, where the orange curves reach slightly larger values of $g$.

\begin{figure}[htbp]
\centering
\small
\begin{minipage}[t]{.49\linewidth}
  \centering
  \includegraphics[width=\linewidth]{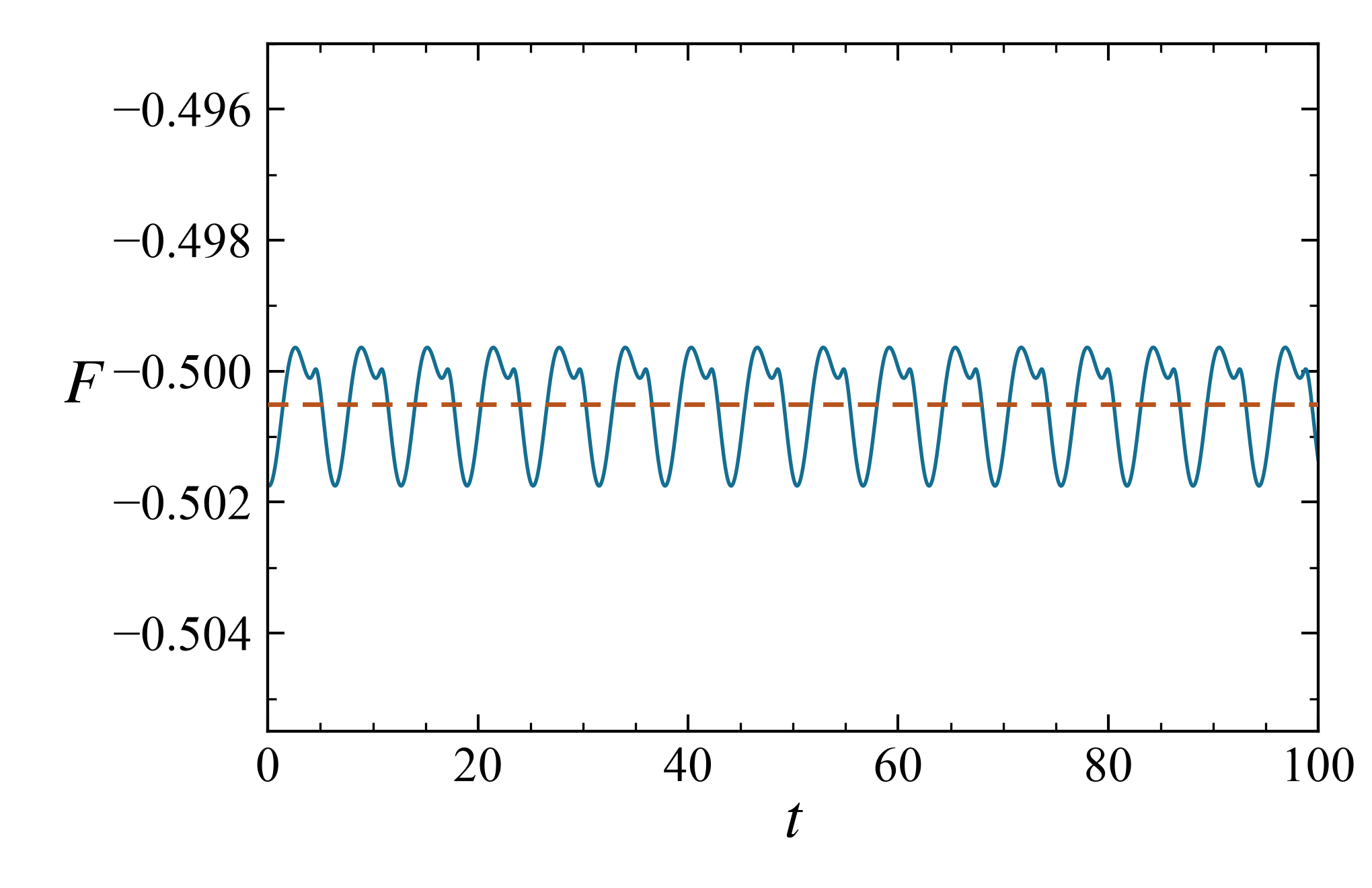}\par
  (a)\enspace $k=1,\quad r=0.9,\quad \varphi=1.75$
\end{minipage}\hfill
\begin{minipage}[t]{.49\linewidth}
  \centering
  \includegraphics[width=\linewidth]{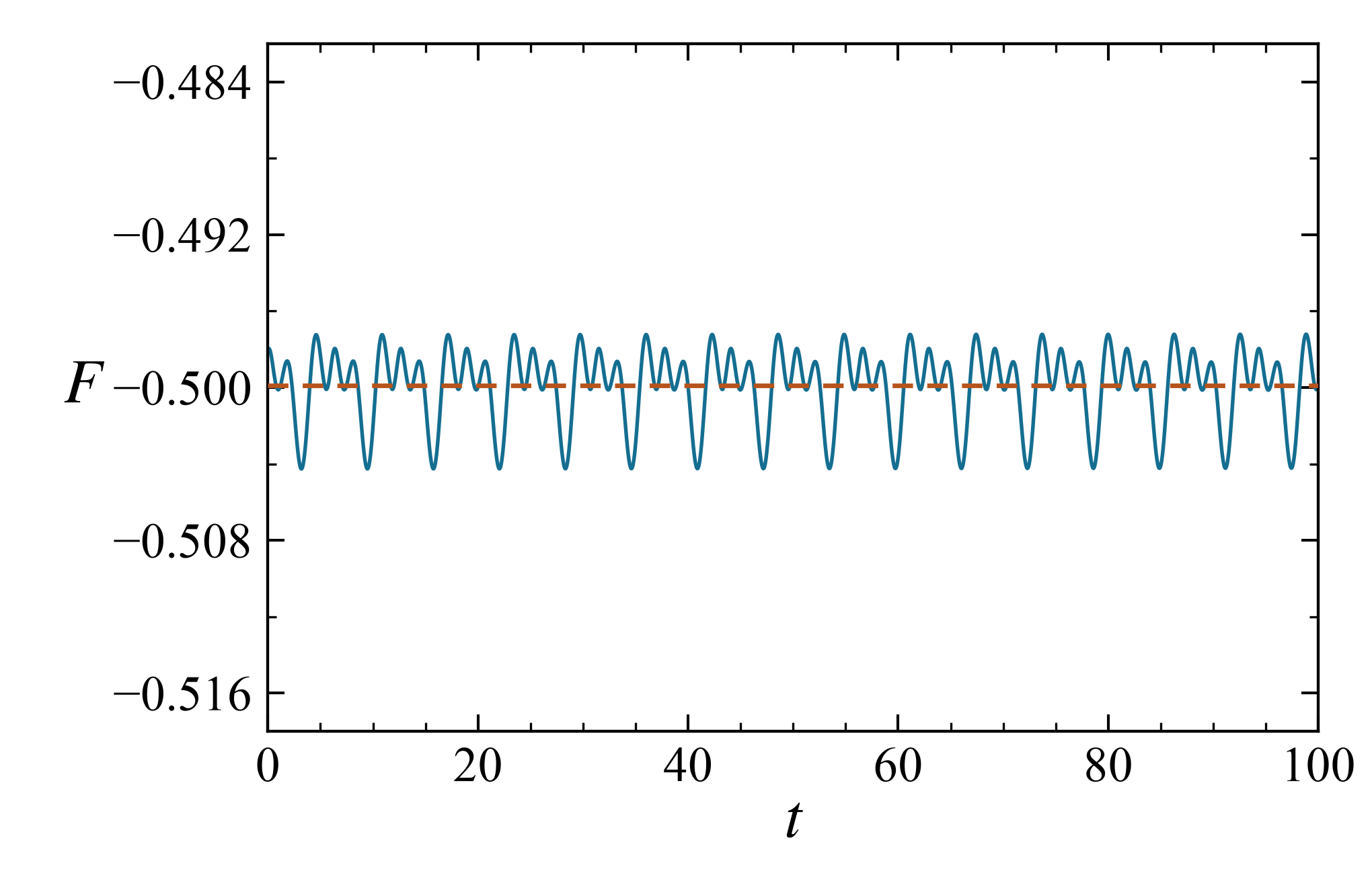}\par
  (b)\enspace $k=2,\quad r=0.3,\quad \varphi=0.15$
\end{minipage}\par\medskip
\begin{minipage}[t]{.49\linewidth}
  \centering
  \includegraphics[width=\linewidth]{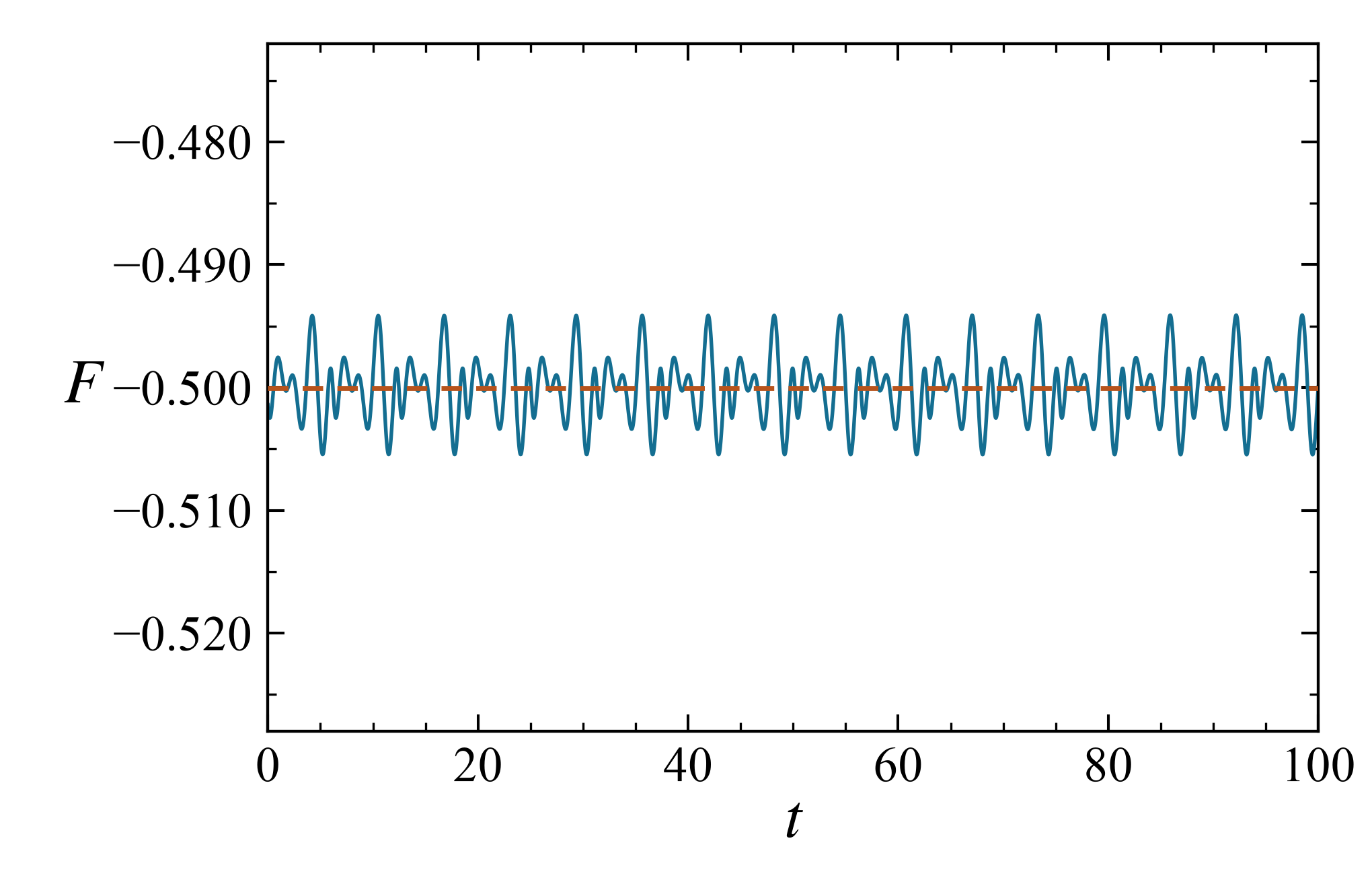}\par
  (c)\enspace $k=3,\quad r=0.15,\quad \varphi=0.15$
\end{minipage}\hfill
\begin{minipage}[t]{.49\linewidth}
  \centering
  \includegraphics[width=\linewidth]{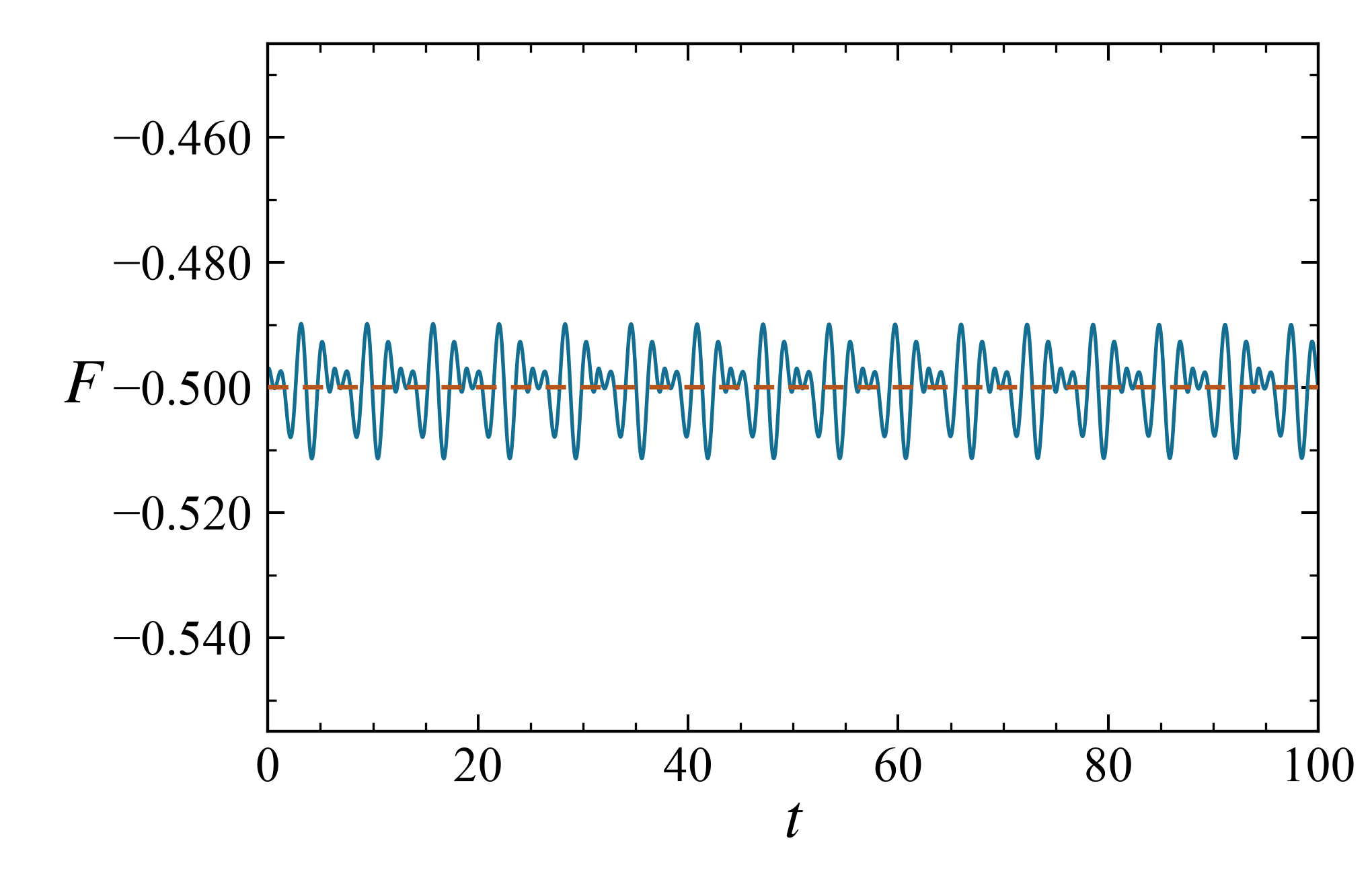}\par
  (d)\enspace $k=3,\quad r=0.12,\quad \varphi=0.15$
\end{minipage}
\caption{Time-dependent and averaged Hamiltonians.}
\label{fig:local-hamiltonians}\label{fig:weak-model-one-two}\label{fig:weak-model-three}
\end{figure}

Figure~\ref{fig:local-hamiltonians} shows the Hamiltonian $F$
in~\eqref{eq:new-exact-delaunay} along the time-dependent trajectories.
The initial points lie on the inner orbits in
Figure~\ref{fig:local-trajectories}(a), (b) and~(d) and on the closed
orbit in panel~(c). In each panel, the dashed line marks the value
$\overline F_0=\overline F_{k,\varphi}(z(0))$ of the averaged
Hamiltonian~\eqref{averageHam}. This value is conserved along the
averaged solution. In all four cases, $F$ oscillates rapidly about
this level over $0\leq t\leq 100$. The vertical scales differ across
the panels.

\FloatBarrier

To compare the two solutions at equal times, we reconstructed one
initial point per panel from the first level listed in
Figure~\ref{fig:local-trajectories} and the corresponding extremum
of $e$. We used the rounded values shown in the figure. We integrated
both systems using the fourth-order Runge--Kutta method with step size
$2\pi/8192$, shortening the last step to end at $t=100$.
We denote the eccentricity and argument of periapsis of the averaged
solution by $\overline e$ and $\overline g$.
Table~\ref{tab:stark-comparison} gives the largest differences in
these variables at the sampled times. We measure angular differences
modulo $2\pi$ using the shorter arc.

To measure the effect of the fast oscillations, we also computed the
mean of $F$ along the time-dependent trajectory over each of the
15 complete periods in Figure~\ref{fig:local-hamiltonians},
\[
  F_j=\frac{1}{T_k}\int_{jT_k}^{(j+1)T_k} F(t,z(t))\,dt,
  \qquad j=0,\ldots,14.
\]
We evaluated these integrals by the composite trapezoidal rule.
Halving the step size left all entries in
Table~\ref{tab:stark-comparison} unchanged to the precision shown.

\begin{table}[htbp]
\centering
\caption{Maximum differences at the sampled times over
\mbox{$0\leq t\leq 100$}. }
\label{tab:stark-comparison}
\smallskip
\small
\setlength{\tabcolsep}{6pt}
\renewcommand{\arraystretch}{1.15}
\begin{tabular}{@{}ccccc@{}}
\hline
Panel & $\max |e-\overline e|$ & $\max |g-\overline g|$ (rad)
      & $\max |F-\overline F_0|$ & $\max_j |F_j-\overline F_0|$ \\
\hline
(a) & $1.43\times10^{-3}$ & $1.38\times10^{-3}$ & $1.24\times10^{-3}$ & $2.55\times10^{-7}$ \\
(b) & $5.25\times10^{-3}$ & $5.40\times10^{-3}$ & $4.35\times10^{-3}$ & $3.72\times10^{-7}$ \\
(c) & $4.29\times10^{-3}$ & $5.27\times10^{-3}$ & $5.94\times10^{-3}$ & $2.14\times10^{-6}$ \\
(d) & $5.11\times10^{-3}$ & $7.23\times10^{-3}$ & $1.15\times10^{-2}$ & $1.27\times10^{-6}$ \\
\hline
\end{tabular}
\end{table}

Across the four examples, the differences in eccentricity and argument
of periapsis remain below $0.0053$ and $0.0073$~rad, respectively, at
the sampled times. Thus the two solutions agree closely in both the
shape of the orbit and the evolution of $e$ and $g$ over this interval.

The last two columns of Table~\ref{tab:stark-comparison} show how much
of the variation in $F$ disappears upon averaging. In panel~(d), for
example, the largest instantaneous deviation from $\overline F_0$ is
$1.15\times10^{-2}$, whereas the largest deviation of a period mean
is $1.27\times10^{-6}$.

This difference follows from the separation of time scales. For
$jT_k\leq t\leq(j+1)T_k$, the estimate in Section~4.1 and
$\dot{\overline z}=O(\varepsilon)$ give
$z(t)=\overline z(jT_k)+O(\varepsilon)$. Since
$\nabla_z F=O(\varepsilon)$ on compact subsets of the interior,
holding $z$ fixed at $\overline z(jT_k)$ in the integral for $F_j$
changes the mean by only $O(\varepsilon^2)$. Equation~\eqref{averageHam}
then gives
\[
  F_j=\overline F_{k,\varphi}(\overline z(jT_k))+O(\varepsilon^2)
     =\overline F_0+O(\varepsilon^2).
\]
The rapid oscillations of $F$ in Figure~\ref{fig:local-hamiltonians}
are therefore compatible with the close agreement of the trajectories
in Figure~\ref{fig:local-trajectories}.

\section{Conclusions}\label{sec:conclusions}
Under purely periodic forcing ($r=0$), the averaged system has no interior equilibrium at the first resonance and exactly two stable centres at every higher resonance. The two centres have the same eccentricity, and their arguments of periapsis are separated by $\pi$.

At every order $k\geq 3$, an arbitrarily weak constant field can increase the number of equilibria from two to six. This occurs precisely for phases in the range
\[
    0\leq\varphi<\varphi_k^*
    =\arcsin\left(\frac{k-2}{k}\right).
\]
For each such phase and all sufficiently small $r>0$, the original pair of centres persists. Two additional roots of the eccentricity equation approach zero as $r\to 0^+$. The smaller root gives two stable centres and the larger gives two hyperbolic saddles. For $\varphi_k^*\leq\varphi\leq\pi$, there are at most four equilibria and at most one ordinary fold as $r$ varies.

For $k\geq 3$, $\mathcal{E}_k$ is positive near $e=0$ and tends to $r^2-r_b^2(\varphi)$ as $e\to 1^-$. When all roots are simple, pairs of centres alternate with pairs of saddles as the eccentricity increases, starting with two centres. There are therefore two or six equilibria for $r<r_b(\varphi)$ and zero, four or eight for $r>r_b(\varphi)$. All five of these possibilities occur even when $0<\varphi<\pi$.

The numerical examples for $k=1,2,3$ show that the time-dependent trajectories near the selected centres closely follow the averaged orbits. Under the constraints $L=L_k$ and $kl-\Omega t=\varphi$, each non-degenerate equilibrium continues to a nearby fixed point of the Poincar\'e return map for sufficiently small
$\varepsilon>0$. Hence, for each $k\geq 3$, the return map can have eight distinct fixed points.

\normalem

\section*{Acknowledgements}

The authors thank Dr.\,Wentian Kuang for useful suggestions. Kaicheng Sheng thanks the Youth Foundation of Shandong Provincial Natural Science Foundation for supporting this research (Grant: ZR2026QC0020). Yifan Wang and Xiaolu Sun thank the SRTP Project at Shandong University. 

\section*{Conflict of interest}
The authors declare that they have no conflict of interest.

\section*{Declaration of AI use}
\phantomsection\label{sec:ai-declaration}
The authors used GPT-6.3 Astra to assist with some complex but straightforward parts of the mathematical derivations and a large part of the numerical code. All the results and codes are checked to be correct manually. Gemini 4 Neon assisted with the grammar and the layout. The authors are responsible for the manuscript. 

\bibliographystyle{unsrtnat}
\bibliography{reference}

\appendix
\titleformat{\section}
  {\normalfont\Large\bfseries}
  {Appendix~\thesection}
  {1em}
  {}
\section{Properties of the Bessel coefficients}
\label{app:bessel-signs}\label{app:bessel-general}

\begin{proof}[Proof of Lemma~\ref{lem:Ak-all}]
For~a), the Bessel series gives $w_k(0^+)=k$ and $J_k(x),J_k'(x)>0$ for all sufficiently small $x>0$. By Bessel's equation~\citep[Eqs.~10.2.1--10.2.2]{DLMF},
\begin{equation}\label{eq:app-A-riccati}
 (xJ_k')'=\left(\frac{k^2}{x}-x\right)J_k,\qquad
 xw_k'=k^2-x^2-w_k^2.
\end{equation}
For $0<x<k$, $xJ_k'(x)$ increases as long as $J_k(x)>0$. Thus neither $J_k$ nor $J_k'$ can have a first zero in $(0,k]$.

Let $j_{k,m}$ and $j'_{k,m}$ denote the positive zeros of $J_k$ and $J_k'$, respectively. Logarithmic differentiation of the product formulae~\citep[Eqs.~10.21.15--10.21.16]{DLMF} gives, for $x=ke$,
\begin{equation}\label{eq:app-A-products}
 \begin{aligned}
 w_k(x)&=k-2x^2\sum_{m\ge1}\frac{1}{j_{k,m}^2-x^2},\\
 \frac{eA_k'(e)}{A_k(e)}&=k-1-2x^2\sum_{m\ge1}\frac{1}{(j'_{k,m})^2-x^2}.
 \end{aligned}
\end{equation}
Both sequences are asymptotic to $m\pi$~\citep[Eqs.~10.21.19--10.21.20]{DLMF}, and $j_{k,1},j'_{k,1}>k$. Termwise differentiation in~\eqref{eq:app-A-products} therefore gives
\[
 w_k'(x)<0,\qquad
 \frac{\dd}{\dd e}\left(\frac{eA_k'(e)}{A_k(e)}\right)<0.
\]
The second identity in~\eqref{eq:app-A-riccati} now gives~\eqref{eq:bessel-w}.

Applying~\eqref{eq:bessel-w} to $w_{k+1}(x)$ in the recurrence for adjacent orders, we obtain
\begin{equation}\label{eq:app-A-adjacent}
 w_k(x)=k-\frac{x^2}{k+1+w_{k+1}(x)}
 >\sqrt{(k+1)^2-x^2}-1\ge\sqrt{2k+1}-1.
\end{equation}
In particular, $w_2(x)>1$ for $0<x\le2$, and $w_k(x)>3/2$ for $k\ge3$ and $0<x\le k$.

\medskip
\noindent For~b), $A_k(e)=2J_k'(ke)/k>0$ by~a). From~\eqref{eq:app-A-riccati},
\[
 1+\frac{eA_k'(e)}{A_k(e)}=\frac{k^2(1-e^2)}{w_k(ke)}.
\]
Thus $eA_k'(e)/A_k(e)$ decreases strictly from $k-1$ to $-1$, and $A_k'(1)=-A_k(1)$.

\medskip
\noindent For~c), the signs of $A_k'$ and $(A_k/e)'$ follow by comparing $eA_k'/A_k$ with $0$ and $1$, respectively. By~b), $A_1$ and $A_k/e$ for $k=1,2$ decrease strictly. For $k\ge2$, $A_k$ has a unique non-degenerate maximum at $e_k$. For $k\ge3$, $A_k/e$ has a unique non-degenerate maximum at $\chi_k<e_k$, and
\[
 A_k'(\chi_k)=\frac{A_k(\chi_k)}{\chi_k},\qquad
 A_k''(\chi_k)=\chi_k(A_k/e)''(\chi_k)<0.
\]

To determine the sign of $A_k''(e)=2kJ_k'''(ke)$, differentiate Bessel's equation. With $x=ke$ we have
\begin{equation}\label{eq:app-A-third}
 \frac{x^3J_k'''(x)}{J_k(x)}=(k^2+2-x^2)w_k(x)-3k^2+x^2.
\end{equation}
For $k=1$ the right-hand side is $(3-x^2)(w_1(x)-1)<0$. For $k\ge2$, at any zero of the right-hand side of~\eqref{eq:app-A-third},
\[
 w_k(x)=\frac{3k^2-x^2}{k^2+2-x^2}>1,\qquad
 (k^2+2-x^2)w_k'(x)-2x(w_k(x)-1)<0.
\]
Thus every zero is simple and the sign can change only from positive to negative.

For $k=2$, the right-hand side of~\eqref{eq:app-A-third} is $-2x^2+O(x^4)$ near zero and hence is negative throughout. For $k\ge3$, the limits at $0$ and $k$ are respectively
\[
 k(k-1)(k-2)>0,\qquad 2w_k(k)-2k^2<0.
\]
Hence $A_k''$ has a unique simple zero $\rho_k$, and $\rho_k<\chi_k$ since $A_k''(\chi_k)<0$. Comparing the maxima of $A_k/e$ and $A_k'$ gives~\eqref{eq:higher-integer-thresholds}.
\end{proof}

\begin{proof}[Proof of Lemma~\ref{lem:Bk-all}]
For~a), by~\eqref{eq:fourier-coefficients} and~\eqref{eq:bessel-w},
\[
 0<\frac{B_k(e)}{A_k(e)}=\frac{k\sqrt{1-e^2}}{w_k(ke)}<1,\qquad
 \frac{eB_k'(e)}{B_k(e)}=w_k(ke)-\frac{1}{1-e^2}.
\]
The last expression decreases from $k-1$ to $-\infty$ with strictly negative derivative.

\medskip
\noindent For~b), the series at zero gives $B_1(0)=1$ and $B_k(0)=0$ for $k\ge2$. Since $B_k(1)=0$ for all $k$, part~a) gives the strict decrease of $B_1$ and the unique non-degenerate maximum of $B_k$ at $\widetilde e_k$ for $k\ge2$.

At $e=e_k$, \eqref{eq:Ak-log-derivative} gives $w_k(ke_k)=k^2(1-e_k^2)$. By~\eqref{eq:Bk-log-derivative} and~\eqref{eq:bessel-w},
\[
 \frac{e_kB_k'(e_k)}{B_k(e_k)}=w_k(ke_k)-\frac{k^2}{w_k(ke_k)}<0.
\]
Hence $\widetilde e_k<e_k$.
\end{proof}

\subsection{Derivative signs for the first two resonances}
\phantomsection\label{sec:phase-shape-signs}
For Propositions~\ref{prop:positive-bias-first} and~\ref{prop:positive-bias-second}, let $t=e^2$ and let $\mathcal B(t)$ denote either $A_k^2(e)$ or $B_k^2(e)$. Then $p_{k,\varphi}(e)$ is the weighted sum of the corresponding derivatives $\mathcal B'(t)$ with weights $\cos^2\varphi$ and $\sin^2\varphi$. Primes on functions of $t$ denote differentiation with respect to $t$.

By the product formulae used in~\eqref{eq:app-A-products}, $\mathcal B(t)/t^{k-1}$ is a positive constant times a product of factors $1-t/\lambda$ with $\lambda>1$ and, for $B_k^2$, the additional factor $1-t$. The derivatives of this product alternate in sign on $[0,1]$.

Let $F$ be one of these products, $\mathcal B$ or any of their derivatives. Then
\begin{equation}\label{eq:app-A-product-sign}
 (F')^2-FF''\ge0.
\end{equation}
Indeed, each finite product has only real zeros, as do its derivatives by Rolle's theorem. If $\lambda_j$ are the zeros of such a polynomial $F$, counted with multiplicity, then
\[
 -\left(\frac{F'}F\right)'=\sum_j\frac{1}{(t-\lambda_j)^2}\ge0\qquad\text{for }F(t)\ne0.
\]
Inequality~\eqref{eq:app-A-product-sign} follows at the zeros by continuity and for the infinite products by locally uniform convergence.

\medskip
\noindent a) Let $k=1$. Put $\mathcal J_1(t)=2J_1(e)/e$. Since $\mathcal J_1>0$, $\mathcal J_1'<0$ and $\mathcal J_1''\ge0$, the identity $h_1(e)=(1/e-e)\mathcal J_1(t)$ gives $h_1'(e)<0$ and
\[
 e^3h_1''(e)=2\mathcal J_1-(2t+6t^2)\mathcal J_1'
             +4t^2(1-t)\mathcal J_1''>0.
\]
By convexity of $\mathcal B''$ and the sign of $\mathcal B'''(0)$,
\begin{align*}
 \frac{\dd^2}{\dd e^2}\mathcal B'(e^2)
 &=2\mathcal B''(t)+4t\mathcal B'''(t)\\
 &\ge 2\mathcal B''(0)+6t\mathcal B'''(0)\\
 &\ge 2\mathcal B''(0)+6\mathcal B'''(0).
\end{align*}
By the first four terms of the Bessel series, $2\mathcal B''(0)+6\mathcal B'''(0)$ equals $5/384$ for $A_1^2$ and $43/384$ for $B_1^2$. Thus $p_{1,\varphi}''(e)>0$. Since $p_{1,\varphi}'(0^+)=0$, we also have $p_{1,\varphi}'(e)>0$.

\medskip
\noindent b) Let $k=2$. Write
\[
 \mathcal B(t)=tQ(t),\qquad H_2(t)=h_2(e)=\frac{2(1-t)J_2(2e)}{t}.
\]
The product formulae give $Q'<0$, $Q''\ge0$ and $H_2'<0$. At $t=1$, Bessel's equation gives
\[
 \frac{\mathcal B''(1)}{J_2^2(2)}=
 \begin{cases}
  w_2(2)[w_2(2)-2]/2, & \mathcal B(t)=A_2^2(e),\\
  2[1-w_2(2)], & \mathcal B(t)=B_2^2(e).
 \end{cases}
\]
Both values are negative by~\eqref{eq:app-A-adjacent} and~\eqref{eq:bessel-w}. Applying~\eqref{eq:app-A-product-sign} to $Q'$ shows that $-Q''/Q'$ is nonnegative and nondecreasing. Hence
\[
 \frac{\mathcal B''(t)}{Q'(t)}=2+t\frac{Q''(t)}{Q'(t)}
 \ge\frac{\mathcal B''(1)}{Q'(1)}>0,
\]
so $\mathcal B''(t)<0$.

We next compare the logarithmic derivatives of $-\mathcal B''$ and $-H_2'$. By~\eqref{eq:app-A-product-sign},
\begin{align*}
 -\frac{\mathcal B'''(t)}{\mathcal B''(t)}
 &\ge-\frac{\mathcal B'''(0)}{\mathcal B''(0)}\ge\frac{31}{20},\\
 -\frac{H_2''(t)}{H_2'(t)}
 &\le-\frac{H_2''(1)}{H_2'(1)}=2-w_2(2)<1.
\end{align*}
Here $-\mathcal B'''(0)/\mathcal B''(0)$ equals $25/16$ for $A_2^2$ and $31/20$ for $B_2^2$. Thus $\mathcal B''/H_2'$ is positive and has a strictly negative derivative.

Taking the weighted sum and using $\dd t/\dd e=2e$, we obtain, for $0<e<1$,
\[
 h_2'(e)<0,\qquad p_{2,\varphi}'(e)<0,\qquad
 \frac{\dd}{\dd e}\left(\frac{p_{2,\varphi}'(e)}{h_2'(e)}\right)<0.
\]
Moreover, $h_2'(1^-)<0$ and $p_{2,\varphi}'(1^-)<0$.

\section{The number of roots and the occurrence of folds}
\label{app:high-root-bound}\label{app:normalised-derivatives}

Let $k\ge3$, $r\ge0$ and $0\le\varphi\le\pi$. For the proof of Lemma~\ref{thm:higher-revised}, put
\[
 t=e^2,\qquad \beta_k(t)=\frac{k^2t}{2J_k(ke)},\qquad w(t)=w_k(ke).
\]
For $i=u,l$, put $R_i(t)=r_i(\sqrt t)$. On intervals where the discriminant of~\eqref{eq:initial-phase-root} in $r$ is positive, $r_i'(e)=2eR_i'(e^2)$. Thus $r_i'$ and $R_i'$ have the same sign at corresponding points and their zeros have the same multiplicities.

By~\eqref{eq:fourier-coefficients}, \eqref{eq:Ak-log-derivative} and~\eqref{eq:Bk-log-derivative}, $\beta_k(t)h_k(e)=k^2(1-t)$ and
\begin{equation}\label{eq:app-B-normalised}
 \begin{aligned}
 P_\varphi(t)&=\beta_k^2(t)p_{k,\varphi}(e)\\
 &=k^2(1-t)w-w^2\cos^2\varphi-k^2\sin^2\varphi,\\
 f(t)&=\beta_k^2(t)\mathcal E_k(e;r,\varphi)\\
 &=r^2\beta_k^2-rk^2(1-t)\beta_k\cos\varphi+P_\varphi.
 \end{aligned}
\end{equation}
Since $\beta_k>0$ and $\dd t/\dd e=2e>0$, the change of variable preserves the multiplicity of each root. At a root $e_*$ of~\eqref{eq:initial-phase-root},
\[
 f'(e_*^2)=\frac{\beta_k^2(e_*^2)}{2e_*}
 \frac{\partial\mathcal E_k}{\partial e}(e_*;r,\varphi).
\]

\begin{lemma}\label{lem:normalised-derivatives}
Let $U=-(\beta_k^2)'''$ and $V=-[(1-t)\beta_k]'''$. For $0<t\le1$, we have
\begin{enumerate}
 \item[a)] $w>3/2$, $P_\varphi'<-9k^2/10$, $P_\varphi'''>0$ and $P_\varphi^{(4)}>0$.
 \item[b)] $\beta_k''>0$, $U'<0$ and $V>0$. If $U>0$, then $(V/U)'>0$.
\end{enumerate}
\end{lemma}

\begin{proof}
For~a), $w>3/2$ by~\eqref{eq:app-A-adjacent}. Let $\lambda_m=j_{k,m}^2/k^2>1$. By~\eqref{eq:app-A-products},
\[
 \nu=-w'=2\sum_{m\ge1}\frac{\lambda_m}{(\lambda_m-t)^2}>0.
\]
All derivatives of $\nu$ are positive. Comparing the summands and applying the Cauchy--Schwarz inequality, we obtain
\begin{equation}\label{eq:app-B-nu}
 (1-t)\nu''<3\nu',\qquad (1-t)\nu'''<4\nu'',\qquad
 3(\nu')^2\le2\nu\nu''.
\end{equation}
By~\eqref{eq:app-A-riccati},
\[
 2t\nu=w^2-k^2(1-t),\qquad 2t\nu'=k^2-2(w+1)\nu.
\]
Hence $2\nu<k^2/(w+1)$ and $2(1-t)\nu<w$. Differentiating~\eqref{eq:app-B-normalised} gives
\begin{align*}
 P_\varphi'&=-k^2w-[k^2(1-t)-2w\cos^2\varphi]\nu\\
 &\le-w(k^2-2\nu)<-\frac{k^2w^2}{w+1}<-\frac{9k^2}{10}.
\end{align*}

Since $k^2-3\nu\cos^2\varphi>0$ and $3(1-t)\nu<2w$, the first inequality in~\eqref{eq:app-B-nu} yields
\begin{align*}
 P_\varphi'''&=3(k^2-2\nu\cos^2\varphi)\nu'-[k^2(1-t)-2w\cos^2\varphi]\nu''\\
 &\ge(k^2-3\nu\cos^2\varphi)[3\nu'-(1-t)\nu'']>0.
\end{align*}
Using the other two inequalities in~\eqref{eq:app-B-nu}, we obtain
\begin{align*}
 P_\varphi^{(4)}&=4(k^2-2\nu\cos^2\varphi)\nu''-6(\nu')^2\cos^2\varphi\\
 &\quad-[k^2(1-t)-2w\cos^2\varphi]\nu'''\\
 &\ge(k^2-3\nu\cos^2\varphi)[4\nu''-(1-t)\nu''']>0.
\end{align*}

\medskip
\noindent For~b), let $s_m=t/(\lambda_m-t)$. Taking logarithmic derivatives of the product for $\beta_k$, we obtain, for $1\le j\le4$,
\begin{equation}\label{eq:app-B-alpha}
 \alpha_j=(-t)^j\frac{\dd^j}{\dd t^j}\log\beta_k(t)
 =(j-1)!\left[\frac{k-2}{2}+(-1)^j\sum_{m\ge1}s_m^j\right].
\end{equation}
In particular, $\alpha_1=(w-2)/2$ and $\alpha_2>0$. The Cauchy--Schwarz inequality applied to the sums with powers $2,3,4$ gives
\begin{equation}\label{eq:app-B-CS}
 2\alpha_2\alpha_4\ge3\alpha_3^2.
\end{equation}
Completing the square in $\alpha_3$, we have
\begin{align*}
 -\frac{t^4U'}{2\beta_k^2}
 &=8\alpha_1^4+24\alpha_1^2\alpha_2+6\alpha_2^2+8\alpha_1\alpha_3+\alpha_4\\
 &\ge8\alpha_1^4+\frac{40}{3}\alpha_1^2\alpha_2+6\alpha_2^2>0.
\end{align*}
Thus $U'<0$.

To prove $V>0$, put
\[
 Q=\frac{t^2\beta_k''}{\beta_k}=\alpha_1^2+\alpha_2>0,\qquad
 R=-\frac{t\beta_k'''}{\beta_k''}.
\]
Then $\beta_k''>0$ and $QR=\alpha_1^3+3\alpha_1\alpha_2+\alpha_3$. In terms of $R$,
\begin{equation}\label{eq:app-B-UV}
 U=\frac{2\beta_k\beta_k''}{t}(R+3\alpha_1),\qquad
 V=\frac{\beta_k''}{t}[3t+(1-t)R].
\end{equation}
Since $(1-t)s_m<t$, \eqref{eq:app-B-alpha} gives $(1-t)\alpha_3>-2t\alpha_2$. Hence
\begin{align*}
 Q[3t+(1-t)R]
 &>[3t+(1-t)\alpha_1]\alpha_1^2\\
 &\quad+[t+3(1-t)\alpha_1]\alpha_2.
\end{align*}
Both brackets are positive for $\alpha_1\ge0$. If $\alpha_1<0$, then $3/2<w<2$ and $k^2(1-t)<w^2<4$. Thus $\alpha_1>-1/4$ and $t>5/9$, so both brackets are again positive. This proves $V>0$.

It remains to prove $(V/U)'>0$ where $U>0$. By~\eqref{eq:app-B-UV}, $R+3\alpha_1>0$. Let $T=t^2\beta_k^{(4)}/\beta_k''$. Then
\begin{align*}
 tR'&=R+R^2-T,\qquad t\alpha_1'=\alpha_1-\alpha_2,\\
 QT&=3Q^2-2\alpha_1^4+4\alpha_1\alpha_3+\alpha_4.
\end{align*}
Differentiating the quotient in~\eqref{eq:app-B-UV} gives
\begin{equation}\label{eq:app-B-quotient}
 \begin{aligned}
 2\beta_k t(R+3\alpha_1)^2\left(\frac{V}{U}\right)'
 &=3Q[3t+(1-t)R]\\
 &\quad+[(1-t)\alpha_1-t](4R^2-3T).
 \end{aligned}
\end{equation}
We consider the sign of $(1-t)\alpha_1-t$ in~\eqref{eq:app-B-quotient}.

\smallskip
\noindent\textit{i)} Let $t\ge(1-t)\alpha_1$. Substitution of $QR$ and $QT$ and application of~\eqref{eq:app-B-CS} yield
\begin{align*}
 Q^2(9Q-4R^2+3T)
 &\ge\frac{(\alpha_3+4\alpha_1^3)^2}{2}
  +\frac{(3\alpha_1\alpha_3-4\alpha_2^2)^2}{2\alpha_2}\\
 &\quad+2\alpha_2(12\alpha_1^4+9\alpha_1^2\alpha_2+5\alpha_2^2)>0.
\end{align*}
The right-hand side of~\eqref{eq:app-B-quotient} can be written as
\[
 [t-(1-t)\alpha_1](9Q-4R^2+3T)+3(1-t)Q(R+3\alpha_1).
\]
Both terms are nonnegative and cannot vanish simultaneously. Hence $(V/U)'>0$.

\smallskip
\noindent\textit{ii)} Let $t<(1-t)\alpha_1$. Then $0<s_m<t/(1-t)<\alpha_1$. From~\eqref{eq:app-B-alpha},
\begin{align*}
 Q(R-\alpha_1-2)&=2\sum_{m\ge1}s_m(1+s_m)(\alpha_1-s_m)>0,\\
 4\alpha_1\alpha_3+\alpha_4
 &=(8\alpha_1+6)\frac{k-2}{2}+\sum_{m\ge1}(6s_m-8\alpha_1)s_m^3\\
 &\le(8\alpha_1+6)\alpha_2.
\end{align*}
Moreover, $2(1-t)\nu<w$ gives
\[
 0<Q-\alpha_1(\alpha_1+1)=\alpha_2-\alpha_1=\frac{t\nu}{2}
 <\frac{t(\alpha_1+1)}{2(1-t)}.
\]
Substituting $R>\alpha_1+2$ and $QT\le3Q^2-2\alpha_1^4+(8\alpha_1+6)\alpha_2$, we obtain
\begin{align*}
 4R^2-3T&\ge\alpha_1(\alpha_1+1)-2
 -\left(9+\frac{6\alpha_1(\alpha_1+3)}{Q}\right)(\alpha_2-\alpha_1)\\
 &>-2-\frac{3(5\alpha_1+9)t}{2(1-t)}.
\end{align*}
Since $0<(1-t)\alpha_1-t<(1-t)\alpha_1$, \eqref{eq:app-B-quotient} gives
\begin{align*}
 2\beta_k t(R+3\alpha_1)^2\left(\frac{V}{U}\right)'
 &>[9t+(3\alpha_1+6)(1-t)]\alpha_1(\alpha_1+1)\\
 &\quad-\alpha_1\left[2(1-t)+\tfrac32(5\alpha_1+9)t\right]\\
 &=\alpha_1\left[(3\alpha_1^2+9\alpha_1+4)(1-t)+\tfrac32(\alpha_1-3)t\right]\\
 &>\alpha_1(1-t)\left(3\alpha_1^2+\tfrac92\alpha_1+4\right)>0,
\end{align*}
where the last estimate follows from $t<(1-t)\alpha_1$. This proves~b).
\end{proof}

\subsection{The number of roots}
We apply Lemma~\ref{lem:normalised-derivatives} to $f$ in~\eqref{eq:app-B-normalised}.

\medskip
\noindent First let $r=0$, or let $r>0$ and $\pi/2\le\varphi\le\pi$. At a root of $f$, the first two terms of $f$ in~\eqref{eq:app-B-normalised} are nonnegative. Since $w<k$, we have $P_\varphi\ge-k^2$ and hence
\[
 0\le 2r^2\beta_k^2-rk^2(1-t)\beta_k\cos\varphi\le-2P_\varphi\le2k^2.
\]
Using $2t\beta_k'/\beta_k=2-w$, we obtain
\[
 f'=\frac{2-w}{2t}\big[2r^2\beta_k^2-rk^2(1-t)\beta_k\cos\varphi\big]
    +rk^2\beta_k\cos\varphi+P_\varphi'.
\]
The first term is nonpositive for $w\ge2$. If $w<2$, then $k\sqrt{1-t}<w<2$ by~\eqref{eq:bessel-w}, so $t>5/9$. Since $w>3/2$, the first term is less than $9k^2/10$. By Lemma~\ref{lem:normalised-derivatives}~a), $f'<0$ at every root. Thus there is at most one root, necessarily simple.

\medskip
\noindent Next let $r>0$ and $0\le\varphi<\pi/2$. We have
\[
 f'''=-r^2U+rk^2V\cos\varphi+P_\varphi'''>0\qquad\text{if }U\le0.
\]
Since $U'<0$, the set where $U>0$ is an interval if nonempty. On this interval Lemma~\ref{lem:normalised-derivatives} gives
\[
 \left(\frac{f'''}U\right)'=rk^2\cos\varphi\left(\frac{V}{U}\right)'
   +\left(\frac{P_\varphi'''}U\right)'>0.
\]
Thus $f'''$ has at most one zero, necessarily simple. By Rolle's theorem, $f$ has at most four zeros in $(0,1)$, counted with multiplicity.

\subsection{The phase threshold for a fold}
\phantomsection\label{app:phase-thresholds}
Let $\varphi_k^*\le\varphi<\pi/2$. To prove Proposition~\ref{prop:fold-revised}~c), we locate the common point of the two branches and determine the sign of $r_u'(1^-)$.

\medskip
\noindent a) Multiplying the discriminant of~\eqref{eq:initial-phase-root} with respect to $r$ by $\beta_k^2/4$, we obtain
\begin{equation}\label{eq:app-B-discriminant}
 \Delta_\varphi(t)=\tfrac14 k^4(1-t)^2\cos^2\varphi-P_\varphi(t).
\end{equation}
The endpoint limits are
\[
 \Delta_\varphi(0^+)=k^2\left[\frac{k^2\cos^2\varphi}{4}-(k-1)\right]\le0,
 \qquad \Delta_\varphi(1^-)=\beta_k^2(1)r_b^2(\varphi)>0.
\]
Since $eh_k'(e)/h_k(e)=w(t)-2/(1-t)$ decreases from $k-2$ to $-\infty$, $h_k$ has a unique maximum at $e_h$, where $(1-e_h^2)w(e_h^2)=2$. By~\eqref{eq:app-B-discriminant},
\[
 \frac{\Delta_\varphi(e_h^2)}{k^2}=
 \cos^2\varphi\left[1+\left(\frac{k}{w(e_h^2)}-\frac{w(e_h^2)}{k}\right)^2\right]-1.
\]
By~\eqref{eq:bessel-w}, $w^3(e_h^2)>2k^2$. Thus $1<k/w(e_h^2)<s$, where $s=(k/2)^{1/3}$. Since
\[
 (s^3-1)^2-(2s^3-1)(s-s^{-1})^2
 =(s-1)^2\big[s^2(s^2-1)+2+2s^{-1}+s^{-2}\big]>0,
\]
we have
\[
 \frac{k}{w(e_h^2)}-\frac{w(e_h^2)}{k}<s-s^{-1}
 <\frac{k-2}{2\sqrt{k-1}}=\tan\varphi_k^*\le\tan\varphi.
\]
Consequently $\Delta_\varphi(e_h^2)<0$.

By Lemma~\ref{lem:normalised-derivatives}~a), $\Delta_\varphi'''=-P_\varphi'''<0$ and $\Delta_\varphi'(1^-)=-P_\varphi'(1^-)>0$. By strict concavity of $\Delta_\varphi'$, the set where $\Delta_\varphi'>0$ is an interval with right endpoint $1$. Since $\Delta_\varphi(0^+)\le0$, any zero in $(0,1)$ must lie in this interval. The signs at $e_h^2$ and $1^-$ now give a unique zero $e_0^2$, with $e_h<e_0<1$ and $\Delta_\varphi'(e_0^2)>0$.

Completing the square gives
\[
 \mathcal E_k(e;r,\varphi)=\left(r-\frac{h_k(e)}2\cos\varphi\right)^2
 -\frac{\Delta_\varphi(e^2)}{\beta_k^2(e^2)}.
\]
At the common value $r=h_k(e_0)\cos\varphi/2$ of the two branches,
\[
 \frac{\partial\mathcal E_k}{\partial e}(e_0;r,\varphi)
 =-\frac{2e_0\Delta_\varphi'(e_0^2)}{\beta_k^2(e_0^2)}<0.
\]
Hence $e_0$ is a simple root.

For $e_0^2<t<1$, we have
\[
 \big[2\Delta_\varphi\Delta_\varphi''-(\Delta_\varphi')^2\big]'
 =2\Delta_\varphi\Delta_\varphi'''<0.
\]
The expression in brackets is negative at $e_0^2$, so $(\sqrt{\Delta_\varphi})''<0$ throughout $(e_0^2,1)$. The tangent line inequality gives
\[
 \sqrt{\Delta_\varphi(t)}+(1-t)(\sqrt{\Delta_\varphi})'(t)
 \ge\sqrt{\Delta_\varphi(1^-)}>0.
\]
Thus the quotient
\[
 \frac{R_l(t)}{h_k(e)}=\frac{\cos\varphi}{2}
 -\frac{\sqrt{\Delta_\varphi(t)}}{k^2(1-t)}
\]
has strictly negative derivative with respect to $t$. Since $e_0>e_h$, we have $R_l'(t)<0$ wherever $R_l(t)>0$.

For the upper branch, $\beta_k R_u=k^2(1-t)\cos\varphi/2+\sqrt{\Delta_\varphi}$. By Lemma~\ref{lem:normalised-derivatives}~b),
\[
 (\beta_k^2R_u')'=\beta_k(\sqrt{\Delta_\varphi})''-\beta_k''\beta_k R_u<0.
\]
As $t$ decreases to $e_0^2$, $R_u'(t)\to+\infty$. Hence $R_u$ either increases throughout $(e_0^2,1)$ or has a unique non-degenerate maximum.

\medskip
\noindent b) For $\varphi_k^*\le\varphi<\pi/2$, part~a) gives a fold precisely when $r_u'(1^-)=2R_u'(1^-)<0$. We determine the sign of this derivative for $0\le\varphi\le\pi/2$. Differentiating along the upper branch at fixed $\varphi$, we obtain
\[
 \frac{\partial\mathcal E_k}{\partial e}(e;r_u(e),\varphi)
 +r_u'(e)\frac{\partial\mathcal E_k}{\partial r}(e;r_u(e),\varphi)=0.
\]
Since $r_u(1^-)=r_b(\varphi)$ and $h_k(1^-)=0$, we have
\[
 \lim_{e\to1^-}\frac{\partial\mathcal E_k}{\partial r}(e;r_u(e),\varphi)
 =2r_b(\varphi).
\]
Taking the limit in the differentiated equation gives
\begin{equation}\label{eq:app-B-endpoint}
 D_k(\varphi)=\lim_{e\to1^-}\frac{\partial\mathcal E_k}{\partial e}(e;r_b(\varphi),\varphi)
 =-2r_b(\varphi)r_u'(1^-).
\end{equation}

Using $B_kB_k'=(B_k^2)'/2$ and Bessel's equation in~\eqref{eq:Ek-pz-form}, we obtain
\begin{align*}
 h_k'(1^-)&=-4J_k(k),\\
 p_{k,0}'(1^-)&=\frac{8J_k^2(k)w_k(k)[2w_k(k)-k^2]}{k^4},\\
 p_{k,\pi/2}'(1^-)&=\frac{16J_k^2(k)[1-w_k(k)]}{k^2}.
\end{align*}
Substitution of $r_b(\varphi)$ in~\eqref{eq:app-B-endpoint} yields
\begin{equation}\label{eq:app-B-phase}
 \begin{aligned}
 \frac{k^2D_k(\varphi)}{8J_k^2(k)}
 &=\sqrt{k^2\cos^2\varphi-[k^2-w^2(1)]\cos^4\varphi}\\
 &\quad+\left(w(1)-2+\frac{2w^2(1)}{k^2}\right)\cos^2\varphi-2[w(1)-1].
 \end{aligned}
\end{equation}
The right-hand side is strictly concave in $\cos^2\varphi$. At $0$ and $1$ the respective values are $-2[w(1)-1]<0$ and $2w^2(1)/k^2>0$. Thus $D_k$ has a unique zero $\varphi_{\rm t}\in(0,\pi/2)$, and $D_k(\varphi)>0$ precisely for $\varphi<\varphi_{\rm t}$.

To compare $\varphi_{\rm t}$ with $\varphi_k^*$, set $\cos\varphi=2\sqrt{k-1}/k$ in~\eqref{eq:app-B-phase}.

\smallskip
\noindent\textit{i)} Let $3\le k\le15$. By~\eqref{eq:bessel-w},
\[
 \lfloor\sqrt{6k+9}\rfloor<w_{k+3}(k)<k+3.
\]
Apply the increasing recurrence~\eqref{eq:app-A-adjacent} to both bounds,
\[
 w_j(k)=j-\frac{k^2}{j+1+w_{j+1}(k)},\qquad j=k+2,k+1,k.
\]
Using the lower bound for $w_k(k)$ in the squared terms of~\eqref{eq:app-B-phase} and the upper bound in the negative linear term gives a lower bound for $D_k(\varphi_k^*)$. Interchanging the bounds gives an upper bound. Comparing squares yields
\[
 \frac{k^2D_k(\varphi_k^*)}{8J_k^2(k)}
 \begin{cases}
 >1/20,&3\le k\le8,\\
 <-1/100,&9\le k\le15.
 \end{cases}
\]

\smallskip
\noindent\textit{ii)} Let $k\ge16$. Applying the recurrence twice, starting from $w_{k+2}(k)>2\sqrt{k+1}$, gives
\[
 w_k(k)>\frac{2k\sqrt{k+1}}{k+2\sqrt{k+1}}
 >\frac{2k}{\sqrt k+2}\ge\frac{4\sqrt k}{3}.
\]
The square root in~\eqref{eq:app-B-phase} is less than $2\sqrt{k-1}$. Since $\cos^2\varphi_k^*<4/k$, the sum of the remaining terms is bounded above by
\[
 \frac4k\left[w(1)-2+\frac{2w^2(1)}{k^2}\right]-2w(1)+2.
\]
This upper bound decreases with $w(1)$ on $[4\sqrt k/3,k]$. Substituting $w(1)=4\sqrt k/3$ and using $2\sqrt{k-1}<2\sqrt k-1/\sqrt k$ gives
\[
 \frac{k^2D_k(\varphi_k^*)}{8J_k^2(k)}
 <2-\frac{2\sqrt k}{3}+\frac{13}{3\sqrt k}-\frac8k+\frac{128}{9k^2}
 \le-\frac1{36},
\]
since the middle expression decreases from $-1/36$ at $k=16$.

\medskip
Consequently,
\[
 \varphi_k^*<\varphi_{\rm t}\quad(3\le k\le8),\qquad
 \varphi_{\rm t}<\varphi_k^*\quad(k\ge9).
\]
For $\pi/2\le\varphi\le\pi$, Proposition~\ref{prop:eccentricity-revised}~b) excludes folds. Thus for $\varphi\ge\varphi_k^*$ a fold occurs precisely when $3\le k\le8$ and $\varphi_k^*\le\varphi<\varphi_{\rm t}$.

\subsection{The two folds for \texorpdfstring{$k=3$ and $\varphi=3/20$}{k=3 and phase 3/20}}
\phantomsection\label{app:fixed-phase-folds}
Let $k=3$ and $\varphi=3/20<\varphi_3^*$ as in Figures~\ref{fig:initial-phase-k3} and~\ref{fig:general-phase-regions-k3}. By~\eqref{eq:app-B-normalised} and~\eqref{eq:app-B-discriminant},
\[
 \beta_3 R_u=\tfrac92(1-t)\cos\varphi+\sqrt{\Delta_\varphi(t)},\qquad
 w=3+\frac{2t\mathcal J_3'}{\mathcal J_3},
\]
where
\[
 \mathcal J_3(t)=\frac{J_3(3\sqrt t)}{t^{3/2}}
 =\sum_{m\ge0}\frac{(-1)^m(3/2)^{2m+3}t^m}{m!(m+3)!}.
\]
For $0<t\le1$ the nonzero terms of the alternating series for $\mathcal J_3$ and $t\mathcal J_3'$ decrease in absolute value. Truncation at $m=7$ and $m=6$ thus gives lower and upper bounds, respectively. We bound $\cos\varphi$ by its Taylor polynomials of degrees $6$ and $8$.

Using $2tw'=9(1-t)-w^2$ and $2t\beta_3'/\beta_3=2-w$, we obtain by interval arithmetic $\Delta_\varphi(0.4)<-0.074$, $0.12<r_b(\varphi)<0.13$ and
\begin{align*}
 \Delta_\varphi(t)&>0.38,\quad 0.20<R_u(t)<0.22 &&(0.201\le t\le0.202),\\
 \Delta_\varphi(t)&>0.12,\quad 0.15<R_u(t)<0.16 &&(0.575\le t\le0.576).
\end{align*}
The same bounds give $R_u'>0$ at the left endpoint and $R_u'<0$ at the right endpoint of each interval.

Thus $\Delta_\varphi$ has a zero on each side of $0.4$. By Lemma~\ref{lem:positive-stationary-values}~b), both zeros are simple and the only positive stationary values are the non-degenerate maxima $r_+$ and $r_-$ of $R_u$ on the first and second intervals, respectively. Both folds are ordinary since $\frac{\partial\mathcal E_3}{\partial r}(\sqrt t;R_u(t),\varphi)=R_u(t)-R_l(t)>0$ at each maximum.

Here $s=2$ and $r_b(\varphi)<r_1(\varphi)=r_-<r_2(\varphi)=r_+$. Proposition~\ref{prop:fold-revised}~b) gives $3,4,2,0$ simple roots on the four successive open intervals of $r>0$ and three simple roots at $r=r_b(\varphi)$. Numerically,
\[
 r_b(\varphi)\simeq0.1206876,\qquad r_-\simeq0.1549990,\qquad r_+\simeq0.2102862.
\]

\section{Positive stationary values of the two branches}
\label{app:positive-stationary-values}

\begin{lemma}\label{lem:positive-stationary-values}
Let $k\ge3$ and $0<\varphi<\varphi_k^*$. On the intervals in $(0,1)$ where the discriminant of~\eqref{eq:initial-phase-root} in $r$ is positive, count each positive stationary value of $r_l$ or $r_u$ with the multiplicity of the corresponding zero of $r_l'$ or $r_u'$.
\begin{enumerate}
\item[a)] If the discriminant is positive throughout $(0,1)$, then $r_l$ has exactly one stationary point on the interval where $r_l>0$. This point is a non-degenerate maximum. The upper branch has at most three stationary values, all strictly greater than this maximum.

\item[b)] Otherwise the discriminant has two simple zeros or one double zero. The lower branch has no positive stationary value. The upper branch has exactly one stationary point to the left of the zeros and at most one to the right. Each is a non-degenerate maximum.

At each zero of the discriminant, the common value of the two branches gives a root of~\eqref{eq:initial-phase-root} of the same multiplicity as that zero. On each adjacent interval of positive discriminant, $r_l$ and $r_u$ lie respectively below and above the common value near the zero.
\end{enumerate}
In the notation of Proposition~\ref{prop:fold-revised}~b), $1\le s\le4$ and, if $s\ge3$,
\[
 r_1(\varphi)=\max r_l(e)<r_2(\varphi).
\]
\end{lemma}

\begin{proof}
Let $t=e^2$, $x=1-t$, $v=1/x$, $K=k^2/2$ and $\tau=\tan^2\varphi$. Write $w=w_k(ke)$, $\beta=\beta_k(t)$, $P=P_\varphi(t)$ and $\Delta=\Delta_\varphi(t)$ as in~\eqref{eq:app-B-normalised} and~\eqref{eq:app-B-discriminant}. Endpoint values in $t$ denote one-sided limits. Put
\[
 B=v\beta,\qquad h=vw,\qquad D(v)=\frac{v^2\Delta}{\cos^2\varphi}
       =(K-h)^2-\tau k^2(h-v^2).
\]
For $z=r/\cos\varphi$ we have
\[
 F(v,z)=(zB-K)^2-D(v)=\frac{v^2\beta^2}{\cos^2\varphi}\mathcal E_k(e;r,\varphi).
\]
Where $D\ge0$, let $S=\sqrt D$. The two branches are
\[
 L(v)=\frac{K-S}{B}=\frac{r_l(e)}{\cos\varphi},\qquad
 U(v)=\frac{K+S}{B}=\frac{r_u(e)}{\cos\varphi}.
\]
By~\eqref{eq:app-B-discriminant}, $D$ and the discriminant in $r$ have the same sign and the same zeros with the same multiplicities. Since $\dd v/\dd e=2ev^2>0$ and $\cos\varphi>0$, the change of variables preserves root multiplicities and the order of the stationary values.

\medskip
\noindent\textit{The discriminant.}
Let $\nu=-w_t$ as in~\eqref{eq:app-B-nu}. By~\eqref{eq:app-A-riccati} and~\eqref{eq:app-A-products}, $\nu,\nu_t,\nu_{tt}>0$ and
\begin{equation}\label{eq:sv-identities}
 \begin{aligned}
 2t\nu&=w^2-k^2x,& 2t\nu_t&=k^2-2(w+1)\nu,\\
 t\nu_{tt}&=\nu^2-(w+2)\nu_t,&
 \frac{\beta_t}{\beta}&=\frac{2-w}{2t}.
 \end{aligned}
\end{equation}
Put $y=xw$, $u=w^2/k^2$, $p=\nu/w^2$ and $q=\nu_t/w^3$. Then
\begin{equation}\label{eq:sv-basic}
 x<u<1,\qquad 2(1+y)p+2tyq=1,\qquad
 \frac{p^2}{q}=1+\frac2w+\frac{t\nu_{tt}}{w\nu_t}.
\end{equation}
In particular $p<1/[2(1+y)]$. Using $\dd/\dd v=x^2\dd/\dd t$, we obtain
\begin{equation}\label{eq:sv-transform}
 \begin{aligned}
 h'&=w(1-yp)>0,& h''&=-x^3\nu_t<0,\\
 \gamma&=\frac{B'}B=\frac{x(2-y)}{2t},& B''&=x^3\beta_{tt}>0,\\
 D'&=-\frac{xP_t+2P}{x\cos^2\varphi},& D'''&=-\frac{x^4P_{ttt}}{\cos^2\varphi}<0,
 \end{aligned}
\end{equation}
where the signs of $\beta_{tt}$ and $P_{ttt}$ follow from Lemma~\ref{lem:normalised-derivatives}.

By~\eqref{eq:sv-transform}, $D''$ decreases to $-2P(1)/\cos^2\varphi>0$. Since $\nu(0)=k^2/[2(k+1)]$,
\[
 D'(1^+)=-\frac{k^2(k^2-2k-4+2k\cos^2\varphi)}{2(k+1)\cos^2\varphi}<0,
\]
where for $k=3$ we used $\cos^2\varphi>8/9$. Hence $D$ has a unique minimum at $v=m$. Since $0<\varphi<\varphi_k^*$,
\[
 0<D(1^+)=K^2-\frac{k^2(k-1)}{\cos^2\varphi}<K^2,\qquad
 \lim_{v\to\infty}D(v)=+\infty.
\]
Thus $D$ has two simple zeros if $D(m)<0$ and one double zero if $D(m)=0$.

By the Bessel series, near $t=0$ both $L$ and $U$ are $t^{k/2-1}$ times analytic functions positive at zero. Hence both branches increase from zero. At the other end, $r_l(1^-)=-r_b(\varphi)$ and $r_u(1^-)=r_b(\varphi)$. By Lemma~\ref{lem:normalised-derivatives}~a), $P$ decreases strictly from $k^2(k-1)$ to $-\beta^2(1)r_b^2(\varphi)$. Where $D\ge0$, $L>0$ if and only if $P>0$.

As $v$ increases from $1$ to $+\infty$, $h$ increases from $k$ to $+\infty$ and $y$ decreases from $k$ to zero. At $h=K$ we have $2v=k^2/w>k>h'$, so $D'=\tau k^2(2v-h')>0$. Hence $h<K$ for $1<v\le m$. If $D(m)>0$, then at $h=K$ we have $y<1$ and, by~\eqref{eq:app-A-adjacent},
\[
 (1+w)^2>1+2k+k^2x=1+2k+2w.
\]
Thus $2k<w^2=Ky<K$, and $k\ge5$.

\medskip
\noindent\textit{A common estimate.}
For the upper branch in~a) and the lower branch in~b), we need a bound when $D\ge0$, $D'\ge0$, $y>1$ and $h<K$. In this case
\[
 2(K-h)h'\le\tau k^2(2v-h'),\qquad
 \tau k^2(h-v^2)\le(K-h)^2.
\]
Since $2v>h'$, eliminating $\tau k^2$ gives $(K+h-2v^2)h'\le2v(K-h)$. Substituting $K/v^2=y^2/(2u)$, $h/v^2=y$ and $h'/v>y(y+2)/[2(y+1)]$ from~\eqref{eq:sv-basic}, we obtain
\begin{equation}\label{eq:sv-u}
 u<\frac{4+2y-y^2}{2(y+4)},\qquad
 t>1-u>\frac{y^2+4}{2(y+4)},\qquad y<1+\sqrt5.
\end{equation}

\medskip
\noindent\textup{a)} Let $D(m)>0$. The lower branch is positive up to the unique zero of $P$ and tends to zero at both ends of this interval. Let $M=r_l(e_*)$ be its maximum. For $0<r\le M$, the lower branch contributes a positive even number of roots counted with multiplicity, since $r_l-r$ is negative near both ends. Moreover,
\[
 r_u(0^+)=0<r<r_u(e_*),
\]
so the upper branch contributes a root of odd multiplicity. By Lemma~\ref{thm:higher-revised}, the lower branch contributes exactly two roots. For $r<M$ these are simple, one on each side of $e_*$. For $r=M$ the only root on the lower branch is the double root $e_*$. Thus $M$ is the unique positive stationary value of $r_l$.

A stationary point of $r_u$ at a level $0<r\le M$ would give at least three roots on the upper branch counted with multiplicity, contradicting Lemma~\ref{thm:higher-revised}. Hence every stationary value of $r_u$ exceeds $M$.

\medskip
\noindent\textit{The number of stationary values of $r_u$.}
Put
\[
 R=\frac{S''}{B''},\qquad W=B^2U',\qquad W_0=B-(v-1)B'=\frac{w\beta}{2}>0.
\]
Since
\begin{equation}\label{eq:sv-sqrt}
 4S^3S''=2DD''-(D')^2,\qquad
 \bigl(2DD''-(D')^2\bigr)'=2DD'''<0,
\end{equation}
the set where $R>0$ is an interval starting at $v=1$ and containing $m$. We show below that every stationary point of $R$ on this interval is a non-degenerate maximum. Thus $R'$ has at most one zero there, necessarily simple.

Differentiating $W=BS'-(K+S)B'$ gives
\begin{align*}
 \frac{W_0^2}{BB''}\left(\frac W{W_0}\right)'&=W_0R-K-S+(v-1)S',\\
 \big[W_0R-K-S+(v-1)S'\big]'&=W_0R'.
\end{align*}
By Rolle's theorem applied twice, $W$ has at most three zeros where $R>0$, counted with multiplicity. Where $R\le0$, $W'=BS''-(K+S)B''<0$, so at most one further zero is possible. If $W$ has three zeros where $R>0$, counted with multiplicity, $W$ is negative after the third since $W>0$ near $v=1$. Hence $U'$ has at most three zeros counted with multiplicity.

\medskip
\noindent\textit{Stationary points of $R$.}
Let $\sigma=\sqrt\Delta/\cos\varphi$. Since $S=v\sigma$ and $B=v\beta$, $R=\sigma_{tt}/\beta_{tt}$. Put $\mathcal L=-\beta_{ttt}/\beta_{tt}$. We first prove that
\begin{equation}\label{eq:sv-L}
 \frac{\beta_{tttt}}{\beta_{tt}}\ge\mathcal L^2,\qquad 0<t\mathcal L<w.
\end{equation}
With $\alpha_j$ as in~\eqref{eq:app-B-alpha}, applying~\eqref{eq:app-B-CS} and completing the square in $\alpha_3$ gives
\begin{align*}
 \frac{t^6}{\beta^2}(\beta_{tt}\beta_{tttt}-\beta_{ttt}^2)
 &=(\alpha_1^2+\alpha_2)\alpha_4-\alpha_3^2+2\alpha_1(\alpha_1^2-\alpha_2)\alpha_3\\
 &\quad+\alpha_1^4\alpha_2+3\alpha_2^3\\
 &\ge\frac{\alpha_2(\alpha_1^2+\alpha_2)^2(\alpha_1^2+3\alpha_2)}
                {3\alpha_1^2+\alpha_2}>0.
\end{align*}
By~\eqref{eq:app-A-adjacent}, $w\ge w(1)>2$ since $k\ge5$. For $\lambda_i=j_{k,i}^2/k^2$, the series for $\nu$ in Appendix~\ref{app:normalised-derivatives} gives
\[
 \frac{w^2(1)}2=\nu(1)=2\sum_i\frac{\lambda_i}{(\lambda_i-1)^2},
 \qquad \lambda_1-1>\frac2{w(1)}.
\]
Consequently,
\begin{equation}\label{eq:sv-ratios}
 \frac{\nu_{tt}}{\nu_t}\le\frac3{\lambda_1-t}<\frac{3w}{y+2},
 \qquad 1<\frac{p^2}{q}<1+\frac2w+\frac{3t}{y+2}<4.
\end{equation}
By~\eqref{eq:sv-identities}, $4t^2\beta_{tt}/\beta=w(w-2)+2t\nu$. Logarithmic differentiation gives
\[
 \frac{t\mathcal L}{w}=\frac{1+2/w}{2}
      +\frac{2t(1-2/w)p-2t^2q}{1-2/w+2tp}
 >\frac12-\frac{tq}{p}>0.
\]
The upper bound in~\eqref{eq:sv-L} follows from
\[
 2(1-2/w+2tp)(1-t\mathcal L/w)=(1-2/w-tp)^2+t^2(4q-p^2)>0.
\]

Suppose now that $R>0$, $R_t=0$ and $R_{tt}\ge0$. Then
\[
 \frac{\sigma_{ttt}}{\sigma_{tt}}=-\mathcal L,\qquad
 \frac{\sigma_{tttt}}{\sigma_{tt}}\ge\frac{\beta_{tttt}}{\beta_{tt}}\ge\mathcal L^2.
\]
Differentiating $\sigma^2=K^2x^2-P/\cos^2\varphi$ three and four times, we obtain
\begin{align*}
 \mathcal L&=3\frac{\sigma_t}{\sigma}+\frac{P_{ttt}}{2\sigma\sigma_{tt}\cos^2\varphi},\\
 \mathcal L^2&\le4\mathcal L\frac{\sigma_t}{\sigma}
              -\frac{3\sigma_{tt}}{\sigma}
              -\frac{P_{tttt}}{2\sigma\sigma_{tt}\cos^2\varphi}.
\end{align*}
Since $P_{tttt}>0$ by Lemma~\ref{lem:normalised-derivatives}~a), $\Delta_t/\Delta=2\sigma_t/\sigma>\mathcal L/2$. Eliminating $\sigma_t/\sigma$ gives
\[
 \frac{\mathcal L^2}{3}>
 \frac{3\sigma_{tt}}{\sigma}+\frac{2\mathcal L P_{ttt}}{3\sigma\sigma_{tt}\cos^2\varphi}
 \ge2\sqrt{\frac{2\mathcal L P_{ttt}}{\Delta}},
 \qquad \frac{\mathcal L^3\Delta}{P_{ttt}}>72.
\]

\medskip
\noindent\textit{The reverse bound.}
By~\eqref{eq:sv-basic} and~\eqref{eq:sv-ratios},
\[
 \frac1p=2(1+y)+\frac{2tyq}p<2(1+y)+\frac{y}{1+y}\le\frac94(1+y).
\]
We claim that $t>5/8$. Otherwise $y>kx^{3/2}\ge5(3/8)^{3/2}>1$. Thus $h<K$, since $y$ decreases and $y<1$ at $h=K$. Also $D'>0$ since $\Delta_t>0$. By~\eqref{eq:sv-u} and $1/p<2y+3$,
\[
 u\le\frac{5}{2(y+4)},\qquad
 u(8-10p)<\frac{5}{2(y+4)}\left(6+\frac{4(y-1)}{2y+3}\right)<3.
\]
Hence $t=(1-u)/(1-2up)>5/8$, a contradiction.

Now $tw>1$ and $2(w+1)\nu<k^2$, so
\[
 w^2+2\nu=k^2x+2(1+t)\nu<k^2.
\]
Using $2(1+y)p<1$ and $\Delta_t/\Delta>\mathcal L/2$, we obtain
\begin{align*}
 (1+x\mathcal L/4)\Delta
 &<\Delta+\tfrac x2\Delta_t\\
 &=w^2\cos^2\varphi+k^2\sin^2\varphi-\tfrac12 k^2y(1-yp)-y\nu\cos^2\varphi\\
 &<(k^2-2\nu\cos^2\varphi)\frac{4+2y-y^2}{4(1+y)}.
\end{align*}
In particular $y<1+\sqrt5<7/2$. By~\eqref{eq:sv-basic} and~\eqref{eq:sv-ratios},
\[
 3\nu_t-x\nu_{tt}>
 \frac{6p^2w^3}{(y+2)(1+2/w)+3t}>\frac{24}{35}p^2w^3,
\]
since the denominator is $y+5+(4-y)/w<7+y/2<35/4$. Moreover,
\[
 P_{ttt}=(k^2-2\nu\cos^2\varphi)(3\nu_t-x\nu_{tt})+2h'\nu_{tt}\cos^2\varphi.
\]
Since $4+2y-y^2\le5$ and $z^3/(1+xz/4)$ increases for $z>0$, the bounds $t\mathcal L<w$, $1/p<9(1+y)/4$ and $t>5/8$ give
\begin{align*}
 \frac{\mathcal L^3\Delta}{P_{ttt}}
 &<\frac{5}{4(1+y)(3\nu_t-x\nu_{tt})}\frac{\mathcal L^3}{1+x\mathcal L/4}\\
 &<\frac{175}{24p^2(1+y)t^2(4t+y)}
 <\frac{189}{2}\frac{1+y}{5/2+y}<72.
\end{align*}
This contradiction proves $R_{tt}<0$ at every stationary point where $R>0$, completing the proof of~a).

\medskip
\noindent\textup{b)} Let $D(m)\le0$ and denote the zeros of $D$ by $v_-\le v_+$, where $v_-=v_+=m$ if $D(m)=0$. At each zero $P=K^2x^2\cos^2\varphi>0$. Since $P$ decreases, $L>0$ on $(1,v_-)$.

\medskip
\noindent\textit{The lower branch.}
Since $h'>0$ and $h''<0$, $v$ is a strictly convex function of $h$, and
\[
 \frac{\dd^2}{\dd h^2}\left(\frac{v^2}h\right)
 =\frac{2(hv_h-v)^2}{h^3}+\frac{2vv_{hh}}h>0.
\]
For fixed $\lambda$, the function
\[
 \frac{F(v,\lambda h/B)}h
 =(\lambda^2-1)h-2K(\lambda-1)+\tau k^2(1-v^2/h)
\]
is therefore strictly concave in $h$.

Fix $v_0\in(1,v_-)$ and take $\lambda=(K-S(v_0))/h(v_0)$. Since $F(v,\lambda h/B)/h$ vanishes at $v_0$ and is nonnegative at $v_-$, its derivative with respect to $v$ at $v_0$ is positive. For $v_0>v_+$ take $\lambda=(K+S(v_0))/h(v_0)$. The same argument at $v_+$ gives a negative derivative at $v_0$. At either choice of $v_0$ the derivative has the sign of $2(\lambda h-K)\lambda h'-D'$ evaluated at $v_0$. Hence
\begin{equation}\label{eq:sv-slope}
 -S'>(K-S)\frac{h'}h\quad(1<v<v_-),\qquad
 S'>(K+S)\frac{h'}h\quad(v>v_+).
\end{equation}

On the left, $h'-h\gamma=x^2(K-h)/t>0$. On the right, $h'/h>-\gamma$ is immediate if $\gamma\ge0$. If $\gamma<0$, then $y>2>2u$, so $h<K$. By~\eqref{eq:sv-u},
\[
 -\gamma=\frac{y-2}{2tv}
 <\frac{(y-2)(y+4)}{v(y^2+4)}
 <\frac{y+2}{2v(y+1)}<\frac{h'}h,
\]
where the middle inequality follows from $(y+6)(4+2y-y^2)>0$. Thus~\eqref{eq:sv-slope} and $BL'=-S'-(K-S)\gamma$ give $L'>0$ on the left and $L'<0$ wherever $L>0$ on the right.

\medskip
\noindent\textit{The common roots.}
If $v_-<v_+$, then $S'(v_-^-)=-\infty$ and $S'(v_+^+)=+\infty$. At either zero $v_*$,
\[
 \frac{\partial F}{\partial v}\left(v_*,\frac K{B(v_*)}\right)=-D'(v_*)\ne0.
\]
If $v_-=v_+=m$, the strict comparisons of $h'/h$ with $\gamma$ and $-\gamma$ also hold at $m$. Taking one-sided limits in~\eqref{eq:sv-slope} gives
\[
 -S'(m^-)=S'(m^+)=\sqrt{D''(m)/2}
 \ge K\frac{h'(m)}{h(m)}>K|\gamma(m)|.
\]
Consequently,
\[
 \frac{\partial F}{\partial v}\left(m,\frac K{B(m)}\right)=0,\qquad
 \frac{\partial^2 F}{\partial v^2}\left(m,\frac K{B(m)}\right)
 =2K^2\gamma(m)^2-D''(m)<0.
\]
Thus the common root has the stated multiplicity. In both cases $BU'=S'-(K+S)\gamma$ is negative just to the left of $v_-$ and positive just to the right of $v_+$. Together with the signs of $L'$, this places $L$ below and $U$ above the common value near each zero.

\medskip
\noindent\textit{The upper branch.}
On $(v_+,\infty)$, \eqref{eq:sv-sqrt} gives $S''<0$. It follows that
\[
 (B^2U')'=BS''-(K+S)B''<0.
\]
Hence $U$ has at most one stationary point on the right, necessarily a non-degenerate maximum.

On $(1,v_-)$ we use $h$ as the independent variable. Since $3h''+vh'''=-x^4\nu_{tt}<0$,
\[
 D_{hhh}=\tau k^2\frac{\dd^3(v^2)}{\dd h^3}
 =2\tau k^2\frac{3v(h'')^2-h'(3h''+vh''')}{(h')^5}>0.
\]
Thus $2DD_{hh}-D_h^2$ increases strictly to a nonpositive value at $v_-$, so $S_{hh}<0$. Also,
\[
 B_{hh}=\frac{x^3}{(h')^3}\bigl(\beta_{tt}h'+B'\nu_t\bigr)>0.
\]
Indeed, only $B'<0$ needs consideration. Then $y>2$, $w>2$ and $B'=\beta+x\beta_t>x\beta_t$. By~\eqref{eq:sv-identities},
\[
 \beta_{tt}h'+B'\nu_t>
 \frac{\beta(w-2)}{4t^2}(wh'-2tx\nu_t)
 =\frac{\beta(w-2)}{4t^2}(2+y)\nu>0.
\]
Consequently,
\[
 (B^2U_h)_h=BS_{hh}-(K+S)B_{hh}<0.
\]
Since $U'>0$ near $v=1$ and $U'<0$ near $v_-$, the upper branch has exactly one stationary point on $(1,v_-)$, a non-degenerate maximum.
\end{proof}

\clearpage
\pdfbookmark[1]{Supplementary material}{supplementary-material}
\section*{Supplementary material}
\small
\begingroup
\renewcommand{\thesection}{S}
\refstepcounter{section}
\subsection{Ordinary cusps of the eccentricity equation}
\label{app:general-phase-cusps}

Let $e_*\in(0,1)$ be a root of~\eqref{eq:Ek-pz-form} such that
\[
 \frac{\partial\mathcal E_k}{\partial e}(e_*;r,\varphi)
 =\frac{\partial^2\mathcal E_k}{\partial e^2}(e_*;r,\varphi)=0.
\]
The root gives an ordinary cusp if
\begin{equation}\label{eq:app-C-cusp}
 \frac{\partial^3\mathcal E_k}{\partial e^3}(e_*;r,\varphi)\ne0,
 \qquad \mathscr J(e_*;r,\varphi)\ne0,
\end{equation}
where the Jacobian determinant with respect to $r$ and $\varphi$ is given by
\[
 \mathscr J(e;r,\varphi)=
 \frac{\partial\mathcal E_k}{\partial r}
 \frac{\partial^2\mathcal E_k}{\partial e\,\partial\varphi}
 -\frac{\partial\mathcal E_k}{\partial\varphi}
 \frac{\partial^2\mathcal E_k}{\partial e\,\partial r}.
\]
All partial derivatives on the right are evaluated at $(e;r,\varphi)$. If $\mathscr J(e_*;r,\varphi)\ne0$, then $\mathcal E_k$ and its first derivative in $e$ are local coordinates in the parameter plane for fixed $e=e_*$.

A cusp is of centre type if the two equilibria are stable degenerate centres and of saddle type if both are unstable degenerate saddles.

\begin{proposition}\label{prop:cusps}
Let $k\ge3$, $r\ge0$ and $0<\varphi<\pi$. Every root of~\eqref{eq:Ek-pz-form} of multiplicity at least three in $(0,1)$ is a triple root satisfying~\eqref{eq:app-C-cusp}. Such roots occur only for $r>0$ and $0<\varphi<\varphi_k^*$. Counting reflected phases once, we have the following classification.
\begin{enumerate}
 \item[a)] For $k=3,4$, there are no cusps.
 \item[b)] For $5\le k\le16$, there is one saddle-type cusp.
 \item[c)] For $17\le k\le404$, there are three cusps. In order of increasing eccentricity, the first two are centre-type and the third is saddle-type.
 \item[d)] For $k\ge405$, there is one centre-type cusp.
\end{enumerate}
\end{proposition}

\begin{proof}
By Propositions~\ref{prop:eccentricity-revised} and~\ref{prop:fold-revised}~c), a root of multiplicity at least three requires $r>0$ and $0<\varphi<\varphi_k^*$. Differentiating~\eqref{eq:Ek-pz-form} twice with $r$ and $\varphi$ fixed, we obtain
\begin{equation}\label{eq:app-C-system}
 \begin{aligned}
 a_k h_k'(e)-b_k z_k'(e)&=\psi_k'(e),\\
 a_k h_k''(e)-b_k z_k''(e)&=\psi_k''(e),
 \end{aligned}
 \qquad a_k=r\cos\varphi,\quad b_k=\cos^2\varphi.
\end{equation}
Here primes denote derivatives with respect to $e$. For fixed $e$, \eqref{eq:app-C-system} is linear in $a_k$ and $b_k$. Write $[u,v]=u'v''-u''v'$. The determinant is $d_k=[z_k,h_k]$.

\medskip
\noindent\textit{Sign of the determinant.}
\phantomsection\label{app:high-concavity}
We prove that $z_k'>0$ and $(h_k'/z_k')'<0$. Put $w=w_k(ke)$ and $\mathcal D=e\,\dd/\dd e$. The recurrences for adjacent orders give
\[
 keJ_{k-1}(ke)=(k+w)J_k(ke)>0,\qquad
 z_k(e)=\frac{4J_{k-1}(ke)J_{k+1}(ke)}{k^2e^2}.
\]
Since $w>3/2$ by~\eqref{eq:app-A-adjacent},
\begin{align*}
 w_{k-1}(ke)&=k-1-\frac{k^2e^2}{k+w}>\frac{k-3}{2k+3}\ge0,\\
 w_{k+1}(ke)&>\sqrt{(k+1)^2-k^2e^2}>2.
\end{align*}
Hence $\tau_z=\mathcal D\log z_k=w_{k-1}(ke)+w_{k+1}(ke)-2>0$, so $z_k'>0$. Both Bessel factors are positive for $0<ke\le k$. Logarithmic differentiation of their products over the zeros, as in~\eqref{eq:app-A-products}, gives $\mathcal D\tau_z<0$.

To determine the sign of $(h_k'/z_k')'$, put $Y=J_k(ke)/e^2$ and $\nu_k=-\mathcal D w$. By~\eqref{eq:app-A-riccati} and~\eqref{eq:app-A-products},
\[
 \nu_k=w^2-k^2(1-e^2)
 =4k^2e^2\sum_{m\ge1}\frac{j_{k,m}^2}{(j_{k,m}^2-k^2e^2)^2}>2(k-w).
\]
The last inequality follows term by term, as does $\mathcal D\nu_k>2\nu_k$. Using $\mathcal D Y=(w-2)Y$ in $h_k=2(1-e^2)Y$ and $z_k=4Y^2(1-w^2/k^2)/k^2$, we obtain
\[
 \begin{aligned}
 \mathcal D h_k&=2Ya_h,& a_h&=(1-e^2)w-2,\\
 \mathcal D z_k&=8Y^2b_z/k^2,& b_z&=e^2(w-2)+2\nu_k/k^2>0.
 \end{aligned}
\]
Consequently,
\begin{equation}\label{eq:app-C-ratio}
 \frac{h_k'}{z_k'}=\frac{k^2a_h}{4Yb_z},\qquad
 \mathcal D a_h=-2e^2 w-(1-e^2)\nu_k<0.
\end{equation}

\smallskip
\noindent\textit{i)} Let $a_h>0$. Then $w>2$ and $Y$ increases. Moreover,
\[
 \frac{b_z}{a_h}=e^2+\frac{e^4}{1-e^2-2/w}+\frac{2\nu_k}{k^2a_h}
\]
has positive derivative since both denominators are positive and decreasing. By~\eqref{eq:app-C-ratio}, $(h_k'/z_k')'<0$. The same inequality holds at $a_h=0$ since $\mathcal D a_h<0$.

\smallskip
\noindent\textit{ii)} Let $a_h<0$. Since $\mathcal D\nu_k>2\nu_k$,
\[
 2w\nu_k=2k^2e^2-\mathcal D\nu_k<2(k^2-w^2),\qquad
 \tau_z=2(w-2)+\frac{2w\nu_k}{k^2-w^2}<2w-2.
\]
On the other hand, $\nu_k+w^2-2w>(w-2)^2+2k-4$, so
\[
 \frac{\mathcal D a_h}{a_h}-w
 =\frac{(1-e^2)(\nu_k+w^2-2w)}{2-(1-e^2)w}>0.
\]
Combining these inequalities with $\mathcal D\tau_z<0$ gives
\[
 \mathcal D\log|\mathcal D h_k|>2w-2>
 \tau_z+\frac{\mathcal D\tau_z}{\tau_z}=\mathcal D\log(\mathcal D z_k).
\]
Since $\mathcal D h_k<0<\mathcal D z_k$, we again have $(h_k'/z_k')'<0$. Thus, for every $0<e<1$,
\begin{equation}\label{eq:app-C-det}
 d_k=(z_k')^2\left(\frac{h_k'}{z_k'}\right)'<0.
\end{equation}

\medskip
\noindent\textit{Reduction to one equation in $e$.}
By~\eqref{eq:app-C-det} the solution of~\eqref{eq:app-C-system} is unique. Regard $a_k$ and $b_k$ as functions of $e$. Then
\begin{equation}\label{eq:app-C-ab}
 a_k=\frac{n_k}{d_k},\qquad b_k=\frac{m_k}{d_k},\qquad
 n_k=[z_k,\psi_k],\qquad m_k=[h_k,\psi_k].
\end{equation}
For $a_k>0$ and $0<b_k<1$ the corresponding parameters are
\[
 \varphi=\arccos\sqrt{b_k},\qquad r=\frac{a_k}{\sqrt{b_k}}.
\]
Substituting~\eqref{eq:app-C-ab} in~\eqref{eq:Ek-pz-form} gives
\begin{equation}\label{eq:app-C-T}
 \begin{aligned}
 \mathcal T_k(e)&=n_k^2-m_k(n_k h_k-\psi_k d_k-m_k z_k)\\
 &=b_k d_k^2\mathcal E_k(e;r,\varphi).
 \end{aligned}
\end{equation}
We call a zero of $\mathcal T_k$ admissible if $a_k>0$ and $0<b_k<1$. In particular, $e=\chi_k$ is excluded since $b_k=1$. This zero corresponds to the circle of equilibria in Proposition~\ref{prop:stability-revised}.

\medskip
\noindent\textit{The cusp condition.}
Let $e_*$ be an admissible zero. In the following identities, functions of $e$ are evaluated at $e_*$ and partial derivatives of $\mathcal E_k$ at $(e_*;r,\varphi)$. Differentiating~\eqref{eq:app-C-system} along $a_k(e),b_k(e)$ gives
\[
 d_k a_k'=z_k'\frac{\partial^3\mathcal E_k}{\partial e^3},\qquad
 d_k b_k'=h_k'\frac{\partial^3\mathcal E_k}{\partial e^3}.
\]
Since $\mathcal E_k=0$ and $\frac{\partial\mathcal E_k}{\partial e}=0$ at the root, differentiation of~\eqref{eq:app-C-T} yields
\[
 \mathcal T_k'=b_k d_k\left[
 \left(\frac{2a_k}{b_k}-h_k\right)z_k'
 +\left(z_k-\frac{a_k^2}{b_k^2}\right)h_k'\right]
 \frac{\partial^3\mathcal E_k}{\partial e^3}.
\]
The bracket is the Jacobian determinant of $\mathcal E_k$ and $\frac{\partial\mathcal E_k}{\partial e}$ with respect to $a_k,b_k$. Since
\[
 \det\frac{\partial(a_k,b_k)}{\partial(r,\varphi)}=-2b_k\sin\varphi,
\]
the chain rule gives
\begin{equation}\label{eq:app-C-simple}
 2\sin\varphi\,\mathcal T_k'(e_*)=-d_k(e_*)\mathscr J(e_*;r,\varphi)
 \frac{\partial^3\mathcal E_k}{\partial e^3}(e_*;r,\varphi).
\end{equation}
Thus every simple admissible zero satisfies both conditions in~\eqref{eq:app-C-cusp}.

\medskip
\noindent\textit{Type of the cusp.}
By Section~\ref{sec:equilibrium-analysis}, $S>0$ and $SS'=\eta^2 e\mathcal E_k$. At a triple root, Taylor's formula gives
\begin{equation}\label{eq:app-C-energy}
 S(e)-S(e_*)=\frac{\eta^2e_*}{24S(e_*)}
 \frac{\partial^3\mathcal E_k}{\partial e^3}(e_*;r,\varphi)
 (e-e_*)^4+O\bigl((e-e_*)^5\bigr).
\end{equation}
If the third derivative in~\eqref{eq:app-C-energy} is negative, $S$ has a strict local maximum. Both equilibria are stable centres by case~a) of Section~\ref{sec:phase-degenerate}.

If the third derivative is positive, put $\theta=g-\arg(C(e)+\mathrm i D(e))$. The level $S(e)\cos\theta=S(e_*)$ consists locally of two branches,
\[
 \sin\frac{\theta}{2}=\pm\sqrt{\frac{S(e)-S(e_*)}{2S(e)}}.
\]
By~\eqref{eq:app-C-energy} the branches have quadratic contact. Since
\[
 \dot e=-\frac{GS(e)}{2\mu e}\sin\theta,
\]
one branch is outgoing on each side of $e_*$. Thus the equilibrium is an unstable degenerate saddle. The shift $\theta\mapsto\theta+\pi$ gives the other saddle.

\medskip
\noindent\textit{Admissible zeros for $3\le k\le20$.}
Put $t=e^2$. By the Bessel series, the leading powers of $e$ in $h_k$, $z_k$ and $\psi_k$ are $e^{k-2}$, $e^{2k-2}$ and $e^{2k-4}$, respectively. Substituting the leading terms into~\eqref{eq:app-C-T} gives
\[
 \mathcal T_k(e)=\frac{h_k(e)^2 z_k(e)\psi_k(e)^2}{e^6}
 \bigl[4k(k-2)^4+O(e^2)\bigr]\qquad(e\to0^+).
\]
Thus $\mathcal T_k(\sqrt t)/t^{4k-10}$ has a power series in $t$ with a positive constant term.

Section~\ref{sec:supplementary-material} gives the interval bounds for this quotient. The absolute coefficient sum at radius $4$ bounds the Taylor remainder and its derivative on $[0,1]$. On each isolating interval the quotient has opposite signs at the endpoints and its derivative with respect to $t$ has constant nonzero sign. On each remaining subinterval the Bernstein coefficients of the Taylor polynomial have the same sign and exceed the remainder bound in absolute value.

For $k=3,4$ all zeros have $b_k\ge1$. For $5\le k\le16$ there is one zero other than $\chi_k$, and for $17\le k\le20$ there are three. All these remaining zeros are simple and admissible.

\medskip
\noindent\textit{Reduction for $k\ge21$.}
\phantomsection\label{app:high-wronskian}
We first exclude admissible zeros away from $e=1$. Put
\[
 q=k^{-2/3},\qquad \sigma=\frac{1-e^2}{q},\qquad e(\sigma)=\sqrt{1-q\sigma},
\]
and write
\[
 W_k(\sigma)=qw_k(ke(\sigma)),\qquad
 Y=\frac{J_k(ke(\sigma))}{1-q\sigma}.
\]
The scaled coefficients of~\eqref{eq:Ek-pz-form} are
\begin{equation}\label{eq:app-C-scale}
 \begin{aligned}
 H(\sigma)&=h_k(e(\sigma))/q=2\sigma Y,\\
 Z(\sigma)&=z_k(e(\sigma))/q^3=4Y^2(1-qW_k^2),\\
 \Psi(\sigma)&=\psi_k(e(\sigma))/q^3=4Y^2(\sigma W_k-1).
 \end{aligned}
\end{equation}
Primes on functions of $\sigma$ now denote derivatives with respect to $\sigma$ at fixed $q$. Bessel's equation gives
\begin{equation}\label{eq:app-C-W}
 2(1-q\sigma)W_k'=W_k^2-\sigma,\qquad
 2(1-q\sigma)Y'=(2q-W_k)Y.
\end{equation}

Substitute~\eqref{eq:app-C-scale} into~\eqref{eq:Ek-pz-form} and divide by $q^3$. Differentiating once and twice with respect to $\sigma$ at fixed $r$ and $\varphi$, we obtain the scaled form of~\eqref{eq:app-C-system},
\[
 \frac{a_k}{q^2}H'-b_k Z'=\Psi',\qquad
 \frac{a_k}{q^2}H''-b_k Z''=\Psi''.
\]
Since $\dd e/\dd\sigma=-q/(2e)<0$, \eqref{eq:app-C-det} yields
\[
 \Delta_H=Z'H''-Z''H'=q^{-4}\left(\frac{\dd e}{\dd\sigma}\right)^3d_k>0.
\]
Solving for $b_k$ and cancelling the common powers of $Y$, we obtain
\begin{equation}\label{eq:app-C-scaled-b}
 -b_k=\frac{\Psi'H''-\Psi''H'}{\Delta_H}
 =\frac{\sigma^{3/2}N_b}{2(1-q\sigma)D_b},
\end{equation}
where
\[
 N_b=\frac{(1-q\sigma)^3(\Psi'H''-\Psi''H')}{2Y^3\sigma^4},\qquad
 D_b=\frac{(1-q\sigma)^2\Delta_H}{4Y^3\sigma^{5/2}}.
\]

\medskip
\noindent\textit{Exclusion of $\sigma>3^{2/3}$.}
By~\eqref{eq:bessel-w}, $W_k>\sqrt{\sigma}$. For the upper bound, let
\[
 W_{k,+}(\sigma)=\sqrt{\sigma}+\frac{1-q\sigma}{2\sigma}.
\]
By~\eqref{eq:app-C-W}, at every zero of $W_k-W_{k,+}$,
\[
 W_k'-W_{k,+}'=\frac{W_{k,+}^2-\sigma}{2(1-q\sigma)}-W_{k,+}'
 =\frac{5-q\sigma}{8\sigma^2}>0.
\]
The Bessel series at $e=0$ gives $W_{k,+}-W_k=qe^2/[2(k+1)]+O(e^4)$. Thus $W_k-W_{k,+}<0$ near $\sigma=1/q$ and cannot vanish in $(0,1/q)$.

For $\sigma>3^{2/3}$, put $X=\sigma^{-3/2}$ and $u_\sigma=q\sigma$. The bounds for $W_k$ give
\[
 \frac{W_k}{\sqrt{\sigma}}=1+\frac{(1-u_\sigma)Xv_\sigma}{2},
 \qquad 0<X<\tfrac13,\quad 0<u_\sigma,v_\sigma<1,
\]
where the equality defines $v_\sigma$. The Bernstein coefficients in these three variables give $D_b\ge11/162$. Those of $N_b$ are nonnegative and the constant coefficient is one. Hence $N_b>0$ and~\eqref{eq:app-C-scaled-b} gives $b_k<0$. No zero in this range is admissible.

\medskip
\noindent\textit{Admissible zeros for $k\ge21$.}
Since $3^{2/3}<2081/1000$, we need only consider $0\le\sigma\le2081/1000$. We use $\sigma=0$ only for the estimates, since $e=1$ is excluded. By~\eqref{eq:Ak-log-derivative},
\[
 e=\chi_k\quad\Longleftrightarrow\quad k^2(1-e^2)=2w_k(ke)
 \quad\Longleftrightarrow\quad \sigma=2qW_k(\sigma).
\]
After clearing positive factors in~\eqref{eq:app-C-T}, we remove the factor $\sigma-2qW_k(\sigma)$. We estimate the remaining polynomial and its total derivative along the solution $W_k$ of~\eqref{eq:app-C-W}.

\smallskip
\noindent\textit{i)} Let $21\le k\le999$. For $s=ke(\sigma)$ and $j\ge k$, the continued fraction~\citep[Eq.~10.10.1]{DLMF} and~\eqref{eq:bessel-w} give
\[
 0<u_j=\frac{sJ_{j+1}(s)}{J_j(s)}=j-w_j(s)<j,\qquad
 u_j=\frac{s^2}{2(j+1)-u_{j+1}}.
\]
Starting with $0<u_j<j$ for large $j$ and iterating downwards gives bounds for $W_k=q(k-u_k)$. The interval estimates give three simple zeros for $21\le k\le404$ and one for $405\le k\le999$. Bounds in $e^2$ verify $a_k>0$, $0<b_k<1$ and the sign of the third derivative in~\eqref{eq:app-C-cusp} at each zero.

\smallskip
\noindent\textit{ii)} Let $k\ge1000$. Then $0<q\le1/100$. Starting from $\sqrt{30}<W_k(30)<\sqrt{30}+1/30$, backward integration of the first equation in~\eqref{eq:app-C-W} gives interval bounds for $0\le q\le11/625$, including $q=0$ by continuity.

The polynomial is negative to the left of the isolating interval and positive to the right. The total derivative is positive throughout the interval. Hence the unique zero is simple and satisfies
\[
 1.94<\sigma_*<2.07.
\]
At $e_*=e(\sigma_*)$, put $Y_*=J_k(ke_*)/e_*^2$. The bounds give $b_k<1$ and
\[
 \frac{a_k}{q^2Y_*}>0,\qquad
 \frac{a_k h_k(e_*)-\psi_k(e_*)-b_k z_k(e_*)}{q^3Y_*^2}>0.
\]
Since $\mathcal T_k(e_*)=0$, \eqref{eq:app-C-T} gives
\[
 a_k^2=b_k\big[a_k h_k(e_*)-\psi_k(e_*)-b_k z_k(e_*)\big].
\]
Hence $a_k>0$ and $0<b_k<1$.

Finally, keep $r,\varphi,q$ and $Y_*$ fixed. The first two derivatives of $\mathcal E_k$ with respect to $e$ vanish at $e_*$. The chain rule and the interval estimate for the third derivative give
\[
 \left.\frac{\dd^3}{\dd\sigma^3}
 \frac{\mathcal E_k(e(\sigma);r,\varphi)}{q^3Y_*^2}\right|_{\sigma=\sigma_*}
 =-\frac{1}{8e_*^3Y_*^2}\frac{\partial^3\mathcal E_k}{\partial e^3}(e_*;r,\varphi)>0.
\]
Thus the third derivative with respect to $e$ is negative.

\medskip
\noindent\textit{Classification.}
By~\eqref{eq:app-C-simple}, all admissible zeros give ordinary cusps. In order of increasing eccentricity, the signs of the third derivative in~\eqref{eq:app-C-cusp} are $+$ for $5\le k\le16$, $-,-,+$ for $17\le k\le404$ and $-$ for $k\ge405$. In the three-cusp case the corresponding phases satisfy
\[
 \cos^2\varphi_1<\cos^2\varphi_2<\cos^2\varphi_3.
\]
Thus the cusps are distinct in the parameter plane, and~\eqref{eq:app-C-energy} determines their types.
\end{proof}

\subsection{Interval bounds and phase comparison}
\label{sec:supplementary-material}

\noindent\textit{Interval bounds for Proposition~\ref{prop:cusps}.}
Put $t=e^2$. For $3\le k\le20$, write
\[
 \frac{\mathcal T_k(\sqrt t)}{t^{4k-10}}=\sum_{j=0}^{\infty}c_jt^j,
 \qquad M=\sum_{j=0}^{\infty}4^j|c_j|.
\]
The remainder after degree $n$ and its derivative on $[0,1]$ are bounded by
\[
 \sum_{j>n}|c_j|\le\frac{M}{4^{n+1}},
 \qquad
 \sum_{j>n}j|c_j|\le\frac{(n+1)M}{4^{n+1}},
\]
respectively, since $j4^{-j}$ decreases for $j\ge1$.

In the series for $t^{-k/2}J_k(k\sqrt t)$ at $t=4$, the ratio of successive absolute terms is $k^2/[(j+1)(k+j+1)]$. For $j\ge n+2$ and the degrees below, this ratio remains below $1/2$ even after multiplication of the $j$th coefficient by $j^m$, $0\le m\le 4$. Thus twice the first omitted absolute term bounds each tail. Applying the triangle inequality to the sums and products in~\eqref{eq:app-C-T} gives
\[
 \frac{M}{64[(k/2)^k/k!]^8}<
 \begin{cases}
  8.1\times10^{19},& k=3,4,\quad n=57,\\
  1.26\times10^{64},& 5\le k\le20,\quad n=159.
 \end{cases}
\]
Starting from $[0,1]$, the Bernstein tests in Section~\ref{app:general-phase-cusps} require at most nine successive bisections on any subinterval. The quotient has two simple zeros for $3\le k\le16$ and four for $17\le k\le20$.

For $k=3$ the two zeros lie in $(0.45,0.46)$ and $(0.50,0.51)$, and for $k=4$ in $(0.640,0.642)$ and $(0.644,0.646)$. In each case the first zero is $\chi_k^2$ and the second gives $b_k>1$. For $5\le k\le20$, the largest zero is $\chi_k^2$ and the others are admissible.

\medskip
\noindent\textit{Separation of the cusps.}
For $5\le k\le999$, put $Y=J_k(ke)/e^2$. On each isolating interval in $t$ we use the continued fraction in Section~\ref{app:general-phase-cusps}, starting with $0<u_j<j$ at $j=k+81+16\lceil k^{1/3}\rceil$. Substitution in~\eqref{eq:app-C-ab} gives, on the $1\,771$ intervals for admissible zeros,
\[
 0.00046<\frac{a_k}{Y}<0.285,\qquad 0.0222<b_k<0.883.
\]
For $17\le k\le404$, let $e_1<e_2<e_3$ be the three admissible zeros. Then
\[
 b_k(e_{i+1})-b_k(e_i)>1.4477\times10^{-8},\qquad i=1,2.
\]
The smallest separation occurs at $k=404$, where
\[
 \begin{aligned}
 0.064856072858&<b_{404}(e_2)<0.064856072859,\\
 0.064856087336&<b_{404}(e_3)<0.064856087337.
 \end{aligned}
\]

\noindent\textit{Isolation of the zeros for $k\ge21$.}
With the notation of~\eqref{eq:app-C-scale}, substitution in~\eqref{eq:app-C-T} gives
\[
 \frac{e(\sigma)^6\mathcal T_k(e(\sigma))}{q^5Y^8}
 =\bigl(\sigma-2qW_k(\sigma)\bigr)P(\sigma,W_k(\sigma),q),
\]
where $P$ is a polynomial of degrees $8,7,8$ in $\sigma,W,q$, respectively. We enclose $P$ by direct substitution and by the mean value theorem at the midpoint of each interval. By~\eqref{eq:app-C-W}, at fixed $q$,
\[
 \frac{\dd}{\dd\sigma}P(\sigma,W_k(\sigma),q)
 =\frac{\partial P}{\partial\sigma}
  +\frac{W_k(\sigma)^2-\sigma}{2(1-q\sigma)}
   \frac{\partial P}{\partial W},
\]
where both partial derivatives are evaluated at $(\sigma,W_k(\sigma),q)$.

For $21\le k\le999$, bisection of $[0,2081/1000]$ gives $1\,747$ isolating intervals in total. On each interval the endpoint signs are opposite and the absolute value of the total derivative exceeds $6$.

For $k\ge1000$, we use a grid of widths $2^{-14}$ in $q$ and $2^{-10}$ in $\sigma$ covering $[0,11/625]\times[0,2081/1000]$. In backward integration of~\eqref{eq:app-C-W}, the vector field decreases with $q$ along the solution since $W_k^2>\sigma$. We use the right and left endpoints of each $q$-interval for the lower and upper bounds, respectively, starting from $350/64<W_k(30)<353/64$. We use Taylor polynomials of degree $11$ with step $2^{-5}$ down to $\sigma=17/8$, then of degree $5$ with step $2^{-11}$. The interval $0\le W\le6$ is invariant under backward integration. Differentiating~\eqref{eq:app-C-W} on this interval bounds the first omitted term over each step.

With outward rounding, $P<-16$ for $0\le\sigma\le125/64$ and $P>4608$ for $33/16\le\sigma\le2081/1000$. On $[125/64,33/16]$ the total derivative exceeds $73\,000$. Hence this interval contains exactly one simple zero.

\medskip
\noindent\textit{Phase comparison for $k=2$.}
Take $\mu=\Omega=1$, $\eta=s$, $\xi=0.04s$, $g(0)=\overline g(0)=0.4$ and $G(0)=\overline G(0)=0.8L_2$. We prescribe $l(t)=(t+\varphi)/2$. The ordinate in both panels is
\[
 \frac{1}{s}\max_{0\le t\le1/s}
 \bigl(|g(t)-\overline g(t)|+|G(t)-\overline G(t)|\bigr),
\]
where the maximum is taken over the sampled times.

\begin{center}
\includegraphics[width=.46937\linewidth]{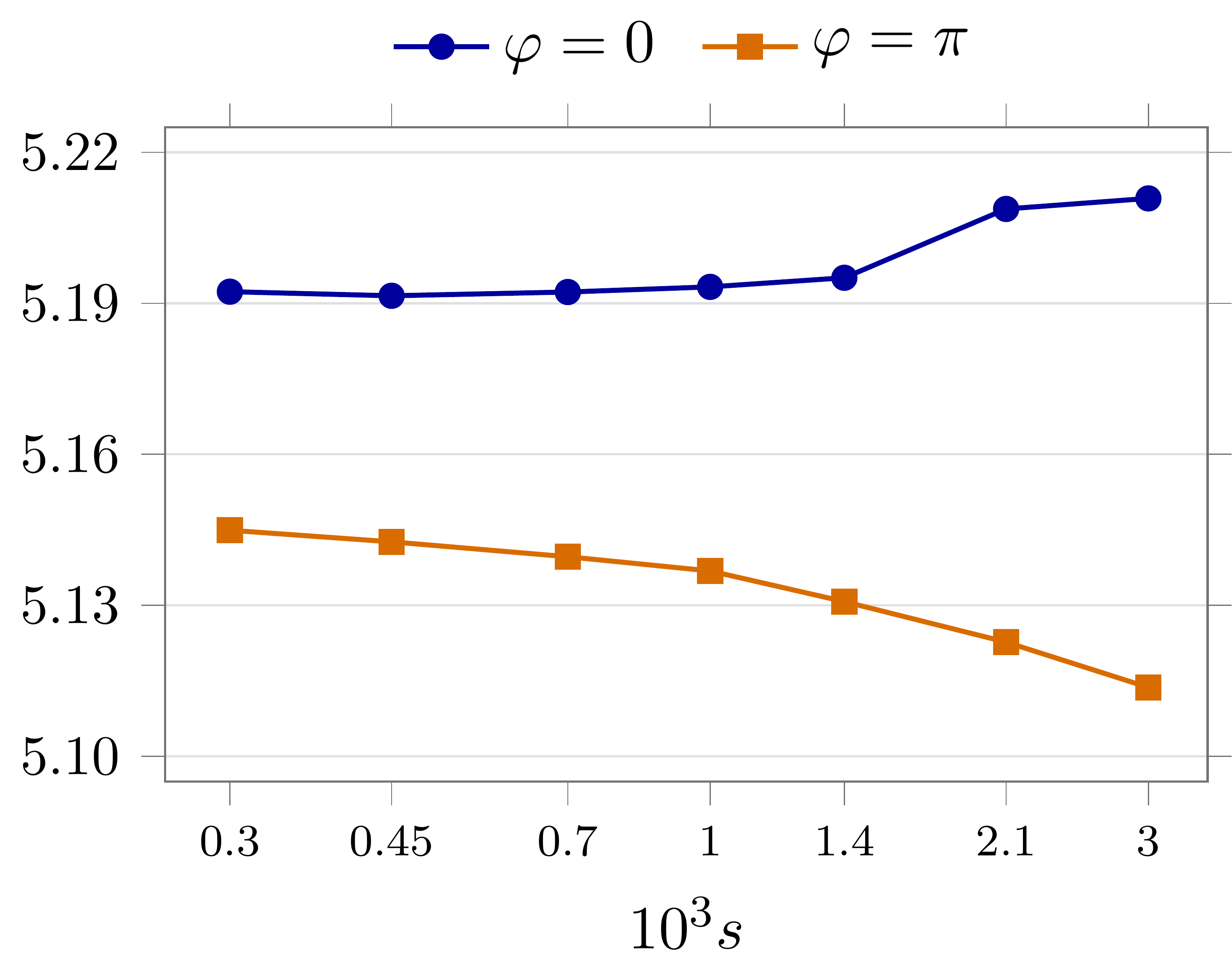}\hfill
\includegraphics[width=.46937\linewidth]{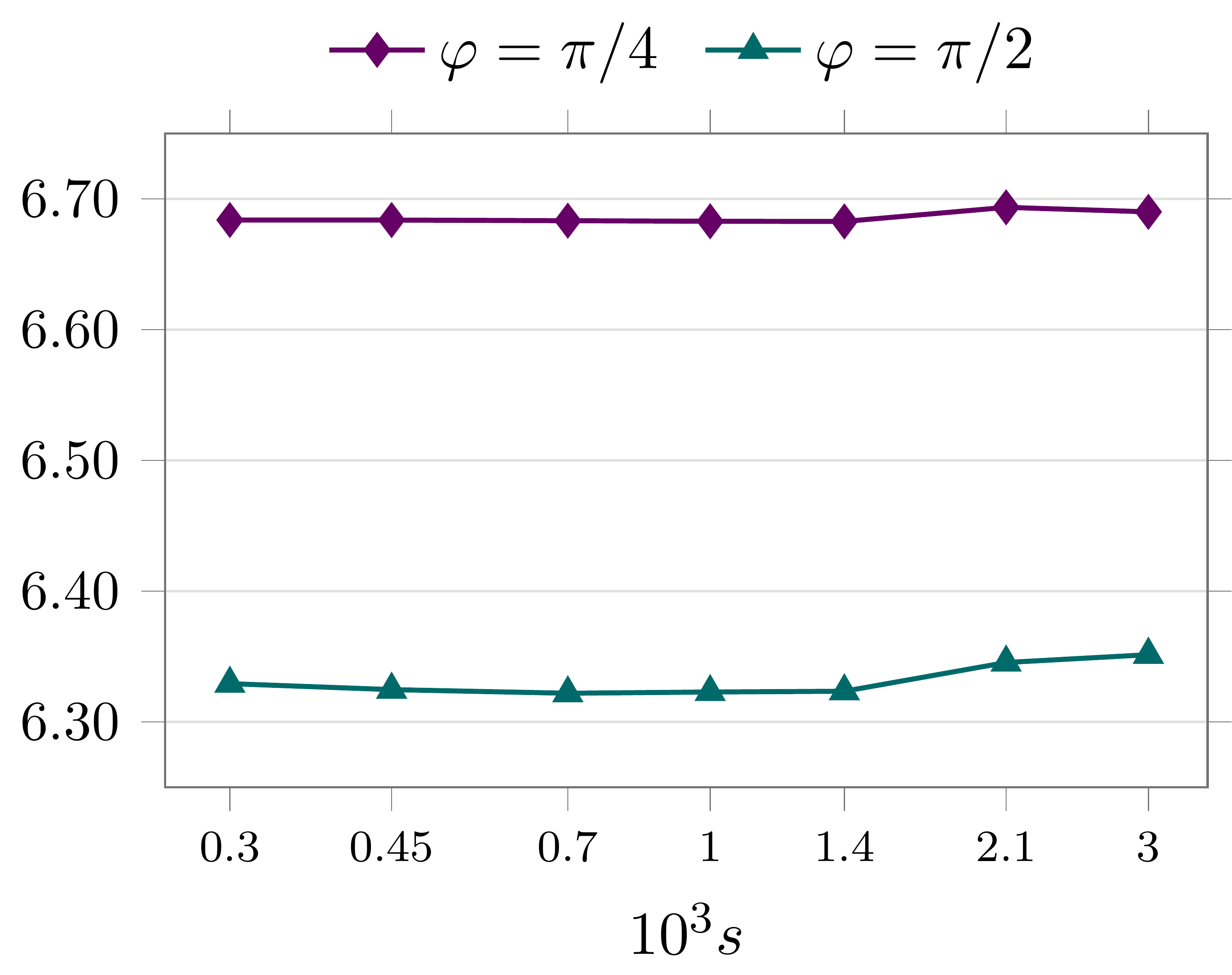}
\end{center}

For all seven values of $s$, the sampled error is largest at $\varphi=\pi/4$ and smallest at $\varphi=\pi$.
\endgroup
\end{document}